\documentclass{amsart}
\usepackage{amsmath, amssymb, amsthm}
\usepackage{xfrac, relsize, cancel}
\usepackage{hyperref}
\usepackage{pgfplots, tikz, tikz-cd}
\usepackage{enumitem}
\usepackage[dvipsnames]{xcolor}
\usepackage{footnote, caption}
\usepackage[backend=biber, citetracker=true, sorting=nty, sortcites=true]{biblatex}

\calclayout

\usepackage[lf]{Baskervaldx}              % lining figures
\usepackage[bigdelims, vvarbb]{newtxmath} % \mathit letters from Nimbus Roman
\usepackage[cal=boondoxo]{mathalfa}       % \mathcal from STIX, unslanted a bit

\setlist[enumerate,1]{label={\normalfont (\arabic*)}}

\hypersetup{
  colorlinks,
  citecolor = blue,
  urlcolor  = blue,
  linkcolor = blue,
}

\pgfplotsset{compat=1.16}
\usetikzlibrary{calc, arrows}

\newcommand{\Diff}{\operatorname{Diff}^+}
\DeclareMathOperator{\Mod}{Mod}

\DeclareMathOperator{\Chill}{Chill}
\DeclareMathOperator{\SIP}{SIP}

\DeclareMathOperator{\GL}{GL}
\DeclareMathOperator{\Sp}{Sp}

\DeclareMathOperator{\End}{End}
\DeclareMathOperator{\Hom}{Hom}
\DeclareMathOperator{\codim}{codim}

\DeclareMathOperator{\range}{range}

\DeclareMathOperator{\PD}{PD}

\renewcommand{\le}{\leqslant}

\renewcommand{\ge}{\geqslant}

\renewcommand{\subset}{\subseteq}
\renewcommand{\supset}{\supseteq}

\newcommand{\CC}{\mathbb{C}} % Double struck C
\newcommand{\QQ}{\mathbb{Q}} % Double struck Q
\newcommand{\RR}{\mathbb{R}} % Double struck R
\newcommand{\ZZ}{\mathbb{Z}} % Double struck Z
\newtheorem{theorem}{Theorem}[section]
\newtheorem{maintheorem}{Theorem}
\newtheorem{proposition}[theorem]{Proposition}

\newtheorem{lemma}[theorem]{Lemma}
\newtheorem{corollary}[theorem]{Corollary}
\theoremstyle{definition}
\newtheorem{question}{Question}
\newtheorem{example}[theorem]{Example}
\newtheorem{definition}[theorem]{Definition}
\theoremstyle{remark}
\newtheorem*{remark}{Remark}

\numberwithin{equation}{section} % number equations by section

\newcommand{\torushole}[2]{
  \begin{scope}[shift={(#1,#2)}]
    \draw[thick, line cap=round]
      (210:.4)+(0,.25)
      arc[x radius=.4, y radius=.3, start angle=210, end angle=330];
    \draw[thick] (135:.3)+(0,-.27) arc (135:45:.3);
  \end{scope}
}

\title{On the kernels of mapping class group representations of dimension at
most $g (g-1)$}
\author{Thiago Brevidelli}
\address{Universit\'e de Toulouse, CNRS, Institut de Math\'ematiques de Toulouse, France}
\email{thiago.brevidelli\_garcia@math.univ-toulouse.fr }
\urladdr{https://www.math.univ-toulouse.fr/~tbrevide/}
\subjclass[2020]{Primary 57K20; Secondary 20F38 15A30}

\keywords{mapping class group, representation theory}

\begin{document}

\begin{abstract}
  Let \(\Sigma\) be a compact orientable surface and \(\Mod(\Sigma)\) be its
  mapping class group. Following the author's recent work, we study a class of
  linear representations of \(\Mod(\Sigma)\) we call \emph{order-\(2\)
  unipotent representations}: those representations \(\rho : \Mod(\Sigma) \to
  \GL_d(\CC)\) such that \((\rho(T_a) - 1)(\rho(T_b) - 1) = 0\) for all
  nonseparating disjoint simple closed curves \(a, b \subset \Sigma\), where
  \(T_a\) denotes the Dehn twist about \(a\).

  When viewed as modules over the group algebra \(\CC[\Mod(\Sigma)]\), these
  are exactly the representations which factor through the quotient
  \(\mathfrak{A}(\Sigma)\) of \(\CC[\Mod(\Sigma)]\) by the ideal generated by
  the elements \((T_a - 1)(T_b - 1)\). When \(\Sigma\) has at most one boundary
  component, we provide a complete description of the algebra
  \(\mathfrak{A}(\Sigma)\) and we characterize the kernel of the projection
  \(\Phi : \Mod(\Sigma) \to \mathfrak{A}(\Sigma)^\times\).

  As an application, we raise the author's previous lower bound of \(4g - 4\)
  for the dimension of a faithful representation of \(\Mod(\Sigma)\) to \(g (g
  - 1) + 1\) when \(g \ge 3\). When \(g \ge 4\), we also establish a complete
  classification of representations of dimension \(\le 4g - 4\).
\end{abstract}

\maketitle

\tableofcontents

\section{Introduction}

Let \(\Sigma = \Sigma_g^b\) be the compact connected orientable surface of
genus \(g\) with \(b\) boundary components. Its \emph{mapping class group} is
the group \(\Mod(\Sigma) = \pi_0 \Diff(\Sigma, \partial \Sigma)\) of
orientation-preserving self-diffeomorphisms of \(\Sigma\) fixing the boundary
point-wise, up to isotopy. These groups play a central role in
low-dimensional topology, as closed \(3\)-manifolds may be encoded by elements
of \(\Mod(\Sigma_g)\) via mapping tori or Heegaard splittings. The group
\(\Mod(\Sigma_g)\) is also of importance in algebraic geometry, as it may be
seen as the (orbifold) fundamental group of the moduli space of complex curves.

Recent years have seen increasing activity around the study of low-dimensional
representations of \(\Mod(\Sigma)\). Improving results of Funar
\cite{funar-11}, Franks--Handel \cite{franks-handel-13} and Korkmaz
\cite{korkmaz-23} showed that, when \(g \ge 3\) and \(d < 2g\), any
\(d\)-dimensional linear representations of \(\Mod(\Sigma)\) is trivial.
Korkmaz then went on to show that, when \(g \ge 3\), any nontrivial
\(\Mod(\Sigma) \to \GL_{2g}(\CC)\) is conjugate to the so-called
\emph{symplectic representation} \(\Psi : \Mod(\Sigma) \to \Sp_{2g}(\ZZ)\),
which corresponds to the natural action of \(\Mod(\Sigma_g)\) on \(H_\CC =
H_1(\Sigma_g; \CC) \cong \CC^{2g}\). Its kernel is a normal subgroup of primary
importance, known as \emph{the Torelli subgroup} \(\mathcal{I}(\Sigma) \le
\Mod(\Sigma)\).

Kasahara \cite{kasahara-23} classified all \((2g+1)\)-dimensional
representations for \(g \ge 7\). Recently, Kaufmann--Salter--Zhang--Zhong
\cite{kaufmann-25} further improved Korkmaz' results by classifying all
\(\Mod(\Sigma) \to \GL_d(\CC)\) with \(d \le 3g - 3\) in the \(g \ge 4\) and
\(b \le 1\) setting, showing that any such representation is conjugate to
the direct sum of a \((2g+1)\)-dimensional representation with copies of the
trivial representation \(\Mod(\Sigma) \to \GL_1(\CC)\).

A related topic of active investigation is the question of linearity of mapping
class groups, which remains open for surfaces of genus \(g \ge 3\). See, for
example, \cite{blanchet-costantino-16, martel-detcherry-24,
koberda-pengitore-26}. Korkmaz \cite{korkmaz-23} established the lower bound of
\(3g - 2\) for the dimension of a faithful representation of the mapping class
group --- this was accomplished before the classification of representations of
dimension \(\le 3g - 3\) by Kaufmann--Salter--Zhang--Zhong. In his recent work,
the author raised Korkmaz' lower bound by showing any representation of
dimension \(\le 4g - 4\) is forced to annihilate an explicit subgroup
\(\SIP_0(\Sigma) \le \Mod(\Sigma)\) \cite{brevidelli-25}.

We will call \(\rho : \Mod(\Sigma) \to \GL_d(\CC)\) \emph{unipotent} if
\(\rho(T_a)\) is a unipotent operator for some (and hence all) nonseparating
simple closed curve \(a \subset \Sigma\), where \(T_a\) denotes the Dehn twist
about \(a\). Given any such \(\rho\), the order of the nilpotent operator
\(\rho(T_a) - 1\) is an invariant of \(\rho\). In all of the aforementioned
results, establishing the unipotency of low-dimensional representations is a
crucial first step.

In his recent work, the author showed that, when \(g \ge 7\) and \(d \le 4g
- 4\), any \(\rho : \Mod(\Sigma) \to \GL_d(\CC)\) verifies
\begin{equation}\label{eq:anihilation-intro}
  (\rho(T_a) - 1)(\rho(T_b) - 1) = 0
  \tag{$\ast$}
\end{equation}
for all nonseparating \(a, b \subset \Sigma\) with geometric intersection
number \(0\) \cite[Corollary~4.3]{brevidelli-25}. This includes the case \(a =
b\). In particular, it follows that the order of \(\rho(T_a) - 1\) is \(2\) for
any such \(\rho\). In this article, we propose a systematic study of the class
of all representations \(\rho\) satisfying (\ref{eq:anihilation-intro}), which
we call \emph{order-\(2\) unipotent representations}. These are, in some sense,
the simplest unipotent representations.

One such representation is the symplectic representation \(\Psi\). An example
of primary interest to us is the so-called \emph{Trapp representation} \(\tilde
\Psi : \Mod(\Sigma_g^1) \to \GL(\tilde H_\CC)\), given by the action of
\(\Mod(\Sigma_g^1)\) on \(\tilde H_\CC = H_1(T^1 \Sigma_g^1; \CC)\), the first
homology of the unit tangent bundle of \(\Sigma_g^1\). We also consider its
dual \(\Psi^* : \Mod(\Sigma_g^1) \to \GL(\tilde H_\CC^*)\), corresponding
to the action on \(\Mod(\Sigma_g^1)\) on the first cohomology group \(\tilde
H_\CC^* = \Hom_\CC(\tilde H_\CC, \CC)\). When \(g \ge 3\), their kernels
coincide with the so-called \emph{Chillingworth subgroup} \(\Chill(\Sigma_g^1)
\le \mathcal{I}(\Sigma_g^1)\) \cite{trapp} --- see
\textsection\ref{sec:simplectic-trapp-reps}.

When considered as modules over the group algebra \(\CC[\Mod(\Sigma)]\),
order-\(2\) unipotent representation are exactly the those modules which factor
through the natural quotient
\[
  \mathfrak{A}(\Sigma) = \CC[\Mod(\Sigma)] /( (T_a - 1)(T_b - 1) = 0
                         \;|\; a, b \subset \Sigma
                         \; \text{nonseparating and disjoint up to isotopy}).
\]
This is a unital complex algebra, which inherits a natural augmentation
\(\varepsilon : \mathfrak{A}(\Sigma) \to \CC\) from \(\CC[\Mod(\Sigma)]\) and
satisfies the following universal property: any order-\(2\) unipotent
representation \(\rho : \Mod(\Sigma) \to \GL_d(\CC)\) factors through the
projection \(\Phi : \Mod(\Sigma) \to \mathfrak{A}(\Sigma)^\times\) to the group
of units of \(\mathfrak{A}(\Sigma)\), in the sense that
\[
  \begin{tikzcd}
    \Mod(\Sigma)                \rar{\rho} \dar[swap]{\Phi} & \GL_d(\CC) \\
    \mathfrak{A}(\Sigma)^\times \urar                       &
  \end{tikzcd}
\]
commutes for some \(\mathfrak{A}(\Sigma)^\times \to \GL_d(\CC)\). For this
reason, we refer to the map \(\Phi\) as \emph{the universal order-\(2\)
unipotent representation}. We characterize \(\ker \Phi\) when \(\Sigma\) has at
most one boundary component.

\begin{maintheorem}[Theorem~\ref{thm:quotient-algebra-rep-kernel-real} \& Theorem~\ref{thm:quotient-algebra-rep-kernel-closed-real}]\label{thm:quotient-algebra-rep-kernel}
  Let \(g \ge 3\). If \(\Sigma = \Sigma_g^1\) then \(\ker \Phi =
  \Chill(\Sigma_g^1)\). If \(\Sigma = \Sigma_g\) then \(\ker \Phi =
  \mathcal{I}(\Sigma_g)\).
\end{maintheorem}

As a consequence, the kernel of any order-\(2\) unipotent representation \(\rho
: \Mod(\Sigma) \to \GL_d(\CC)\) must contain either \(\Chill(\Sigma_g^1)\) or
\(\mathcal{I}(\Sigma_g)\), depending on the number of boundary components of
\(\Sigma\). This result holds regardless of the dimension of \(\rho\), and in
fact even applies to infinite-dimensional representations.

The symplectic representation induces an algebra homomorphism \(\Psi :
\mathfrak{A}(\Sigma_g) \to \End_\CC(H_\CC)\). We use this map to describe
\(\mathfrak{A}(\Sigma_g)\) as follows.

\begin{maintheorem}[Theorem~\ref{thm:quotient-algebra-characterization-closed-real}]\label{thm:quotient-algebra-characterization-closed}
  Let \(g \ge 3\). Then the map \(\Psi \times \varepsilon :
  \mathfrak{A}(\Sigma_g) \to \End_\CC(H_\CC) \times \CC\) is an algebra
  isomorphism.
\end{maintheorem}

When \(\Sigma = \Sigma_g^1\) has a single boundary component, the map \(\Psi
\times \varepsilon : \mathfrak{A}(\Sigma_g^1) \to \End_\CC(H_\CC) \times \CC\)
is no longer injective. Instead, we show that in this case the structure of the
quotient algebra is given by how \(\Mod(\Sigma_g^1)\) simultaneously acts on
\(\tilde H_\CC\) and \(\tilde H_\CC^*\). More precisely, we use the algebra
homomorphisms \(\tilde \Psi : \mathfrak{A}(\Sigma_g^1) \to \End_\CC(\tilde
H_\CC)\) and \(\tilde \Psi^* : \mathfrak{A}(\Sigma_g^1) \to \End_\CC(\tilde
H_\CC^*)\) induced by the Trapp representation and its dual to describe
\(\mathfrak{A}(\Sigma_g^1)\) as follows.

The spaces \(\tilde H_\CC\) and
\(\tilde H_\CC^*\) fit inside the exact sequences
\begin{align*}
  \begin{tikzcd}[ampersand replacement=\&, row sep=small]
    0            \rar \&
    \CC z        \rar \&
    \tilde H_\CC \rar \&
    H_\CC        \rar \&
    0
    \\
    0              \rar \&
    H_\CC^*        \rar \&
    \tilde H_\CC^* \rar \&
    \CC z^*        \rar \&
    0,
  \end{tikzcd}
\end{align*}
where \(H_\CC^* = H^1(\Sigma_g^1; \CC)\) is the first cohomology group of
\(\Sigma_g^1\), \(z \in \tilde H_\CC\) denotes the fiber class and \(z^*\)
denotes the generator of the first cohomology group of the fiber. The image of
\(\tilde \Psi : \mathfrak{A}(\Sigma_g^1) \to \End_\CC(\tilde H_\CC)\) is
precisely \(\End_\CC(\tilde H_\CC)_{\CC z}\), the subalgebra of operators
preserving the line spanned by the fiber class. Likewise, the image of \(\tilde
\Psi^* : \mathfrak{A}(\Sigma_g^1) \to \End_\CC(\tilde H_\CC^*)\) is
\(\End_\CC(\tilde H_\CC^*)_{H_\CC^*}\), the subalgebra of operators mapping the
subspace \(H_\CC^*\) to itself.

There are natural maps
\begin{align*}
  \End_\CC(\tilde H_\CC)_{\CC z}   & \to     \End_\CC(H_\CC)           &
  \End_\CC(\tilde H_\CC)_{H_\CC^*} & \to     \End_\CC(H_\CC^*)         \\
                                 A & \mapsto \bar A                    &
                                 B & \mapsto B\!\restriction_{H_\CC^*},
\end{align*}
where \(\bar A\) is the induced operator \(H_\CC \cong \tilde H_\CC/\CC z \to
\tilde H_\CC/\CC z \cong H_\CC\) and \(B\!\restriction_{H_\CC^*}\) denotes the
restriction of \(B\) to \(H_\CC^*\).
These algebras are also endowed with augmentation maps
\begin{align*}
  \End_\CC(\tilde H_\CC)_{\CC z}   & \to     \CC         &
  \End_\CC(\tilde H_\CC)_{H_\CC^*} & \to     \CC         \\
                                 A & \mapsto \lambda     &
                                 B & \mapsto \mu,
\end{align*}
where \(\lambda\) is the unique scalar such that \(A z = \lambda z\) and
\(\mu\) is given by the action of \(B\) on \(\tilde H_\CC^*/H_\CC^* \cong \CC
z^*\).

If \(A = \tilde \Psi(a)\) and \(B = \tilde \Psi^*(b)\), then \(\lambda =
\varepsilon(a)\) and \(\mu = \varepsilon(b)\) coincide with the values of \(a,
b \in \mathfrak{A}(\Sigma_g^1)\) under the augmentation \(\varepsilon :
\mathfrak{A}(\Sigma_g^1) \to \CC\). For this reason, we denote both these
augmentations maps by \(\varepsilon\) as well. Our description of
\(\mathfrak{A}(\Sigma_g^1)\) is as follows.

\begin{maintheorem}[Theorem~\ref{thm:quotient-algebra-characterization-real}]\label{thm:quotient-algebra-characterization-boundary}
  Let \(g \ge 3\). Then the map \(\tilde \Psi \times \tilde \Psi^* :
  \mathfrak{A}(\Sigma_g^1) \to \End_\CC(\tilde H_\CC)_{\CC z} \times
  \End_\CC(\tilde H_\CC^*)_{H_\CC^*}\) is an algebra isomorphism onto its
  image. Moreover, its image is exactly the subalgebra of pairs \((A, B)\) such
  that \(B\!\restriction_{H_\CC^*} = \PD \circ \bar A^\dagger \circ \PD^{-1}\)
  and \(\varepsilon(A) = \varepsilon(B)\), where \(\bar A^\dagger\) denotes the
  symplectic transpose and \(\PD : H_\CC \to H_\CC^*\) denotes the Poincaré
  duality map.
\end{maintheorem}

Since \(\ker \tilde \Psi = \ker \tilde \Psi^* = \Chill(\Sigma_g^1)\) and \(\ker
\Psi = \mathcal{I}(\Sigma_g)\),
Theorem~\ref{thm:quotient-algebra-characterization-closed} and
Theorem~\ref{thm:quotient-algebra-characterization-boundary} provide an a
posteriori explanation for Theorem~\ref{thm:quotient-algebra-rep-kernel},
although this is not the order in which we prove these theorems in this
article.

We also remark that, as a consequence of
Theorem~\ref{thm:quotient-algebra-characterization-closed} and
Theorem~\ref{thm:quotient-algebra-characterization-boundary}, \(\dim
\mathfrak{A}(\Sigma_g) = 4g^2 + 1\) and \(\dim \mathfrak{A}(\Sigma_g^1) = 4g^2
+ 4g + 1\). When \(\Sigma\) has at most one boundary component, the group of
units \(\mathfrak{A}(\Sigma)^\times\) is thus a linear group (acting on the
vector space \(\mathfrak{A}(\Sigma)\) by left multiplication), which justifies
referring to \(\Phi : \Mod(\Sigma) \to \mathfrak{A}(\Sigma)^\times\) as a
``linear representation.'' In fact, \(\mathfrak{A}(\Sigma_g)^\times\) and
\(\mathfrak{A}(\Sigma_g^1)^\times\) act faithfully on \(H_\CC \oplus \CC\) and
\(\tilde H_\CC \oplus \tilde H_\CC^*\), respectively. The quotient algebra
\(\mathfrak{A}(\Sigma_g^1)\) captures exactly how \(\Mod(\Sigma)\) acts on
these spaces.

We note that condition (\ref{eq:anihilation-intro}) above is a bit stronger
than simply asking for \(\rho(T_a)\) to be a unipotent operator with
\((\rho(T_a) - 1)^2 = 0\), which is already restrictive. This leads us to the
following question.

\begin{question}
  Given \(k \ge 1\), let
  \(
    \tilde{\mathfrak{A}}^k(\Sigma)
    = \CC[\Mod(\Sigma)] /( (T_a - 1)^k = 0 \;|\; a \subset \Sigma
                                           \; \text{nonseparating})
  \).
  For which \(k\) is \(\tilde{\mathfrak{A}}^k(\Sigma)\) finite-dimensional? Can
  we characterize \(\ker (\Mod(\Sigma) \to
  \tilde{\mathfrak{A}}^k(\Sigma)^\times)\)?
\end{question}

As an application of Theorem~\ref{thm:quotient-algebra-rep-kernel}, we raise
our previous lower bound of \(4g - 4\) for the dimension of a faithful
representation of \(\Mod(\Sigma_g^1)\) to \(g (g - 1) + 1\).

\begin{maintheorem}[Theorem~\ref{thm:lower-bound-real}]\label{thm:lower-bound}
  Let \(g \ge 3\) and \(\rho : \Mod(\Sigma_g^1) \to \GL_d(\CC)\) with \(d \le
  g(g - 1)\). Then \(\rho\) is unipotent. Moreover, \(\ker \rho\) contains the
  \(\ell\)-th derived subgroup \(\Chill(\Sigma')^{(\ell)} \le
  \Chill(\Sigma')\) for \(\ell \gg 1\), where \(\Sigma' \subset \Sigma_g^1\)
  is some (and hence any) genus-\(3\) subsurface with a single boundary component.
\end{maintheorem}

We remark that \(\Chill(\Sigma_g^1)^{(\ell)}\) is nontrivial for all \(\ell \ge
1\), given that \(\Chill(\Sigma_g^1)\) contains free groups. As a second
application, we classify the representations of dimension \(\le 4g -4\).

\begin{maintheorem}[Theorem~\ref{thm:4g-4-reps-real}]\label{thm:4g-4-reps}
  Let \(g \ge 4\) and \(\Sigma\) be a compact surface of genus \(g\) with at
  most one boundary component. Fix \(\rho : \Mod(\Sigma) \to \GL_d(\CC)\) with
  \(d \le 4g - 4\). Then \(\rho\) is either trivial or conjugate to a direct
  sum of a trivial representation with \(\Psi\), \(\tilde \Psi\) or \(\tilde
  \Psi^*\). If \(\Sigma\) is closed, then the latter two cases cannot occur.
\end{maintheorem}

This is established by overcoming one of the technical bottlenecks in the proof
of the Kaufmann--Salter--Zhang--Zhong classification of representations of
dimension \(\le 3g - 3\), thereby extending their argument to its natural upper
bound of \(4g - 4\). At this point it is natural to wonder if it is possible to
upgrade Theorem~\ref{thm:lower-bound} by providing a negative answer to the
following question.

\begin{question}\label{thm:kill-chill-question}
  Let \(g \ge 3\). Are there representations \(\rho : \Mod(\Sigma_g^1) \to
  \GL_d(\CC)\) with \(d \le g (g - 1)\) and \(\Chill(\Sigma_g^1) \nleqslant
  \ker \rho\)? Are the representation \(\rho : \Mod(\Sigma_g) \to \GL_d(\CC)\)
  with \(d \le g (g - 1)\) and \(\mathcal{I}(\Sigma_g) \nleqslant \ker \rho\)?
\end{question}

We were not able to answer this question, although we plan to continue
investigating this possibility in the near future.
Question~\ref{thm:kill-chill-question} is related to Question~1.2 of
\cite{kaufmann-25}, which asks if we can find irreducible representations of
\(\Mod(\Sigma_g)\) that do not factor through \(\Sp_{2g}(\ZZ)\) and whose
dimensions grow polynomially in \(g\).

After the natural representation \(\Sp_{2g}(\ZZ) \to \GL(H_\CC)\), the
next-smallest irreducible representation of \(\Sp_{2g}(\ZZ)\) corresponds to
its action on the kernel of the contraction map \(\wedge^2 H_\CC \to H_\CC\),
which is \(g(2g - 1)\)-dimensional. Its pullback to \(\Mod(\Sigma_g)\), is to
the best of the author's knowledge, the smallest \emph{known} irreducible
representation of \(\Mod(\Sigma_g)\) after \(\Psi : \Mod(\Sigma_g) \to
\Sp_{2g}(\ZZ)\). A negative answer to Question~\ref{thm:kill-chill-question}
would imply the function
\[
  d(g)
  = \min
  \{
    d > 2g \; | \; \rho : \Mod(\Sigma_g) \to \GL_d(\CC) \text{ is irreducible}
  \}
\]
grows quadratically in \(g\).

\subsection{Outline of the article}

In \textsection\ref{sec:background} we review the basic theory of mapping class
groups needed for the rest of the article. This includes some remarks on the
rational Abelianizations of \(\mathcal{I}(\Sigma_g^1)\) and
\(\Chill(\Sigma_g^1)\), as well as some explicit computations used in the proof
of Theorem~\ref{thm:quotient-algebra-characterization-boundary} and
Theorem~\ref{thm:quotient-algebra-characterization-closed}. We also review the
recent progress on low-dimensional representations of the mapping class group.
The informed reader is invited to skip this section entirely if so inclined.

In \textsection\ref{sec:order-2-unipotent-reps} we lay out a basic general
theory of order-\(2\) unipotent representations. We develop an algorithm for
performing computations in the quotient algebra \(\mathfrak{A}(\Sigma_g^1)\)
and then apply this algorithm to establish a more general version of
Theorem~\ref{thm:quotient-algebra-rep-kernel}
(Theorem~\ref{thm:quotient-algebra-rep-kernel-real} and
Theorem~\ref{thm:quotient-algebra-rep-kernel-closed-real}). In
\textsection\ref{sec:alg-structure} we establish general versions of
Theorem~\ref{thm:quotient-algebra-characterization-closed} and
Theorem~\ref{thm:quotient-algebra-characterization-boundary} as well
(Theorem~\ref{thm:quotient-algebra-characterization-real} and
Theorem~\ref{thm:quotient-algebra-characterization-closed-real}).

In \textsection\ref{sec:4g-4-reps} we establish Theorem~\ref{thm:4g-4-reps}
(Theorem~\ref{thm:4g-4-reps-real}). This is accomplished using a general
criteria developed by Kaufmann--Salter--Zhang--Zhong
(Proposition~\ref{thm:classification-of-low-dim-biaffine}), which is verified
by applying Theorem~\ref{thm:quotient-algebra-rep-kernel}. Finally, in
\textsection\ref{sec:quadratic-bound} we establish the quadratic lower bound
from Theorem~\ref{thm:lower-bound}.

We \emph{do not} show all representation of dimension \(\le g (g - 1)\) are
order-\(2\) unipotent representations in the sense of
\textsection\ref{sec:order-2-unipotent-reps}. Instead, our proof of
Theorem~\ref{thm:lower-bound} closely follows the induction argument employed
in Korkmaz' proof of his lower bound of \(3g - 3\), but we use
Theorem~\ref{thm:quotient-algebra-rep-kernel} to handle some cases where our
induction hypothesis does not apply. We also make use of some elementary
remarks on unitary representations of the mapping class group
(Lemma~\ref{thm:bound-on-unitary-reps}), which might be of independent
interest.

\subsection*{Acknowledgments}

The author is very grateful to his advisors M. Wolff and J. Marché for the
fruitful discussions that lead to this article. The author thanks J. Martel and
Q. Faes for communicating him Kosuge's and Chen--Chen's results on the rational
Abelianization of the Chillingworth subgroup. The author is thankful to P.
Godfard for the helpful conversions on unitary representations of the mapping
class group. This manuscript was finalized during an author's visit to the
Middle East Technical University (ODT\"U) in Ankara, Turkey. The author thanks
M. Korkmaz for his incredibly kind hospitality.

This work received support from the University Research School EUR-MINT (State
support managed by the National Research Agency for Future Investments program
bearing the reference ANR-18-EURE-0023). This work was also supported by the
MathPhDInFrance International Doctoral Training Program. The author's visit to
ODT\"U received funds from ANR IsoMoDyn (State support managed by the National
Research Agency program bearing the reference ANR-25-CE40-1360), as well as
from the University of Toulouse.

\subsection*{Statement on the use of generative AI}

Large Language Models (LLMs) were not used in any of the proofs in the present
article and have not contributed any ideas. No LLMs were used in the writing of
this manuscript.

\subsection*{Disclaimer}

Co-funded by the European Union. Views and opinions expressed are
however those of the author(s) only and do not necessarily reflect those of the
European Union. Neither the European Union nor the granting authority can be
held responsible for them.

\section{Background on mapping class groups}
\label{sec:background}

Let \(\Sigma = \Sigma_g^b\) be the compact orientable surface of genus \(g\)
with \(b\) boundary components. We may freely omit \(b\) from the notation when
\(b = 0\). All surfaces considered in the present article have the form
\(\Sigma_g^b\).

The mapping class group \(\Mod(\Sigma) = \pi_0 \Diff(\Sigma, \partial \Sigma)\)
is the group of orientation-preserving self-diffeomorphisms of \(\Sigma\) up to
isotopy, where both our diffeomorphisms and isotopies are assumed to fix the
boundary point-wise. In this section we collect the results from the theory of
mapping class groups needed in the rest of the article. We refer the reader to
\cite{farb-margalit} for further information on mapping class groups.

Given a closed subsurface \(\Sigma' \subset \Sigma\), there is an induced group
homomorphism \(\Mod(\Sigma') \to \Mod(\Sigma)\), which needs not be injective.
The homomorphism \(\Mod(\Sigma_g^1) \to \Mod(\Sigma_g)\) induced by the
inclusion \(\Sigma_g^1 \hookrightarrow \Sigma_g\) is known as the \emph{capping
homomorphism}, where the closed surface \(\Sigma_g\) is identified with the
surface obtained from \(\Sigma_g^1\) by attaching a disk to its boundary.

\subsection{Curves \& Dehn twists}
\label{sec:dehn-twists}

Given an unoriented simple closed curve \(\alpha \subset \Sigma\), we denote by
\(a\) its free homotopy class and write ``\(a \subset \Sigma\)''. Unless
explicitly stated, all curves considered in this article are unoriented simple
closed curves. In an abuse of notation, we will denote the homology class of
\(a \subset \Sigma\) by \(a\) when \(a\) is endowed with an orientation.

Recall that the \emph{geometric intersection number} between \(a, b \subset
\Sigma\) is the infimum
\[
  |a \pitchfork b|
  = \min \{ \# (\alpha \pitchfork \beta) : \alpha \in a, \beta \in b\}
\]
of the number of times two transverse representatives of \(a\) and \(b\)
intersect. On the other hand, the \emph{algebraic intersection number}
\(\langle a, b \rangle\) between \(a\) and \(b\) is the sum of the indices of
the intersection points \(x \in \alpha \pitchfork \beta\) for any \(\alpha \in
a\) and \(\beta \in b\).

We denote by \(T_a\) the \emph{right Dehn twist about \(a\)}. This is the class
of a diffeomorphism of \(\Sigma\) supported in an annular neighborhood of
\(\alpha \in a\) which ``winds a full turn around \(\alpha\).'' It is also
useful to consider the twists about curves parallel to the boundary components
of \(\Sigma\).
Following the work of Dehn and Lickorish \cite{dehn-38, lickorish-62,
lickorish-64}, Humphries \cite{humphries-79} showed \(\Mod(\Sigma_g^1)\) is
generated by \(2g + 1\) Dehn twists.

\begin{theorem}[Dehn--Lickorish, \cite{dehn-38, lickorish-62, lickorish-64}]\label{thm:lickorish-generators}
  Let \(\Sigma\) be a compact surface. Then \(\Mod(\Sigma)\) is generated by
  finitely many Dehn twists about nonseparating simple closed curves.
\end{theorem}

\begin{figure}
  \centering
  \begin{tikzpicture}[scale=1.25]
  \foreach \x/\i in {0.75/3, 2.25/5} { % c_k for k ⩾ 2 odd
    \draw[blue, thick, line cap=round]         (\x,0)+(-.43,0) arc[x radius=.43, y radius=.1, start angle=180, end angle=0];
    \draw[blue, thick, -{>[scale=.5]}]         (\x,0)+(-.43,0) arc[x radius=.43, y radius=.1, start angle=180, end angle=90];
    \draw[blue, thick, line cap=round, dotted] (\x,0)+(-.43,0) arc[x radius=.43, y radius=.1, start angle=180, end angle=360];
    \draw[blue, thick]                         (\x,0)+(90:.1) node[above] {$c_{\i}$};
  }
  \draw[blue, thick, line cap=round]         (3.75,0)+(-.43,0) arc[x radius=.43, y radius=.1, start angle=180, end angle=90];
  \draw[blue, thick, line cap=round, dotted] (3.75,0)+(-.43,0) arc[x radius=.43, y radius=.1, start angle=180, end angle=270];
  \draw[blue, thick, line cap=round]         (4.75,0)+(.43,0)  arc[x radius=.43, y radius=.1, start angle=0,   end angle=90];
  \draw[blue, thick, line cap=round, dotted] (4.75,0)+(.43,0)  arc[x radius=.43, y radius=.1, start angle=0,   end angle=-90];
  \draw[blue, thick, line cap=round, dashed] (3.75,.1)  -- (4.75,.1);
  \draw[blue, thick, line cap=round, dashed] (3.75,-.1) -- (4.75,-.1);
  \foreach \x/\i in {0/2, 1.5/4, 3/6, 5.5/2g} { % c_k for k ⩾ 2 even
    % the curve b_i
    \draw[blue, thick]                 (\x,0)+(90:.35) arc[x radius=.6, y radius=.35, start angle=90, end angle=-270];
    \draw[blue, thick, -{>[scale=.5]}] (\x,0)+(90:.35) arc[x radius=.6, y radius=.35, start angle=90, end angle=-270];
    \draw[blue, thick]                 (\x,0)+(90:.35) node[above] {$c_{\i}$};
    \torushole{\x}{0}
  }
  \foreach \x/\i in {0/1, 1.5/0} { % c_k for k ⩽ 1
    % the curve a_i
    \draw[blue, thick, -{>[scale=.5]}]         (\x,-1)         arc[x radius=.1, y radius=.45, start angle=-90, end angle=0];
    \draw[blue, thick, line cap=round]         (\x,-.1)        arc[x radius=.1, y radius=.45, start angle=90,  end angle=0];
    \draw[blue, thick, line cap=round, dotted] (\x,-1)         arc[x radius=.1, y radius=.45, start angle=-90,  end angle=-270];
    \draw[blue]                                (\x,-.6)+(.1,0) node[right] {$c_{\i}$};
  }
  \foreach \i in {0,1,2} { \filldraw (4, 0)+({\i*.25}, 0) circle(0.5pt); }
  % the outer torus
  \draw[thick] (6.75, 1) -- (-.5,1) arc (90:270:1) -- (6.75,-1);
  % the boundary of the surface
  \draw[thick, line cap=round]         (6.75,1) arc[start angle=90, end angle=-90, y radius=1, x radius=.2];
  \draw[thick, line cap=round, dotted] (6.75,1) arc[start angle=90, end angle=270, y radius=1, x radius=.2];
\end{tikzpicture}
  \caption{The curves $c_0, c_1, \ldots, c_{2g} \subset \Sigma_g^1$ from the
  Dehn--Lickorish--Humphries generators.}
  \label{fig:humphreys-gens}
\end{figure}
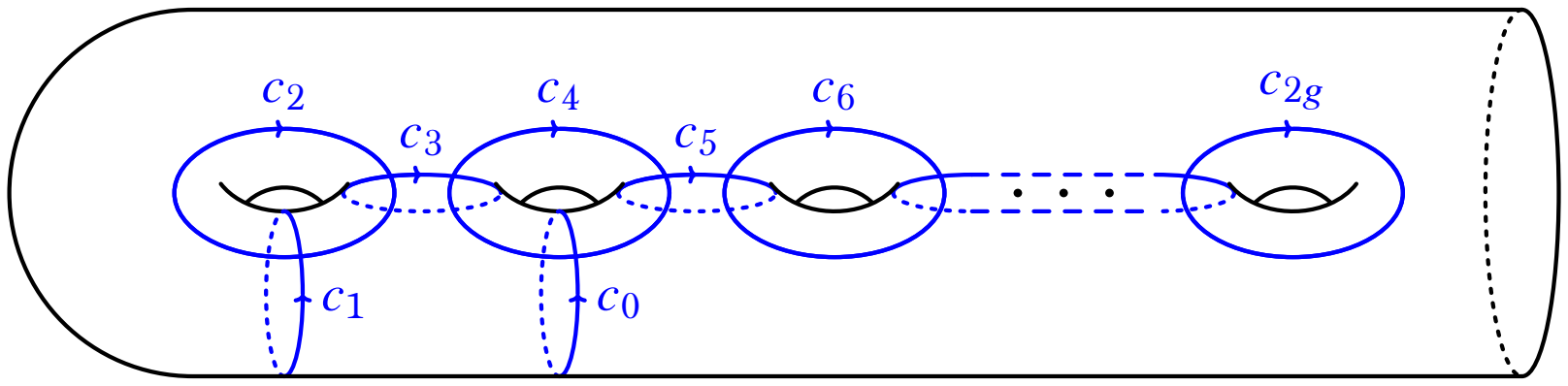

\begin{theorem}[Humphries \cite{humphries-79}]\label{thm:humphreis-generators}
  Let \(\Sigma\) be a genus \(g \ge 2\) surface with at most \(1\) boundary
  component. Then \(\Mod(\Sigma)\) is generated by the twists about the curves
  \(c_0, \ldots, c_{2g} \subset \Sigma\) in Figure~\ref{fig:humphreys-gens}.
\end{theorem}

\noindent
\begin{minipage}[c][5cm][s]{0.45\textwidth}
  \centering
  \begin{tikzpicture}
  \coordinate (A) at  (90:1.25);
  \coordinate (B) at (210:1.25);
  \coordinate (C) at (330:1.25);
  \coordinate (X) at  (90:1);
  \coordinate (Y) at (210:1);
  \coordinate (Z) at (330:1);
  \coordinate (AB) at ($(A)!0.5!(B)$);
  \coordinate (AC) at ($(A)!0.5!(C)$);
  \coordinate (BC) at ($(B)!0.5!(C)$);
  \draw[thick, line cap=round] (0,0) circle(1.9);
  \draw[thick, line cap=round] (X) circle(.15);
  \draw[thick, line cap=round] (Y) circle(.15);
  \draw[thick, line cap=round] (Z) circle(.15);
  \draw[blue, thick, rotate around={-30:(AB)}] (AB) ellipse (0.55 and 1.25);
  \draw[blue, thick, rotate around={30:(AC)}]  (AC) ellipse (0.55 and 1.25);
  \draw[blue, thick, rotate around={90:(AC)}]  (BC) ellipse (0.55 and 1.25);
  \draw[blue] (AB) node[left= 7mm]{$a$};
  \draw[blue] (AC) node[right=7mm]{$b$};
  \draw[blue] (BC) node[below=7mm]{$c$};
\end{tikzpicture}
  
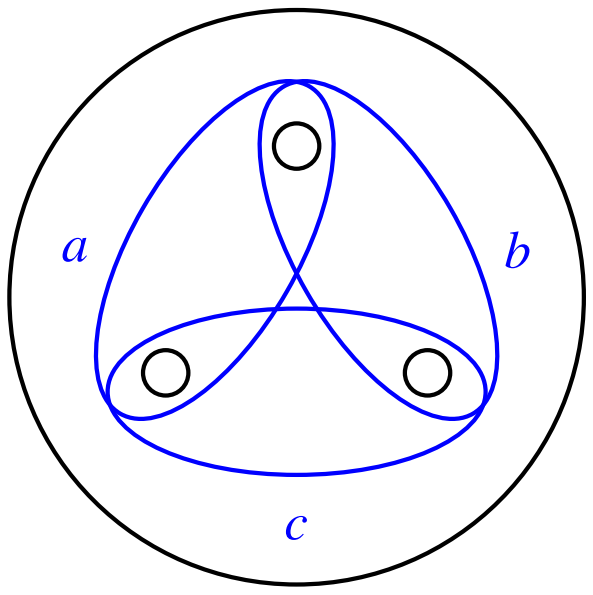
\captionof{figure}{The curves $a, b, c \subset S$.}
  \label{fig:lantern-rel}
\end{minipage}
\hfill
\begin{minipage}[c][5cm][s]{0.55\textwidth}
  \centering
  \begin{tikzpicture}[scale=1.25]
  \draw[white] (0, 1.5) -- (0, -1.5);
  % the torus holes
  \foreach \x/\i in {0/1, 1.5/2, 4/g} {
    % the curve b_i
    \draw[Red, thick]                 (\x,0)+(90:.35) arc[x radius=.6, y radius=.35, start angle=90, end angle=-270];
    \draw[Red, thick, -{>[scale=.5]}] (\x,0)+(90:.35) arc[x radius=.6, y radius=.35, start angle=90, end angle=-270];
    \draw[Red, thick]                 (\x,0)+(90:.35) node[above] {$b_{\i}$};
    % the curve a_i
    \draw[blue, thick, -{>[scale=.5]}]         (\x,-1)         arc[x radius=.1, y radius=.45, start angle=-90, end angle=0];
    \draw[blue, thick, line cap=round]         (\x,-.1)        arc[x radius=.1, y radius=.45, start angle=90,  end angle=0];
    \draw[blue, thick, line cap=round, dotted] (\x,-1)         arc[x radius=.1, y radius=.45, start angle=-90,  end angle=-270];
    \draw[blue]                                (\x,-.6)+(.1,0) node[right] {$a_{\i}$};
    \torushole{\x}{0}
  }
  \foreach \i in {0,1,2} { \filldraw (2.5, 0)+({\i*.25}, 0) circle(0.5pt); }
  % the outer torus
  \draw[thick] (5.25, 1) -- (-.5,1) arc (90:270:1) -- (5.25,-1);
  % the boundary of the surface
  \draw[thick, line cap=round]         (5.25,1) arc[start angle=90, end angle=-90, y radius=1, x radius=.2];
  \draw[thick, line cap=round, dotted] (5.25,1) arc[start angle=90, end angle=270, y radius=1, x radius=.2];
\end{tikzpicture}
  
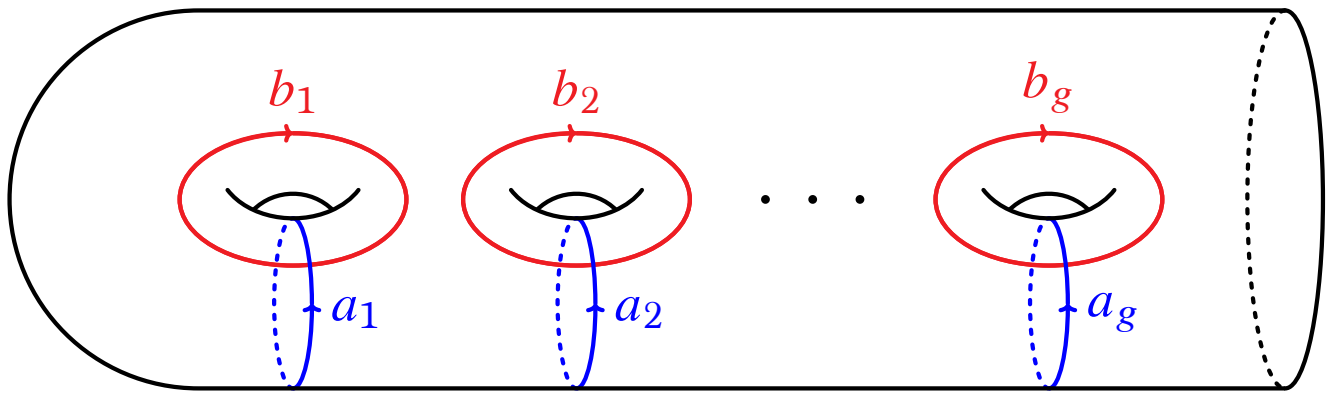
\captionof{figure}{A basis for the homology of $\Sigma_g^1$.}
  \label{fig:generators-of-homology}
\end{minipage}

The twits \(T_{c_0}, \ldots, T_{c_{2g}}\) from
Theorem~\ref{thm:humphreis-generators} are referred to as \emph{the
Dehn--Lickorish--Humphries generators of \(\Mod(\Sigma)\)}, where \(\Sigma =
\Sigma_g^1\) or \(\Sigma = \Sigma_g\). See
\cite[\textsection4.4.3]{farb-margalit} for a proof of the closed case.

Improving results of Hatcher--Thurston \cite{hatcher-thurston-80} and Harer
\cite{harer-83}, Wajnryb \cite{wajnryb-83, birman-wajnryb-94} produced a
remarkable finite presentation of \(\Mod(\Sigma)\), whose generators are the
Dehn--Lickorish--Humphries generators and whose relations can all be explained
in terms of the topology of \(\Sigma\). Here we collect these relations.

\begin{enumerate}
  \item \textbf{The conjugation relation.} Given \(a \subset \Sigma\) and
    \(f \in \Mod(\Sigma)\), \(T_{f(a)} = f T_a f^{-1}\).
  \item \textbf{The disjointness relation.} Given \(a, b \subset \Sigma\),
    \(T_a\) commutes with \(T_b\) if and only if \(|a \pitchfork b| = 0\),
    i.e. if and only if we can find disjoint representatives for \(a\) and
    \(b\).
  \item \textbf{The braid relation.} Given \(a, b \subset \Sigma\) with
    \(|a \pitchfork b| = 1\), \(T_a T_b T_a = T_b T_a T_b\).
  \item \textbf{The $k$-chain relations.} Supposed \(a_1, \ldots, a_k \subset
    \Sigma\) forms a \(k\)-chain: \(|a_i \pitchfork a_{i+1}| = 1\) for all
    \(i\), but \(|a_i \pitchfork a_j| = 0\) when \(|i - j| > 1\). Then
    \begin{align*}
      (T_{a_1} \cdots T_{a_k})^{2k + 2} & = T_d
      && \text{for } k \text{ even} \\
      (T_{a_1} \cdots T_{a_k})^{k + 1}  & = T_{d_1} T_{d_2}
      && \text{for } k \text{ odd},
    \end{align*}
    where \(d, d_1, d_2 \subset \Sigma\) denote the boundary components of a
  small closed neighborhood of \(a_1 \cup \cdots \cup a_k\). \item \textbf{The
    lantern relations.} Suppose \(S \subset \Sigma\) is an embedded \(4\)-holed
    sphere with \(\partial S = d_1 \cup d_2 \cup d_3 \cup d_4\). Let \(a, b, c
    \subset S\) be the curves from Figure~\ref{fig:lantern-rel}. Then \(T_a T_b
    T_c = T_{d_1} T_{d_2} T_{d_3} T_{d_4}\) in \(\Mod(\Sigma)\).
\end{enumerate}

Here a crucial observation is due: given nonseparating \(a, b \subset \Sigma\),
\(T_a\) and \(T_b\) are conjugate in \(\Mod(\Sigma)\). Indeed, we can always
find \(f \in \Mod(\Sigma)\) such that \(f(a) = b\), so that \(f T_a f^{-1} =
T_b\) by the conjugation relation. Together with
Theorem~\ref{thm:humphreis-generators}, this implies the Abelianization
\(\Mod(\Sigma_g^b)^{\operatorname{ab}} = \Mod(\Sigma_g^b)/[\Mod(\Sigma_g^b),
\Mod(\Sigma_g^b)]\) of \(\Mod(\Sigma_g^b)\) is cyclic. In fact,
\(\Mod(\Sigma_g^b)^{\operatorname{ab}}\) vanishes when \(g \ge 3\). These
groups are also known in the low-genus cases \cite{korkmaz-02}.

\begin{theorem}[Powell, \cite{powell-78}]\label{thm:ab-vanishes}
  Let \(\Sigma\) be a compact surface of genus \(g \ge 3\). Then
  \(\Mod(\Sigma)\) is a perfect group.
\end{theorem}

\subsection{The Torelli Group \& its Subgroups}
\label{sec:torelli}

Let \(\Sigma = \Sigma_g^1\) or \(\Sigma = \Sigma_g\) be a compact genus-\(g\)
surface with with at most one boundary component.

The natural action of \(\Diff(\Sigma, \partial \Sigma)\) on \(\Sigma\) induces
a \(\ZZ\)-linear action of \(\Mod(\Sigma)\) on the first homology group
\(H_1(\Sigma_g^1; \ZZ) = H_1(\Sigma_g; \ZZ)\). This is a rank-\(2g\) free
Abelian group, freely generated by the homology class of the oriented curves
\(a_1, \ldots, a_g, b_1, \ldots, b_g\) in
Figure~\ref{fig:generators-of-homology}.

We thus obtain a linear representation \(\Psi : \Mod(\Sigma) \to
\GL_{2g}(\ZZ)\), known as \emph{the symplectic representation}. Since elements
of \(\Diff(\Sigma, \partial \Sigma)\) preserve the orientation of \(\Sigma\),
\(\Psi(f)\) preserves the intersection pairing \(\langle \, , \rangle\) for all
\(f \in \Mod(\Sigma)\). In fact, the Dehn twist \(T_a\) about \(a \subset
\Sigma\) acts by the symplectic transvection \footnote{Here we view $a \subset
\Sigma$ as an element of $H_1(\Sigma; \ZZ)$ by choosing an orientation of this
curve. Notice, however, that (\ref{eq:transvection-formula}) is independent of
such a choice.}
\begin{equation}\label{eq:transvection-formula}
  \Psi(T_a) x = x + \langle a, x \rangle a \in H_1(\Sigma_g^1; \ZZ),
\end{equation}
which implies the image of \(\Psi\) is exactly the Siegel modular group
\(\Sp_{2g}(\ZZ)\).

Its kernel, denoted \(\mathcal{I}(\Sigma)\), is known as \emph{the Torelli
subgroup} of \(\Sigma\). Some of its elements include the following.

\begin{enumerate}
  \item \textbf{Bounding pair maps.} Given disjoint nonseparating curves \(a, b
    \subset \Sigma\) such that \(a \cup b\) bounds a closed subsurface
    \(\Sigma'\), the pair \((a, b)\) is called \emph{a bounding pair}
    (\emph{BP}) and \(T_aT_b^{-1}\) is called \emph{a bounding pair map}
    (\emph{BP map}). By (\ref{eq:transvection-formula}), \(\Psi(T_a)\) only
    depends on the homology class of \(a\). Thus \(T_aT_b^{-1} \in
    \mathcal{I}(\Sigma)\).

  \item \textbf{Separating Dehn twists.} Given some separating \(a \subset
    \Sigma_g\), \(T_a\) is called a \emph{separating Dehn twists}. Since \(a\)
    is separating, \(\langle a, x \rangle = 0\) for all \(x \in H_1(\Sigma;
    \ZZ)\) and so \(T_a \in \mathcal{I}(\Sigma)\) by
    (\ref{eq:transvection-formula}).

  \item \textbf{Simple intersection maps.} Given \(a, b \subset \Sigma\) with
    geometric intersection number \(2\) and algebraic intersection number
    \(\langle a, b \rangle = 0\), the pair \((a, b)\) is called \emph{a simple
    intersection pair} (\emph{SIP}) and the commutator \([T_a, T_b] = T_a T_b
    T_a^{-1} T_b^{-1}\) is called \emph{a simple intersection map} (\emph{SIP
    map}). Since \(\langle a, b \rangle = 0\), \(\Psi(T_a)\) and \(\Psi(T_b)\)
    commute by (\ref{eq:transvection-formula}), so that \([T_a, T_b] \in
    \mathcal{I}(\Sigma)\).
\end{enumerate}

When \(\Sigma = \Sigma_g^1\) has a single boundary component, we say a BP map
\(T_aT_b^{-1}\) (resp. a separating twist \(T_d\)) \emph{has genus \(g'\)} if
the component of \(\Sigma_g^1 \setminus (a \cup b)\) (resp. \(\Sigma_g^1
\setminus d\)) which does not contain \(\partial \Sigma_g^1\) has genus \(g'\).
When \(\Sigma = \Sigma_g\) is closed, we say \(T_aT_b^{-1}\) (resp. \(T_d\))
\emph{has genus \(g'\)} when \(g'\) is the smallest genus of a component of
\(\Sigma_g \setminus (a \cup b)\) (resp. \(\Sigma_g \setminus d\)). In these
cases, given \((a, b)\) and \((a', b')\) BPs of the same genus, we can always
find \(f \in \Mod(\Sigma)\) with \(f(a) = a'\) and \(f(b) = b'\). The
conjugation relation from \textsection\ref{sec:dehn-twists} then implies
\(T_aT_b^{-1}\) and \(T_{a'}T_{b'}^{-1}\) are conjugate in \(\Mod(\Sigma)\).
Likewise, two separating twists are conjugate if and only if they have the same
genus.

We say a SIP \((a, b)\) is \emph{nonseparating} if \(\Sigma \setminus (a \cup
b)\) is connected. We denote by \(\SIP(\Sigma) \le \mathcal{I}(\Sigma)\) the
subgroup generated by all SIP maps. This is a normal subgroup of
\(\Mod(\Sigma)\): given a SIP \((a, b)\) and \(f \in \Mod(\Sigma)\),
\[
  f [T_{a}, T_{b}] f^{-1}
  = [f T_{a} f^{-1}, f T_{b} f^{-1}]
  = [T_{f(a)}, T_{f(b)}] \in \SIP(\Sigma).
\]
The group \(\SIP_0(\Sigma) \le \SIP(\Sigma)\) generated by nonseparating SIP
maps is also a normal subgroup of \(\Mod(\Sigma)\), normally generated by a
single nonseparating SIP map.

Johnson \cite{johnson-83} established the following characterization of the
Torelli subgroup.

\begin{theorem}[Johnson, \cite{johnson-83}]\label{thm:torelli-generators}
  Let \(\Sigma = \Sigma_g\) or \(\Sigma = \Sigma_g^1\) be a compact surface
  of genus \(g \ge 3\) with at most one boundary component. The Torelli
  subgroup \(\mathcal{I}(\Sigma)\) is generated by finitely many genus-\(1\)
  bounding pair maps.
\end{theorem}

Johnson would then go on to compute the rational Abelianization
\(H_1(\mathcal{I}(\Sigma); \QQ) = \QQ \otimes_\ZZ
\mathcal{I}(\Sigma)^{\operatorname{ab}}\) of \(\mathcal{I}(\Sigma)\) as a
module over the group algebra \(\QQ[\Mod(\Sigma)]\) for \(\Sigma = \Sigma_g^1\)
or \(\Sigma = \Sigma_g\), showing, in particular, that
\(H_1(\mathcal{I}(\Sigma_g^1); \QQ) \cong \wedge^3 H_\QQ\) for \(H_\QQ =
H_1(\Sigma_g^1; \QQ)\). Moreover, Johnson realized the natural map
\(\mathcal{I}(\Sigma_g^1) \to H_1(\mathcal{I}(\Sigma_g^1); \QQ)\) by an
explicit homomorphism \(\tau : \mathcal{I}(\Sigma_g^1) \to \wedge^3 H_\ZZ\),
known as \emph{the Johnson homomorphism}. Its kernel \(\mathcal{K}(\Sigma) =
\ker \tau\) is known as \emph{the Johnson kernel}, and can be characterized as
follows.

\begin{theorem}[Johnson, \cite{johnson-85-1, johnson-85-2}]\label{thm:johnson-generators}
  Let \(\Sigma_g^1\) be a compact surface of genus \(g \ge 3\) with at most one
  boundary component. The Johnson kernel \(\mathcal{K}(\Sigma_g^1)\) is the
  subgroup generated by all separating Dehn twists. Moreover,
  \(\mathcal{K}(\Sigma_g^1)\) is generated by all genus-\(1\) and genus-\(2\)
  separating Dehn twists.
\end{theorem}

Another interesting subgroup of \(\mathcal{I}(\Sigma_g^1)\) is the so-called
\emph{Chillingworth subgroup} \(\Chill(\Sigma_g^1) = \ker (\Lambda \circ
\tau)\), where \(\Lambda : \wedge^3 H_\ZZ \twoheadrightarrow H_\ZZ\) denotes
the contraction with respect to the intersection pairing
\cite[Definition~2.6]{trapp}. This subgroup was studied in detail by Trapp
\cite{trapp}, who characterized it as the subgroup of mapping classes
preserving the isotopy class of a nonvanishing vector field (cf.
Theorem~\ref{thm:trapp-chill-characterization}). The following alternative
characterization follows from explicit computations involving the Johnson
homomorphism.

\begin{proposition}[\textsection3.3 \cite{childers-12}]\label{thm:chill-characterization}
  If \(g \ge 3\), then \(\Chill(\Sigma_g^1) = \langle \mathcal{K}(\Sigma_g^1),
  \SIP_0(\Sigma_g^1) \rangle\). In particular, \(\Chill(\Sigma_g^1)\) is
  generated by the following elements:
  \begin{enumerate}
    \item All genus-\(1\) and genus-\(2\) separating Dehn twists.
    \item All nonseparating SIP maps.
  \end{enumerate}
\end{proposition}

The following lemma is a well-known consequence of Johnson's description of
\(H_1(\mathcal{I}(\Sigma_g); \QQ)\). We include an elementary proof for
completeness.

\begin{lemma}\label{thm:torelli-invariant-homos}
  Let \(\phi : \mathcal{I}(\Sigma_g) \to \ZZ\) be a
  \(\Mod(\Sigma_g)\)-invariant group homomorphism: \(\phi(f h f^{-1}) =
  \phi(h)\) for all \(h \in \mathcal{I}(\Sigma_g)\) and \(f \in
  \Mod(\Sigma_g)\). Then \(\phi(h) = 0\) for all \(h\).
\end{lemma}

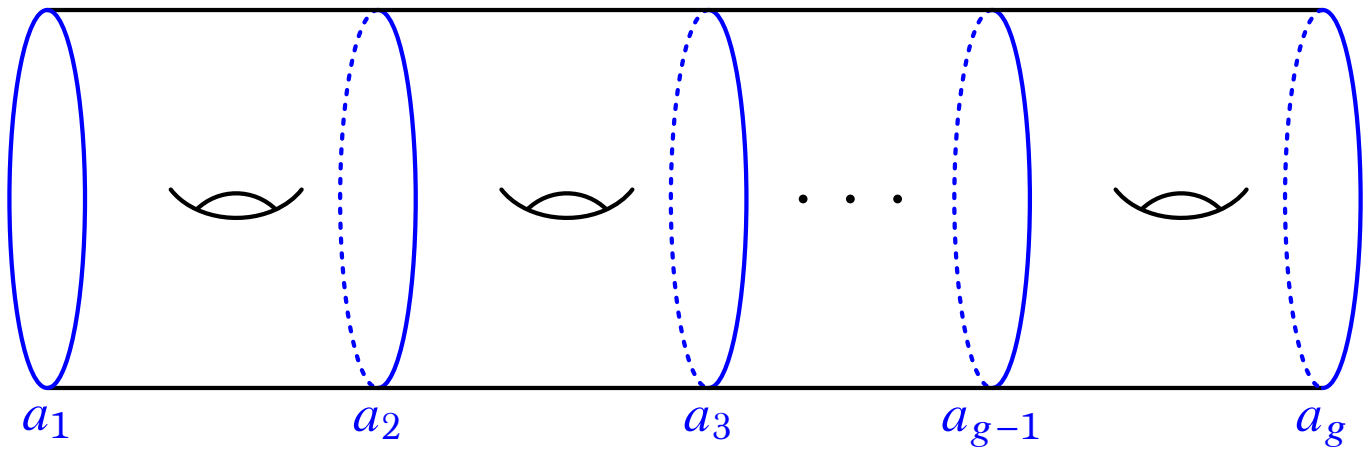
\begin{figure}
  \centering
  \begin{tikzpicture}[scale=1.25]
  \foreach \x/\i in {0.75/2, 2.5/3, 4/g-1} { % the middle curves
    \draw[blue, thick, line cap=round] (\x,1) arc[start angle=90, end angle=-90, y radius=1, x radius=.2]
                                       node[below]{$a_{\i}$};
    \draw[blue, thick, line cap=round, dotted] (\x,1) arc[start angle=90, end angle=270, y radius=1, x radius=.2];
  }
  % the outer surface
  \draw[thick, line cap=round] (5.75, 1) -- (-1, 1);
  \draw[thick, line cap=round] (5.75,-1) -- (-1,-1);
  \foreach \x in {0, 1.75, 5} { \torushole{\x}{0} }
  \foreach \i in {0,1,2} { \filldraw (3, 0)+({\i*.25}, 0) circle(0.5pt); }
  % the boundary curves
  \draw[blue, thick, line cap=round] (-1,1) arc[start angle=90, end angle=450, y radius=1, x radius=.2];
  \draw[blue]                        (-1,-1) node[below]{$a_1$};
  \draw[blue, thick, line cap=round] (5.75,1) arc[start angle=90, end angle=-90, y radius=1, x radius=.2]
                                     node[below]{$a_g$};
  \draw[blue, thick, line cap=round, dotted] (5.75,1) arc[start angle=90, end angle=270, y radius=1, x radius=.2];
\end{tikzpicture}
  \caption{The curves $a_1, \ldots, a_g \subset \Sigma_{g-1}^2$.}
  \label{fig:g-1-bounding-pairs}
\end{figure}

\begin{proof}
  By Theorem~\ref{thm:torelli-generators}, \(\phi\) is determined by
  \(\phi(T_aT_b^{-1})\), where \(a, b \subset \Sigma_g\) ranges through all
  genus-\(1\) bounding pair maps. Since any two genus-\(1\) bounding pair maps
  are conjugate in \(\Mod(\Sigma_g)\), \(\phi(T_a T_b^{-1}) = \phi(T_{a'}
  T_{b'}^{-1})\) for any two genus-\(1\) bounding pairs \(a, b \subset
  \Sigma_g\) and \(a', b' \subset \Sigma_g\). We may thus denote \(n =
  \phi(T_aT_b^{-1})\), where \(a, b \subset \Sigma_g\) is any genus-\(1\)
  bounding pair. We claim \((g - 1) n = 0\), so that \(n = 0\).

  To see this, identify \(\Sigma_g\) with the surface obtained from
  \(\Sigma_{g-1}^2\) by gluing its two boundary components. Consider the
  curves \(a_1, \ldots, a_g \subset \Sigma_{g-1}^2\) from
  Figure~\ref{fig:g-1-bounding-pairs}, which we view as curves in \(\Sigma_g\).
  Given \(i\) between \(1\) and \(g-1\), \(T_{a_i}T_{a_{i+1}}^{-1}\) is a
  genus-\(1\) bounding pair map. Since \(a_1 = a_g\) in \(\Sigma_g\), it
  follows \(1 = T_{a_1}T_{a_g}^{-1} =
  (T_{a_1}T_{a_2}^{-1})(T_{a_2}T_{a_3}^{-1}) \cdots (T_{a_{g-1}}
  T_{a_g}^{-1})\). Hence
  \(
    0
    = \phi(T_{a_1}T_{a_2}^{-1}) + \cdots + \phi(T_{a_{g-1}}T_{a_g}^{-1})
    = (g - 1) n
  \),
  as desired. We are done.
\end{proof}

The situation is more subtle in the setting of the Chillingworth subgroup.
Using characteristic classes of surface bundles, Morita
\cite[Theorem~5.3]{morita-89} constructed a nontrivial
\(\Mod(\Sigma_g^1)\)-invariant homomorphism \(\mathcal{K}(\Sigma_g^1) \to
\ZZ\), which he then related to the Casson invariant of homology \(3\)-spheres.
This map takes a separating twist of genus \(g'\) to the integer \(4g'(g' - 1)
\in 8 \ZZ\), and can be naturally extended to a \(\Mod(\Sigma_g^1)\)-invariant
homomorphism \(\delta : \Chill(\Sigma_g^1) \to \ZZ\)
\cite[\textsection5]{kosuge-26}. This is known as \emph{the Casson--Morita
homomorphism}.

Recently, Kosuge \cite{kosuge-26} determined the rational Abelianization of
\(\Chill(\Sigma_g^1)\) for \(g \ge 6\). In particular, it follows from his
description of \(H_1(\Chill(\Sigma_g^1); \QQ)\) that, when \(g \ge 6\), any
\(\Mod(\Sigma_g^1)\)-invariant homomorphism \(\Chill(\Sigma_g^1) \to \ZZ\) is
an integral multiple of \(\sfrac{1}{8} \delta\). The following consequence of
this fact remains true for small \(g \ge 3\).

\begin{lemma}\label{thm:casson-morita-homo}
  Let \(g \ge 3\) and \(\phi : \Chill(\Sigma_g^1) \to \ZZ\) be a
  \(\Mod(\Sigma_g^1)\)-invariant homomorphism. Then \(\phi(T_d) = 0\) for all
  separating \(d \subset \Sigma_g^1\) of genus \(1\).
\end{lemma}

\begin{proof}
  Let \(d \subset \Sigma_g^1\) and \(\phi\) be above. The lemma is a
  consequence of fact \(T_d^2 \in [\Chill(\Sigma_g^1), \Mod(\Sigma_g^1)]\) for
  \(g \ge 3\), which follows from the lantern relations --- although this is not
  so easy to see. See \cite[Lemma~2.11]{chen-chen-25} for a proof. Since
  \(\phi\) is \(\Mod(\Sigma_g^1)\)-invariant, \([\Chill(\Sigma_g^1),
  \Mod(\Sigma_g^1)] \le \ker \phi\) and so \(2 \phi(T_d) = \phi(T_d^2) = 0\).
  But then \(\phi(T_d) = 0\).
\end{proof}

\subsection{The Trapp representation}
\label{sec:simplectic-trapp-reps}

Denote by \(\Psi : \Mod(\Sigma_g) \to \Sp_{2g}(\ZZ)\) the symplectic
representation of \(\Mod(\Sigma_g)\). This is given by the action of
\(\Mod(\Sigma_g)\) on the first homology group \(H_\ZZ = H_1(\Sigma_g; \ZZ)\),
which we identify with \(\ZZ^{2g}\) using the symplectic basis \(a_1, b_1,
\ldots, a_g, b_g \in H_\ZZ\) from Figure~\ref{fig:generators-of-homology}.

Trapp \cite{trapp} considered a natural extension of this example, given as
follows. The action of \(\Diff(\Sigma_g^1, \partial \Sigma_g^1)\) on \(T^1
\Sigma_g^1\), the unit tangent bundle of \(\Sigma_g^1\), induces an action of
\(\Mod(\Sigma_g^1)\) on the first homology group \(\tilde H_\ZZ = H_1(T^1
\Sigma_g^1; \ZZ)\). Since \(\Sigma_g^1\) has nonempty boundary, its unit
tangent bundle is a trivial circle bundle \(T^1 \Sigma_g^1 \cong \mathbb{S}^1
\times \Sigma_g^1\). The group \(\tilde H_\ZZ\) is thus a free Abelian group of
rank \(2g + 1\). We then obtain a representation \(\tilde \Psi :
\Mod(\Sigma_g^1) \to \GL(\tilde H_\ZZ) \cong \GL_{2g+1}(\ZZ)\), known as
\emph{the Trapp representation}.

By extending scalars, we may view \(\tilde \Psi\) as a representation with
coefficients in any ring \(R\). This corresponds to the action of
\(\Mod(\Sigma_g^1)\) on \(\tilde H_R = H_1(T^1 \Sigma_g^1; R)\). It is also
interesting to consider the \emph{dual Trapp representation} \(\tilde \Psi^*
: \Mod(\Sigma_g^1) \to \GL(H_R^*)\), where \(H_R^* = \Hom_R(H_R, R)\) and
\(\tilde \Psi^*(f) \ell = \ell \circ \tilde \Psi(f^{-1})\). By the universal
coefficients theorem, this corresponds to the action of \(\Mod(\Sigma_g^1)\) on
\(H^1(T^1 \Sigma_g^1; R)\).

These (co)homology groups fit into the short exact sequences
\begin{align}
  \label{eq:trapp-seq}
  \begin{tikzcd}[ampersand replacement=\&, row sep=small]
    0          \rar \&
    R z        \rar \&
    \tilde H_R \rar \&
    H_R        \rar \&
    0
    \\
    0               \rar \&
    H_R^*        \rar \&
    \tilde H_R^* \rar \&
    R z^*           \rar \&
    0,
  \end{tikzcd}
\end{align}
where \(H_R = H_1(\Sigma_g^1; R)\), \(H_R^* = H^1(\Sigma_g^1; R)\), \(z \in
\tilde H_R\) denotes the fiber class and \(z^*\) denotes the generator of the
first cohomology of the fiber. By fixing an \(R\)-linear splitting \(s : H_R
\to \tilde H_R\) of (\ref{eq:trapp-seq}) we can lift the basis \(a_1, \ldots,
a_g, b_1, \ldots, b_g \in H_R\) to a basis \(z, s(a_1), \ldots, s(a_g), s(b_1),
\ldots, s(b_g) \in \tilde H_R\). In this basis,
\begin{equation}
  \label{eq:block-notation}
  \tilde \Psi(f) =
  \left(
  \begin{array}{c|c}
    1 & \langle c_s(f) | \\ \hline
    0 & \Psi(f)
  \end{array}
  \right)
  \; \forall f \in \Mod(\Sigma_g^1),
\end{equation}
where \(\langle x | : H_R \to R\) denotes the function \(\langle x |(y) =
\langle x, y \rangle\) and \(c_s : \Mod(\Sigma_g^1) \to H_R\) is some map.

An \(R\)-linear splitting \(s : H_R \to \tilde H_R\) of (\ref{eq:trapp-seq})
can be chosen, for example, by fixing a nonvanishing vector field \(X\) in
\(\Sigma_g^1\): take the splitting \(s_X\) which takes a class \(a = [\alpha]
\in H_R\) to the homology class of the curve \(t \mapsto
\sfrac{X_{\alpha(t)}}{\Vert X_{\alpha(t)} \Vert}\). Trapp studied the
relationship between the map \(e_X = c_{s_X}\) and the winding number of curves
on \(\Sigma_g^1\) with respect to \(X\), arriving at the following
characterization of \(\Chill(\Sigma_g^1)\).

\begin{theorem}[Trapp, Corollary~2.7 \cite{trapp}]\label{thm:trapp-chill-characterization}
  For \(g \ge 3\), \(\ker \tilde \Psi = \Chill(\Sigma_g^1)\).
\end{theorem}

This map \(e_X\) is not a group homomorphism but rather an \(H_R\)-valued
\(1\)-cocycle: \(e_X(f h) = e_X(f) + \Psi(f) e_X(h)\). Taking \(R = \ZZ\), a
nonvanishing vector field \(X\) thus defines a class \([e_X]\) in
\(H^1(\Mod(\Sigma_g^1); H_\ZZ)\), the first group cohomology group of
\(\Mod(\Sigma_g^1)\) with coefficients in \(H_\ZZ\) --- see \cite{brown} for a
definition. This group was first computed by Morita \cite{morita-93}, who
showed \(H^1(\Mod(\Sigma_g^1); H_\ZZ) \cong \ZZ\) is freely generated by the
class of the following \(1\)-cocycle.

\begin{figure}
  \centering
  \includegraphics{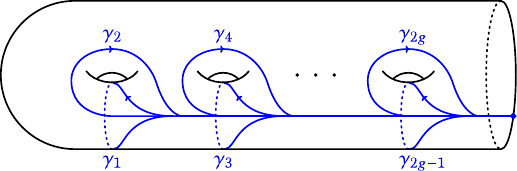}
  \caption{A set of free generators for $\pi_1(\Sigma_g^1, *)$.}
  \label{fig:free-group-basis}
\end{figure}

Fixing a base-point \(* \in \partial \Sigma_g^1\), \(\Mod(\Sigma_g^1)\) acts on
\(\pi_1 (\Sigma_g^1, *)\) by group automorphisms. Recall \(\pi_1 (\Sigma_g^1,
*)\) is a free group of rank \(2g\), freely generated by the oriented curves
\(\gamma_1, \ldots, \gamma_{2g} \subset \Sigma_g^1\) in
Figure~\ref{fig:free-group-basis}. Denote by \(\sfrac{\partial}{\partial
\gamma_j}\) the \emph{Fox derivative on the variable \(\gamma_j\)}, i.e. the
unique map \(\sfrac{\partial}{\partial \gamma_j} : \ZZ[\pi_1(\Sigma_g^1, *)]
\to \ZZ[\pi_1(\Sigma_g^1, *)]\) with \(\sfrac{\partial}{\partial \gamma_j}
\gamma_i = \delta_{i = j}\) and \(\sfrac{\partial}{\partial \gamma_j} u v =
(\sfrac{\partial}{\partial \gamma_j} u) + u \cdot \sfrac{\partial}{\partial
\gamma_j} v\). Denote by \(\exp : H_\ZZ \hookrightarrow \ZZ[H_\ZZ]^\times\) the
inclusion of \(H_\ZZ = \pi_1(\Sigma_g^1, *)^{\operatorname{ab}}\) in the
(multiplicative) group of units of its group ring, so that \(\exp(x + y) =
\exp(x) \cdot \exp(y)\).

\begin{proposition}[Morita, Proposition~6.15 \cite{morita-93}]\label{thm:morita-cocycle-description}
  Let \(g \ge 3\). Denote by \(\phi : \GL_{2g}(\ZZ[\pi_1 (\Sigma_g^1, *)]) \to
  \GL_{2g}(\ZZ[H_\ZZ])\) the natural homomorphism induced by the projection
  \(\pi_1 (\Sigma_g^1, *) \twoheadrightarrow H_\ZZ\). There is a
  \(1\)-cocycle \(k_0 : \Mod(\Sigma_g^1) \to H_\ZZ\) with
  \begin{equation}\label{eq:morita-cocycle-description}
    \exp(k_0(f))
    = \det \phi
    \left(
    \left(
    \frac{\partial f}{\partial \gamma_j}(\gamma_i)
    \right)_{ij}^\dagger
    \right),
  \end{equation}
  where \(A^\dagger\) denotes the conjugate transpose of \(A \in
  \GL_{2g}(\ZZ[\pi_1(\Sigma_g^1, *)])\) taken with respect of the involution
  \(\gamma \mapsto \gamma^{-1}\) of the group ring \(\ZZ[\pi_1 (\Sigma_g^1,
  *)]\). What is more, \(H^1(\Mod(\Sigma_g^1); H_\ZZ) = \ZZ \cdot [k_0]\) is
  an infinite cyclic group.
\end{proposition}

\begin{remark}
  In \cite[Proposition~6.15]{morita-93}, Morita's generating set for
  \(\pi_1(\Sigma_g^1, *)\) is slightly different from ours. However,
  Proposition~\ref{thm:morita-cocycle-description} remains true as stated. This
  is because changing the generating set \(\gamma_1, \ldots, \gamma_{2g}\) only
  changes the Fox Jacobian by\footnote{This follows from the
  noncommutative chain rule $\left(\sfrac{\partial f h}{\partial
  \gamma_j}(\gamma_i)\right)_{ij} = f \left(\sfrac{\partial h}{\partial
  \gamma_j}(\gamma_i)\right)_{ij} \cdot \left(\sfrac{\partial f}{\partial
  \gamma_j}(\gamma_i)\right)_{ij}$.}
  \[
    \left(\frac{\partial f}{\partial \gamma_j'}(\gamma_i')\right)_{ij}
    =
    f
    \left(
    \left(\frac{\partial \theta}{\partial \gamma_j}(\gamma_i)\right)_{ij}
    \right)
    \left(\frac{\partial f}{\partial \gamma_j}(\gamma_i)\right)_{ij}
    \left(\frac{\partial \theta}{\partial \gamma_j}(\gamma_i)\right)_{ij}^{-1},
  \]
  where \(\theta(\gamma_i) = \gamma_i'\) denotes the change of basis
  automorphism and \(f(A)\) denotes the matrix obtained by applying \(f\) to
  all entries of \(A \in \GL_{2g}(\ZZ[\pi_1(\Sigma_g^1, *)])\). Hence the
  corresponding \(1\)-cocycle only changes by a coboundary.

  We have chosen to work with this generating set because it is more suitable
  for the calculations in Lemma~\ref{thm:trapp-cocyclic-calculations} below.
  Namely, if \(c_0, \ldots, c_{2g} \subset \Sigma_g^1\) are the curves from
  Figure~\ref{fig:humphreys-gens}, the expressions we get when factoring the
  curves \(T_{c_k}(\gamma_j)\) as a product of the generators from
  Figure~\ref{fig:free-group-basis} are shorter than those one gets using
  Morita's generators.
\end{remark}

When restricted to \(\mathcal{I}(\Sigma_g^1)\), Morita's \(1\)-cocycle is none
other than \(-2 \Lambda \circ \tau\), where \(\tau : \mathcal{I}(\Sigma_g^1)
\to \wedge^3 H_\ZZ\) is the Johnson homomorphism and \(\Lambda : \wedge^3 H_\ZZ
\to H_\ZZ\) denotes the contraction with respect to the intersection pairing
\cite[Theorem~6.1]{morita-89-2}. As a consequence, \([e_X] = - [k_0]\) in
\(H^1(\Mod(\Sigma_g^1); H_\ZZ)\) for all \(X\). This can be checked, for
example, by showing \(e_X(f) = 2 \Lambda(\tau(f))\) for some \(f \in
\mathcal{I}(\Sigma_g^1)\): since any \(H_\ZZ\)-valued \(1\)-coboundary vanishes
on \(\mathcal{I}(\Sigma_g^1)\), \(k, k' : \Mod(\Sigma_g^1) \to H_\ZZ\) are
cohomologous \(1\)-cocycles if and only if \(k(f) = k'(f)\) for all \(f \in
\mathcal{I}(\Sigma_g^1)\).

This calculation was carried out by Trapp.

\begin{proposition}[Trapp, Proposition~2.9 \cite{trapp}]\label{thm:trapp-bounding-pair-calculation}
  Let \((a, b)\) be a genus-\(g'\) bounding pair, oriented in such a way that
  \(\partial \Sigma_g^1\) lies to the right of both \(a\) and \(b\). Then
  \(e_X(T_aT_b^{-1}) = 2g' \cdot a\) for all \(X\).
\end{proposition}

Using (\ref{eq:block-notation}) and Morita's description of the \(1\)-cocycle
\(k_0\), we can thus compute explicit matrices for the images \(\tilde
\Psi(T_{c_0}), \tilde \Psi(T_{c_1}), \ldots, \tilde \Psi(T_{c_{2g}})\) of the
Dehn--Lickorish--Humphries generators. We will use these matrices in
\textsection\ref{sec:alg-structure}.

\begin{lemma}\label{thm:trapp-cocyclic-calculations}
  Let \(c_0, c_1, \ldots, c_{2g}\) be the curves from the
  Dehn--Lickorish--Humphries generators, oriented as in
  Figure~\ref{fig:humphreys-gens}. Then there is a nonvanishing vector field
  \(X_0\) in \(\Sigma_g^1\) such that \(e_{X_0}(T_{c_0}) = 3 c_0\) and
  \(e_{X_0}(T_{c_k}) = (-1)^{k+1} c_i\) for \(k \ge 1\). In particular, in
  the basis for \(\tilde H_R\) induced by the splitting \(s_{X_0}\) we have
  \begin{align*}
    \tilde \Psi(T_{c_0}) & =
    \left(
    \begin{array}{c|c}
      1 & 3 \langle c_0 | \\ \hline
      0 & \Psi(T_{c_0})
    \end{array}
    \right) &
    \tilde \Psi(T_{c_k}) & =
    \left(
    \begin{array}{c|c}
      1 & (-1)^{k+1} \langle c_k | \\ \hline
      0 & \Psi(T_{c_k})
    \end{array}
    \right) \; \text{for } k \ge 1.
  \end{align*}
\end{lemma}

\begin{remark}
  We have verified, in a computer, that the matrices from
  Lemma~\ref{thm:trapp-cocyclic-calculations} indeed satisfy the relations from
  the Wajnryb presentation of \(\Mod(\Sigma_g^1)\).
\end{remark}

\begin{proof}[Proof of Lemma~\ref{thm:trapp-cocyclic-calculations}]
  We can always find \(X_0\) such that \(e_{X_0}(f) = - k_0(f)\) for all \(f \in
  \Mod(\Sigma_g^1)\), where \(k_0\) is the \(1\)-cocycle from
  Proposition~\ref{thm:morita-cocycle-description}. To compute
  \(k_0(T_{c_k})\), one must first draw the curves \(T_{c_k}(\gamma_i)\),
  decompose them as words in the generators \(\gamma_1, \ldots, \gamma_{2g} \in
  \pi_1(\Sigma_g^1, *)\), apply all Fox derivatives, then compute the resulting
  determinant. Here we record each of these steps.

  First,
  \begin{align*}
    T_{c_0}(\gamma_1) & = \gamma_3 \gamma_1 \gamma_3^{-1} &
    T_{c_0}(\gamma_2) & = \gamma_3 \gamma_2 \gamma_3^{-1} &
    T_{c_0}(\gamma_4) & = \gamma_3 \gamma_4               &
    T_{c_0}(\gamma_i) & = \gamma_i \text{ if } i \ne 1, 2, 4 \\
    T_{c_1}(\gamma_2) & = \gamma_1 \gamma_2 & && &&
    T_{c_1}(\gamma_i) & = \gamma_i \text{ if } i \ne 2.
  \end{align*}
  For \(k \ge 2\) even we have \(T_{c_k}(\gamma_{k-1}) = \gamma_k^{-1}
  \gamma_{k-1}\) and \(T_{c_k}(\gamma_i) = \gamma_i\) if \(i \ne k - 1\). For
  \(k \ge 2\) odd,
  \begin{align*}
    T_{c_k}(\gamma_{k-1}) & = \gamma_{k-1} \gamma_{k-2} \gamma_k^{-1} &
    T_{c_k}(\gamma_{k+1}) & = \gamma_k \gamma_{k-2}^{-1} \gamma_{k+1} &
    T_{c_k}(\gamma_i)     & = \gamma_i \text{ if } i \ne k \pm 1.
  \end{align*}

  % NOTE: it is nice to include this because it becomes clear
  %       where the 3 comes from in the formula for e_X₀(T₀) comes from
  Applying the Fox derivatives we arrive at
  \begin{align*}
    \left(
    \frac{\partial T_{c_0}}{\partial \gamma_j}(\gamma_i)
    \right)_{ij}
    & =
    \left(
    \begin{array}{c|c}
      \begin{matrix}
        \gamma_3 & 0        & 1 - \gamma_3\gamma_1\gamma_3^{-1} & 0 \\
               0 & \gamma_3 & 1 - \gamma_3\gamma_2\gamma_3^{-1} & 0 \\
               0 & 0        & 1                                 & 0 \\
               0 & 0        & 1                                 & \gamma_3
      \end{matrix}
      & 0
      \\ \hline
      0
      & 1
    \end{array}
    \right) &
    \left(
    \frac{\partial T_{c_1}}{\partial \gamma_j}(\gamma_i)
    \right)_{ij}
    & =
    \left(
    \begin{array}{c|c}
      \begin{matrix}
        1 & 0        \\
        1 & \gamma_1
      \end{matrix}
      & 0
      \\ \hline
      0
      & 1
    \end{array}
    \right)
    \end{align*}
    for \(k \le 1\) and
    \begin{align}
    \label{eq:fox-hessian-for-even}
    \left(
    \frac{\partial T_{c_k}}{\partial \gamma_j}(\gamma_i)
    \right)_{ij}
    & =
    \left(
    \begin{array}{c|c|c}
      1
      & 0
      & 0
      \\ \hline
      0
      &
      \begin{matrix}
        \gamma_k^{-1} & - \gamma_k^{-1} \\
                    0 & 1
      \end{matrix}
      & 0
      \\ \hline
      0
      & 0
      & 1
    \end{array}
    \right) & \text{for even } k \ge 2 \\
    \label{eq:fox-hessian-for-odd}
    \left(
    \frac{\partial T_{c_k}}{\partial \gamma_j}(\gamma_i)
    \right)_{ij}
    & =
    \left(
    \begin{array}{c|c|c}
      1
      & 0
      & 0
      \\ \hline
      0
      &
      \begin{matrix}
          1                         & 0 &  0                                        & 0 \\
          \gamma_{k-1}              & 1 &  -\gamma_{k-1} \gamma_{k-2} \gamma_k^{-1} & 0 \\
          0                         & 0 &  1                                        & 0 \\
        - \gamma_k\gamma_{k-2}^{-1} & 0 & 1                                         & \gamma_k\gamma_{k-2}^{-1}
      \end{matrix}
      & 0
      \\ \hline
      0
      & 0
      & 1
    \end{array}
    \right) & \text{for odd } k \ge 2.
  \end{align}

  Here the top-left entries in (\ref{eq:fox-hessian-for-even}) and
  (\ref{eq:fox-hessian-for-odd}) represent \((k-2)\times(k-2)\) and
  \((k-3)\times(k-3)\) identity blocks, respectively. The result now follows
  from (\ref{eq:morita-cocycle-description}).
\end{proof}

More generally, we have the following.

\begin{proposition}[Kasahara, Theorem~4.2 \cite{kasahara-23}]\label{thm:morita-cocycle-takes-twist-to-curve}
  Let \(g \ge 3\). Given any nonvanishing vector field \(X\) and \(a \subset
  \Sigma_g^1\), we can find an integer \(k \in \ZZ\) such that \(e_X(T_a) = k
  \cdot a \in H_\ZZ\).
\end{proposition}

Given \(\rho : \Mod(\Sigma) \to \GL_d(\QQ)\), \(\rho\) extends uniquely to
an algebra homomorphism \(\rho : \QQ[\Mod(\Sigma)] \to \End_\QQ(\QQ^d)\), where
\(\QQ[\Mod(\Sigma)]\) denotes the group algebra. In
\textsection\ref{sec:alg-structure} we will also make use of an explicit
computation of the images of the maps \(\tilde \Psi : \QQ[\Mod(\Sigma_g^1)] \to
\End_\QQ(\tilde H_\QQ)\) and \(\tilde \Psi^* : \QQ[\Mod(\Sigma_g^1)] \to
\End_\QQ(\tilde H_\QQ^*)\). We begin by recalling a well-known theorem in
representation theory. We say a representation \(\rho : G \to \GL_d(k)\) with
coefficients in a field \(k\) is \emph{irreducible} if \(k^d\) contains no
nontrivial proper \(G\)-invariant subspaces. We say \(\rho\) is
\emph{absolutely irreducible} if \(\rho\) remains irreducible after extending
scalars to the algebraic closure of \(k\).

\begin{example}
  The symplectic representation \(\Psi : \Mod(\Sigma_g^1) \to \Sp_{2g}(\ZZ)\)
  is absolutely irreducible over \(\QQ\).
\end{example}

\begin{theorem}[Burnside, Corollary~1.18 \cite{wehrfritz}]\label{thm:burnside-lemma}
  Let \(G\) be a group and \(k\) be a field. Fix \(\rho
  : G \to \GL_d(k)\). Then \(\rho\) is absolutely irreducible if and only if
  the map \(\rho : k[G] \to \End(k^d)\) is surjective.
\end{theorem}

We are now ready for the promised characterization of the images of \(\tilde
\Psi : \QQ[\Mod(\Sigma_g^1)] \to \End_\QQ(\tilde H_\QQ)\) and \(\tilde
\Psi^* : \QQ[\Mod(\Sigma_g^1)] \to \End_\QQ(\tilde H_\QQ^*)\).

\begin{lemma}\label{thm:psi-cross-agumentation-is-surjective}
  There exists \(a \in \QQ[\Mod(\Sigma_g^1)]\) with \(\varepsilon(a) = 1\) and
  \(\Psi(a) = 0\).
\end{lemma}

\begin{proof}
  Let \(a_1, b_1, \ldots, a_g, b_g \subset \Sigma_g^1\) denote the curves from
  Figure~\ref{fig:generators-of-homology} and
  \[
    a
    = 1 + (N_{a_1}N_{b_1} + N_{b_1}N_{a_1})
    + \cdots
    + (N_{a_g}N_{b_g} + N_{b_g}N_{a_g})
    \in \QQ[\Mod(\Sigma_g^1)],
  \]
  where \(N_{a_i} = T_{a_i} - 1 \in \QQ[\Mod(\Sigma_g^1)]\).

  It is clear \(\varepsilon(a) = 1\). Using the transvection formula
  (\ref{eq:transvection-formula}), one can readily check
  \begin{align*}
    \Psi(N_{a_i}N_{b_i} + N_{b_i}N_{a_i}) a_i & = - a_i                  \\
    \Psi(N_{a_i}N_{b_i} + N_{b_i}N_{a_i}) b_i & = - b_i                  \\
    \Psi(N_{a_i}N_{b_i} + N_{b_i}N_{a_i}) a_j & = 0 \text{ for } j \ne i \\
    \Psi(N_{a_i}N_{b_i} + N_{b_i}N_{a_i}) b_j & = 0 \text{ for } j \ne i
  \end{align*}
  and so
  \(
    \Psi(
      (N_{a_1}N_{b_1} + N_{b_1}N_{a_1})
      + \cdots
      + (N_{a_g}N_{b_g} + N_{b_g}N_{a_g})
    ) = -1
  \),
  as desired. We are done.
\end{proof}

\begin{proposition}\label{thm:image-trapp-homos}
  The image of \(\tilde \Psi : \QQ[\Mod(\Sigma_g^1)] \to \End(\tilde
  H_\QQ)\) is \(\End(\tilde H_\QQ)_{\QQ z}\), the subalgebra of operators
  preserving the line spanned by the fiber class \(z \in \tilde H_\QQ\). The
  image of \(\tilde \Psi^* : \QQ[\Mod(\Sigma_g^1)] \to \End(\tilde
  H_\QQ^*)\) is \(\End(\tilde H_\QQ^*)_{H_\QQ^*}\).
\end{proposition}

\begin{proof}
  We begin by computing \(\range (\tilde \Psi : \QQ[\Mod(\Sigma_g^1)] \to
  \End(\tilde H_\QQ))\). It is clear \(\range \tilde \Psi \le
  \End(\tilde H_\QQ)_{\QQ z}\). Indeed, \(\tilde \Psi(f) z = z\) for all
  \(f \in \Mod(\Sigma_g^1)\). Hence \(\tilde \Psi(a) = \varepsilon(a) z\) for
  all \(a \in \QQ[\Mod(\Sigma_g^1)]\).

  To see that \(\range \tilde \Psi\) is all of \(\End(\tilde H_\QQ)_{\QQ
  z}\), fix a nonvanishing vector field \(X\) of \(\Sigma_g^1\) and consider
  the associated linear section \(H_\QQ \to \tilde H_\QQ\). We may then
  represent some \(A \in \End(\tilde H_\QQ)_{\QQ z}\) as
  \[
    A
    =
    \left(
    \begin{array}{c|c}
      \lambda & \ell   \\ \hline
            0 & \bar A
    \end{array}
    \right),
  \]
  in the notation of (\ref{eq:block-notation}), where \(\lambda \in \CC\),
  \(\ell \in H_\QQ^*\) and \(\bar A\) is the operator induced by \(A\) on
  \(H_\QQ = \tilde H_\QQ/\QQ z\). We must show that any such \(A\) lies in
  \(\range \tilde \Psi\).

  First, given \(a \in \QQ[\Mod(\Sigma_g^1)]\),
  \[
    \tilde \Psi(a)
    =
    \left(
    \begin{array}{c|c}
      \varepsilon(a) & \ell  \\ \hline
                   0 & \Psi(a)
    \end{array}
    \right)
  \]
  for some \(\ell \in H_\QQ^*\) by (\ref{eq:block-notation}). Since \(\Psi\)
  is absolutely irreducible, given \(\bar A \in \End(H_\QQ)\) we can find \(a
  \in \QQ[\Mod(\Sigma_g^1)]\) with \(\Psi(a) = A\)
  (Theorem~\ref{thm:burnside-lemma}). In particular, we can find \(\ell \in
  H_\QQ^*\) with
  \[
    \left(
    \begin{array}{c|c}
      \varepsilon(a) & \ell \\ \hline
                   0 & \bar A
    \end{array}
    \right)
    \in \range \tilde \Psi.
  \]

  But by Lemma~\ref{thm:psi-cross-agumentation-is-surjective},
  \[
    \left(
    \begin{array}{c|c}
      1 & \ell' \\ \hline
      0 & 0
    \end{array}
    \right)
    \in \range \tilde \Psi.
  \]
  for some \(\ell' \in H_\QQ^*\). This implies that, given \(\lambda \in
  \QQ\) and \(\bar A \in \End(H_\QQ)\), we can find \(\ell \in H_\QQ^*\)
  such that
  \[
    \left(
    \begin{array}{c|c}
      \lambda & \ell \\ \hline
            0 & \bar A
    \end{array}
    \right)
    \in \range \tilde \Psi.
  \]
  It thus suffices to show
  \[
    \left(
    \begin{array}{c|c}
      0 & \ell \\ \hline
      0 & 0
    \end{array}
    \right)
    \in \range \tilde \Psi
  \]
  for all \(\ell \in H_\QQ^*\). But this is clear from
  Proposition~\ref{thm:trapp-bounding-pair-calculation}:
  \[
    \left(
    \begin{array}{c|c}
      0 & 2 \langle a | \\ \hline
      0 & 0
    \end{array}
    \right)
    = \tilde \Psi(T_aT_b^{-1} - 1)
    \in \range \tilde \Psi
  \]
  for every genus-\(1\) bounding pair \((a, b)\) in \(\Sigma_g^1\). Since
  \(H_\QQ^*\) is spanned by the \(2 \langle a |\), the result follows.

  The proof of the fact \(\range (\tilde \Psi^* : \QQ[\Mod(\Sigma_g^1)] \to
  \End(\tilde H_\QQ^*)) = \End(\tilde H_\QQ^*)_{H_\QQ^*}\) goes along
  the same lines. Alternatively, since \(\Mod(\Sigma_g^1)\) spans
  \(\QQ[\Mod(\Sigma_g^1]\),
  \[
    \begin{split}
      \range
      (\tilde \Psi^* : \QQ[\Mod(\Sigma_g^1)] \to \End_\QQ(\tilde H_\QQ^*))
      & = \{ A^* : A \in
          \range (\tilde \Psi : \QQ[\Mod(\Sigma_g^1)] \to \End_\QQ(\tilde H_\QQ))
        \} \\
      & = \End_\QQ(\tilde H_\QQ^*)_{H_\QQ^*},
    \end{split}
  \]
  where \(A^* : H_\QQ^* \to H_\QQ^*\) denotes the operator \(A^* \ell =
  \ell \circ A\).
\end{proof}

\subsection{Low-dimensional representations}
\label{sec:low-dim-reps}

Given a compact genus-\(g\) surface \(\Sigma\), denote by \(\Psi : \Mod(\Sigma)
\to \Sp_{2g}(\ZZ)\) the representation obtained by composing \(\Psi :
\Mod(\Sigma_g) \to \Sp_{2g}(\ZZ)\) with the natural homomorphism \(\Mod(\Sigma)
\to \Mod(\Sigma_g)\), where \(\Sigma_g\) is identified with the surface
obtained from \(\Sigma\) by capping all boundary components with disks. We
call this representation \emph{the symplectic representation} of
\(\Mod(\Sigma)\).

Korkmaz \cite{korkmaz-23} characterized \(\Psi\) as the smallest nontrivial
representation of \(\Mod(\Sigma)\).

\begin{theorem}[Korkmaz, Theorems~1 \& 2 \cite{korkmaz-23}]\label{thm:korkmaz-main-thms}
  Let \(\Sigma\) be a compact surface of genus \(g \ge 3\) and \(\rho :
  \Mod(\Sigma) \to \GL_d(\CC)\). If \(d < 2g\) then \(\rho\) is trivial. If \(d
  = 2g\) then \(\rho\) is either trivial or conjugate to \(\Psi : \Mod(\Sigma)
  \to \Sp_{2g}(\ZZ)\).
\end{theorem}

Korkmaz also established the following general criteria for the triviality of
representations.

\begin{lemma}[Flag triviality criterion, Lemma~7.1 \cite{korkmaz-23}]\label{thm:korkmaz-triviality-criteria}
  Let \(\Sigma\) be a compact surface of genus \(g \ge 3\) and \(\rho :
  \Mod(\Sigma) \to \GL_d(\CC)\). Suppose there exists a
  \(\Mod(\Sigma)\)-invariant flag
  \[
    0 \le W_1 \le W_2 \le \cdots \le W_k = \CC^d
  \]
  such that the representations \(\Mod(\Sigma) \to \GL(W_{k+1}/W_k)\) are
  trivial for all \(k\). Then \(\rho\) is trivial.
\end{lemma}

As it turns out, invariant flags are pervasive. This is because of the
following principle. Fix \(\rho : \Mod(\Sigma) \to \GL_d(\CC)\) and \(a \subset
\Sigma\) be nonseparating. Denote \(E_{k, \lambda}^a = \ker (\rho(T_a) -
\lambda)\). The complement \(\Sigma_a\) of a small (open) neighborhood of \(a\)
is a compact, connected surface of genus \(g - 1\) with two addition boundary
components, one for each side of \(a\). Given \(f \in \Mod(\Sigma_a)\), its
image under the map \(\phi : \Mod(\Sigma_a) \to \Mod(\Sigma)\) is supported on
\(\Sigma_a\) and thus fixes \(a\): \((\phi(f))(a) = a\). In particular,
\(\phi(\Mod(\Sigma_a))\) commutes with \(T_a\).

This implies \(\phi(\Mod(\Sigma_a))\) preserves the partial flag
\begin{equation}\label{eq:eispaces-flag}
  0 \le E_{1, \lambda}^a \le E_{2, \lambda}^a \le \cdots \le E_{d, \lambda}^a,
\end{equation}
where \(E_\lambda^a = E_{1, \lambda}^a\) is the \(\lambda\)-eigenspace of
\(\rho(T_a)\) and \(E_{d, \lambda}^a\) is its generalized
\(\lambda\)-eigenspace. We thus obtain linear representations
\(\rho_\lambda : \Mod(\Sigma_a) \to \GL(E_\lambda^a)\) and \(\bar \rho_\lambda
: \Mod(\Sigma_a) \to \GL(\CC^d/E_\lambda^a)\) for every \(\lambda\). Since
\(\Sigma_a\) is a surface of genus \(g - 1\), this general principle
allows us to perform induction arguments on the genus of \(\Sigma\).

This has proved a surprisingly powerful technique. Following Korkmaz'
classification of representations of dimension \(\le 2g\) for \(g \ge 3\)
(Theorem~\ref{thm:korkmaz-main-thms}), Kasahara \cite{kasahara-23} used these
ideas to classify all representations of dimension \(2g + 1\). Recently,
Kaufmann--Salter--Zhang--Zhong \cite{kaufmann-25} extended this classification
to representations of dimension \(\le 3g - 3\).

\begin{theorem}[Kaufmann--Salter--Zhang--Zhong, Theorem~A \cite{kaufmann-25}]\label{thm:3g-3-reps}
  Let \(g \ge 4\) and \(\Sigma\) be a compact surface of genus \(g\) with at
  most one boundary component. Fix \(\rho : \Mod(\Sigma) \to \GL_d(\CC)\) with
  \(d \le 3g - 3\). Then \(\rho\) is either trivial or conjugate to a direct
  sum of a trivial representation with \(\Psi\), \(\tilde \Psi\) or \(\tilde
  \Psi^*\). If \(\Sigma\) is closed, then the latter two cases cannot occur.
\end{theorem}

In all of these results, establishing the unipotency of low-dimensional
representations is a crucial step. Recall that we say \(\rho : \Mod(\Sigma) \to
\GL_d(\CC)\) is \emph{unipotent} if \(\rho(T_a)\) is unipotent for some (and
hence all) nonseparating simple closed curve \(a \subset \Sigma\). In this
case, \(E_{d, 1}^a = \CC^d\) and the flag (\ref{eq:eispaces-flag}) is total.

\begin{proposition}[Kaufmann--Salter--Zhang--Zhong, Proposition~6.1 \cite{kaufmann-25}]\label{thm:low-dim-reps-are-unipotent}
  Let \(g \ge 4\) and \(\rho : \Mod(\Sigma_g^1) \to \GL_d(\CC)\) with \(d \le
  4g - 3\). Then \(\rho\) is unipotent.
\end{proposition}

Kaufmann--Salter--Zhang--Zhong introduced the notion of \emph{bi-affine
representations} of \(\Mod(\Sigma)\) and showed any representation of dimension
\(\le 4g - 1\) is bi-affine. Furthermore, they went on to classified all
bi-affine representations of the mapping class group. In
\textsection\ref{sec:4g-4-reps} we will make use of the following criteria
they developed.

\begin{proposition}[Kaufmann--Salter--Zhang--Zhong, Corollary~4.7 \&
  Proposition~5.4 \cite{kaufmann-25}]\label{thm:classification-of-low-dim-biaffine}
  Let \(g \ge 3\) and \(\rho : \Mod(\Sigma_g^1) \to \GL_d(\CC)\) be unipotent
  with \(d \le 4g - 1\). Assume \(\mathcal{K}(\Sigma_g^1) \le \ker \rho\). Then
  \(\rho\) is either trivial or conjugate to a direct sum of a trivial
  representation with \(\Psi\), \(\tilde \Psi\) or \(\tilde \Psi^*\).
\end{proposition}

We will also make use of the following handy lemma.

\begin{lemma}[Korkmaz, Lemma~4.3 \cite{korkmaz-23}]\label{thm:eigenspace-pair-is-invariant}
  Let \(\Sigma\) be a compact surface of genus \(g \ge 2\) and \(\rho :
  \Mod(\Sigma) \to \GL_d(\CC)\). Fix two nonseparating curves \(a, b \subset
  \Sigma\) intersecting at a single point and suppose \(E_\lambda^a =
  E_\lambda^b\). Then \(E_\lambda^a\) is a \(\Mod(\Sigma)\)-invariant subspace.
\end{lemma}

Recently, the author established a lower bound for \(\dim E_1^a\) when \(g \ge
4\) and \(d \le 4g - 5\). The author would then go on to use this lower bound
to show any representation of dimension \(\le 4g - 5\) must annihilate the
subgroup \(\SIP_0(\Sigma)\) normally generated by a nonseparating SIP
\cite[Theorem~1]{brevidelli-25}.

\begin{proposition}[Brevidelli, Proposition~4.2 \cite{brevidelli-25}]\label{thm:low-dim-reps-are-order-2-unipotent-1}
  Let \(\Sigma\) be a compact surface of genus \(g \ge 4\) and \(\rho :
  \Mod(\Sigma) \to \GL_d(\CC)\) with \(d \le 4g - 5\). Then \(\codim E_1^a < 2g
  - 2\), where \(a \subset \Sigma\) is nonseparating and \(E_1^a = \ker
  (\rho(T_a) - 1)\). In particular, the representation \(\bar \rho_1 :
  \Mod(\Sigma_a) \to \GL(\CC^d/E_1^a)\) defined above is trivial.
\end{proposition}

Note that, given \(f \in \Mod(\Sigma_a)\),
\begin{equation}\label{eq:order-2-unipotent-equiv}
  \begin{split}
    \bar \rho_1(f) = 1
    & \iff \bar \rho_1(f) \cdot (v + E_1^a) = \rho(f) v + E_1^a = v + E_1^a
      \; \forall v \in \CC^d \\
    & \iff (\rho(f) - 1)v \in E_1^a \; \forall v \in \CC^d \\
    & \iff (\rho(T_a) - 1)(\rho(f) - 1) = 0.
  \end{split}
\end{equation}
In particular, Proposition~\ref{thm:low-dim-reps-are-order-2-unipotent-1}
implies the following.

\begin{corollary}[Brevidelli, Corollary~4.3 \cite{brevidelli-25}]\label{thm:low-dim-reps-are-order-2-unipotent-2}
  Let \(\Sigma\) be a compact surface of genus \(g \ge 4\) and \(\rho :
  \Mod(\Sigma) \to \GL_d(\CC)\) with \(d \le 4g - 5\). Then \((\rho(T_a) -
  1)(\rho(T_b) - 1) = 0\) for all nonseparating \(a, b \subset \Sigma\) with
  geometric intersection number \(|a \pitchfork b| = 0\).
\end{corollary}

\section{Order-$2$ unipotent representations}
\label{sec:order-2-unipotent-reps}

Let \(\Sigma\) be a compact surface of genus \(g\) and \(a \subset \Sigma\) be
nonseparating. In this section we introduce the notion of \emph{order-\(2\)
unipotent representations} and study their kernels
(Theorem~\ref{thm:kernel-of-*-reps}).

In the study of the so-called \emph{homological representations} of
\(\Mod(\Sigma)\), it is common to consider representations with coefficients in
the group algebras \(\ZZ[G]\) and \(\QQ[G]\), where \(G\) is some quotient of
the surface braid group \(B_n(\Sigma)\) --- see, for example,
\cite{blanchet-25-1, blanchet-25-2, martel-detcherry-24}. For this reason, in
this section we will work in the more general setting of representations
\(\Mod(\Sigma) \to \GL_d(R)\) with coefficients in a (possibly noncommutative)
ring \(R\).

Following the author's recent work \cite{brevidelli-25}, we consider the
following definition.

\begin{definition}\label{thm:order-2-unipotent-def}
  Given a surface \(\Sigma\) and unital ring \(R\), we say \(\rho :
  \Mod(\Sigma) \to \GL_d(R)\) is an \emph{order-\(2\) unipotent representation}
  if
  \begin{equation}\label{eq:anihilation}
    (\rho(T_a) - 1)(\rho(T_b) - 1) = 0
    \tag{$\ast$}
  \end{equation}
  for all \(a, b \subset \Sigma\) nonseparating with geometric intersection
  number \(|a \pitchfork b| = 0\).
\end{definition}

Note that \(|a \pitchfork a| = 0\) for all \(a \subset \Sigma\), so that we may
take \(b = a\) in (\ref{eq:anihilation}). This implies that if \(\rho\)
satisfies (\ref{eq:anihilation}) then \(\rho(T_a)\) is a unipotent matrix with
\((\rho(T_a) - 1)^2 = 0\). However, we \emph{do not} claim the converse
holds: there may be representations such that \(\rho(T_a)\) is unipotent and
\((\rho(T_a) - 1)^2 = \), but \(\rho\) is not ``unipotent of order \(2\)'' in
the sense of Definition~\ref{thm:order-2-unipotent-def}.

\begin{example}\label{thm:symplectic-trapp-are-order-2-unipotent}
  Using the transvection formula (\ref{eq:transvection-formula}), one can
  readily check that the symplectic representation \(\Psi : \Mod(\Sigma_g) \to
  \Sp_{2g}(\ZZ)\) is an order-\(2\) unipotent representation: given \(a, b
  \subset \Sigma_g\) nonseparating and disjoint,
  \[
    (\Psi(T_a) - 1)(\Psi(T_b) - 1) x
    = (\Psi(T_a) - 1)(\langle b, x \rangle b)
    = \langle b, x \rangle \cdot \cancel{\langle a, b \rangle} a
    = 0.
  \]
  Similarly, \(\tilde \Psi : \Mod(\Sigma_g^1) \to \GL(\tilde H_\ZZ)\) and
  \(\tilde \Psi^* : \Mod(\Sigma_g^1) \to \GL(\tilde H_\ZZ^*)\) are
  order-\(2\) unipotent representations by (\ref{eq:block-notation}) and
  Proposition~\ref{thm:morita-cocycle-takes-twist-to-curve}.
\end{example}

\begin{example}\label{thm:trivial-quotient-is-order-2-unipotent}
  If light of (\ref{eq:order-2-unipotent-equiv}) and
  Theorem~\ref{thm:lickorish-generators}, \(\rho : \Mod(\Sigma) \to
  \GL_d(\CC)\) is unipotent of order \(2\) if and only if \(\bar \rho_1 :
  \Mod(\Sigma_a) \to \GL(\CC^d/E_1^a)\) is trivial.
\end{example}

\begin{example}\label{thm:low-dim-reps-are-order-2-unipotent-example}
  Let \(\rho : \Mod(\Sigma) \to \GL_d(\CC)\) and \(E_1^a = \ker (\rho(T_a) -
  1)\) as before, where \(a \subset \Sigma\) is nonseparating. Assume \(g \ge
  4\) and \(\codim E_1^a < 2g - 2\). Then \(\bar \rho_1 : \Mod(\Sigma_a) \to
  \GL(\CC^d/E_1^a)\) is trivial by Theorem~\ref{thm:korkmaz-main-thms} and so
  \(\rho\) is an order-\(2\) unipotent representation. In particular, any
  representation \(\rho\) of dimension \(\le 4g - 5\) is unipotent of order
  \(2\) (Corollary~\ref{thm:low-dim-reps-are-order-2-unipotent-2}). This
  gives an alternative proof of the fact \(\Psi\), \(\tilde \Psi\) and \(\tilde
  \Psi^*\) are unipotent of order \(2\).
\end{example}

We now discuss an alternative point of view for order-\(2\) unipotent
representation. Given any \(\rho : \Mod(\Sigma_g^1) \to \GL_d(R)\), \(\rho\)
extends uniquely to an algebra homomorphism \(\rho : R[\Mod(\Sigma_g^1)] \to
\End_R(R^d)\), where \(R[\Mod(\Sigma_g^1)]\) denotes the group algebra. It is
clear from (\ref{eq:anihilation}) that \(\rho\) is an order-\(2\) unipotent
representation if an only if this map factors through the quotient
\[
  \mathfrak{A}_R(\Sigma) = R[\Mod(\Sigma)] /( (T_a - 1)(T_b - 1) = 0
                                     \;|\; a, b \subset \Sigma
                                     \; \text{nonseparating},
                                        | a \pitchfork b | = 0).
\]

This is a unital \(R\)-algebra which inherits a natural augmentation and an
involution from \(R[\Mod(\Sigma)]\). Indeed, denoting by \(\varepsilon :
R[\Mod(\Sigma)] \to R\) the standard augmentation, it follows from the fact
\(\varepsilon((T_a - 1)(T_b - 1)) = 0\) that \(\varepsilon\) factors through
the quotient \(\mathfrak{A}_R(\Sigma)\). In an abuse of notation, we denote the
resulting augmentation \(\mathfrak{A}_R(\Sigma) \to R\) by \(\varepsilon\) as
well.
Likewise, if \(a, b \subset \Sigma\) are nonseparating and disjoint then
\[
  \begin{split}
    ((T_a - 1)(T_b - 1))^\dagger
    & = T_b^{-1} (T_b - 1)(T_a - 1) T_a^{-1} \\
    & \in ( (T_{a'} - 1)(T_{b'} - 1) = 0 \;|\; a', b' \subset \Sigma
                                            \; \text{nonseparating and disjoint}),
  \end{split}
\]
where \(-^\dagger : R[\Mod(\Sigma)] \to R[\Mod(\Sigma)]\) denotes the
involution \(f^\dagger = f^{-1}\). Hence \(-^\dagger\) factors through
\(\mathfrak{A}_R(\Sigma)\). Again, we denote the resulting involution of
\(\mathfrak{A}_R(\Sigma)\) by \(-^\dagger\) as well.

We denote by \(\Phi : \Mod(\Sigma) \to \mathfrak{A}_R(\Sigma)^\times\) the
projection of \(\Mod(\Sigma)\) to the group of units of
\(\mathfrak{A}_R(\Sigma)\). It follows from (\ref{eq:anihilation}) that \(\rho
: \Mod(\Sigma) \to \GL_d(\CC)\) is an order-\(2\) unipotent representation if
and only if \(\rho\) factors through \(\Phi\), in the sense that \(\rho = \rho'
\circ \Phi\) for some \(\rho' : \mathfrak{A}_R(\Sigma)^\times \to \GL_d(\CC)\).
For this reason, we refer to \(\Phi : \Mod(\Sigma) \to
\mathfrak{A}_R(\Sigma)^\times\) as \emph{the universal order-\(2\) unipotent
representation}. In this section we establish our characterization of \(\ker
\Phi\).

\begin{theorem}[Theomre~\ref{thm:quotient-algebra-rep-kernel}]\label{thm:quotient-algebra-rep-kernel-real}
  Let \(g \ge 3\), \(\Sigma = \Sigma_g^1\) and \(R\) be a \(\QQ\)-algebra. Then
  \(\ker \Phi = \Chill(\Sigma_g^1)\).
\end{theorem}

\begin{theorem}[Theomre~\ref{thm:quotient-algebra-rep-kernel}]\label{thm:quotient-algebra-rep-kernel-closed-real}
  Let \(g \ge 3\), \(\Sigma = \Sigma_g\) and \(R\) be a \(\QQ\)-algebra. Then
  \(\ker \Phi = \mathcal{I}(\Sigma_g)\).
\end{theorem}

\begin{remark}
  We will see in \textsection\ref{sec:alg-structure} that, when \(g \ge 3\) and
  \(R\) is a \(\QQ\)-algebra, \(\mathfrak{A}_R(\Sigma_g^1)\) and
  \(\mathfrak{A}_R(\Sigma)\) are finite-rank free \(R\)-modules. Hence, in
  these cases \(\mathfrak{A}_R(\Sigma)^\times\) is indeed a linear group over
  \(R\) (acting on \(\mathfrak{A}_R(\Sigma)\) by left multiplication) and so it
  makes sense to consider \(\Phi : \Mod(\Sigma) \to
  \mathfrak{A}_R(\Sigma)^\times\) as a linear representation.
\end{remark}

As an immediate consequence of these theorems, we obtain the following.

\begin{theorem}\label{thm:kernel-of-*-reps}
  Let \(g \ge 3\). Given an order-\(2\) unipotent representation \(\rho :
  \Mod(\Sigma_g^1) \to \GL_d(\CC)\), \(\Chill(\Sigma_g^1) \le \ker \rho\).
  Given an order-\(2\) unipotent representation \(\rho : \Mod(\Sigma_g) \to
  \GL_d(\CC)\), \(\mathcal{I}(\Sigma_g) \le \ker \rho\).
\end{theorem}

We stress that Theorem~\ref{thm:quotient-algebra-rep-kernel-real} and
Theorem~\ref{thm:quotient-algebra-rep-kernel-closed-real} remain true even if
\(R\) is noncommutative. This opens up the possibility of applying these
theorems to the aforementioned homological representations of \(\Mod(\Sigma)\).

Given \(f \in \Mod(\Sigma)\), let \(\bar f = \Phi(f)\). It will be convenient
to consider the elements \(N_a = T_a - 1 \in R[\Mod(\Sigma)]\) and \(\bar N_a =
\bar T_a - 1 \in \mathfrak{A}_R(\Sigma)\), where \(a \subset \Sigma\). Since
\(\Mod(\Sigma)\) is generated by the \(T_a\)
(Theorem~\ref{thm:lickorish-generators}), the quotient
\(\mathfrak{A}_R(\Sigma)\) is generated (as an \(R\)-algebra) by \(1\) and the
\(\bar N_a\), \(a \subset \Sigma\) nonseparating. In this notation, we have
\begin{align}\label{eq:n-rels}
  \varepsilon(\bar N_a) & = 0 &
  \bar N_a^\dagger & = - \bar N_a &
  \bar N_a \bar N_b & = 0
  \; \text{for } a, b \subset \Sigma \text{ nonseparating and disjoint}.
\end{align}

\begin{figure}
  \centering
  \begin{tikzpicture}[scale=1.25]
  \draw[blue, thick, line cap=round, dotted] (.25,-.05) arc[x radius=1.5, y radius=.4, start angle=181, end angle=359];
  \foreach \x/\i in {0.75/1, 2.5/2} {
    \draw[Red, thick, line cap=round] (\x,1) arc[start angle=90, end angle=-90, y radius=1, x radius=.2]
                                      node[below]{$d_{\i}$};
    \draw[Red, thick, line cap=round, dotted] (\x,1) arc[start angle=90, end angle=270, y radius=1, x radius=.2];
  }
  \draw[blue, thick, line cap=round]         (1.75,-.1) arc[x radius=.1, y radius=.45, start angle=90,   end angle=-90];
  \draw[blue, thick, line cap=round, dotted] (1.75,-1)  arc[x radius=.1, y radius=.45, start angle=-90,  end angle=-270];
  \draw[blue]                                (1.75,-1)  node[below] {$c_0$};
  \draw[blue, thick, line cap=round]         (.25,-.05) arc[x radius=1.5, y radius=.6, start angle=181, end angle=359];
  \draw[blue] (3.25,-.25) node[below]{$c_0'$};
  \foreach \i in {0,1,2} { \filldraw (4.5, 0)+({\i*.25}, 0) circle(0.5pt); }
  \foreach \x in {0, 1.75, 3.5, 6} { % torus holes
    \torushole{\x}{0}
  }
  % the outer torus
  \draw[thick] (6.75, 1) -- (-.5,1) arc (90:270:1) -- (6.75,-1);
  % the boundary of the surface
  \draw[thick, line cap=round]         (6.75,1) arc[start angle=90, end angle=-90, y radius=1, x radius=.2];
  \draw[thick, line cap=round, dotted] (6.75,1) arc[start angle=90, end angle=270, y radius=1, x radius=.2];
\end{tikzpicture}
  \caption{The curves $d_1, d_2, c_0, c_0' \subset \Sigma_g^1$.}
  \label{fig:chill-curve-gens}
\end{figure}
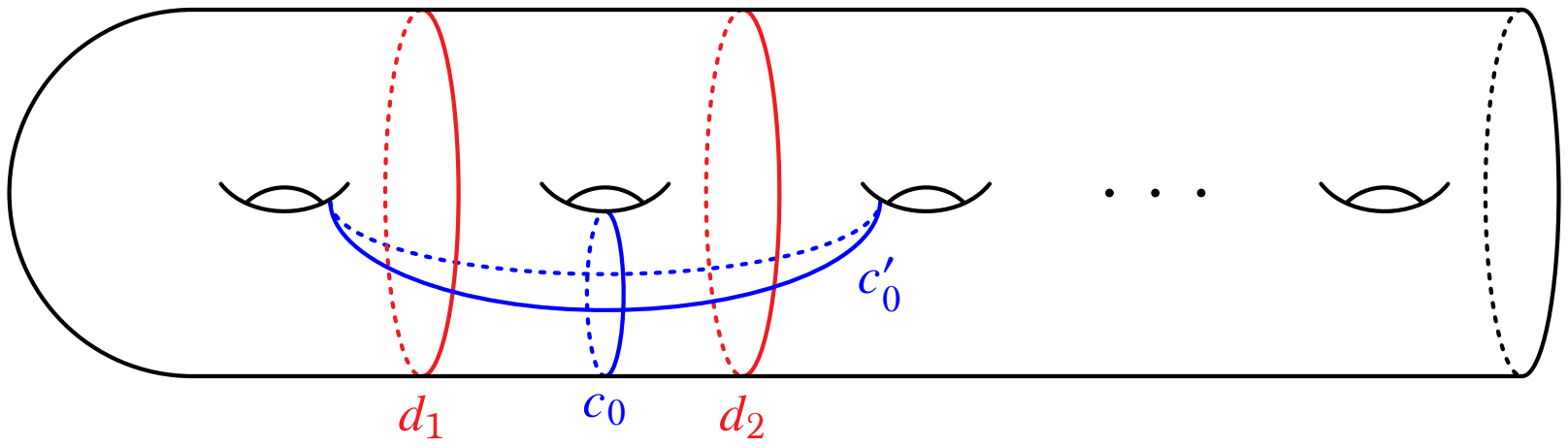

We will now start our proof of
Theorem~\ref{thm:quotient-algebra-rep-kernel-real}. The difficulty of this
proof is establishing the inclusion \(\Chill(\Sigma_g^1) \le \ker \Phi\). For
that, we will make use of Proposition~\ref{thm:chill-characterization}: since
\(\Chill(\Sigma_g^1) = \langle \mathcal{K}(\Sigma_g^1), \SIP_0(\Sigma_g^1)
\rangle\) is generated by genus-\(1\) and genus-\(2\) separating twists and by
nonseparating SIP maps, it suffices to compute \(\Phi(T_{d_1}) = \Phi(T_{d_2})
= \Phi([T_{c_0}, T_{c_0'}]) = 1\), where \(d_1, d_2, c_0, c_0' \subset \Sigma_g^1\)
are as in Figure~\ref{fig:chill-curve-gens}.

To that end, we consider the relations induced in
\(\mathfrak{A}_R(\Sigma_g^1)\) by the braid and \(k\)-chain relations in
\(\Mod(\Sigma_g^1)\). Using the third part of (\ref{eq:n-rels}), we can rewrite
such relations in terms of the \(\bar N_a\). For example, given \(a, b \subset
\Sigma_g^1\) with geometric intersection number \(1\), the braid relation can
be rewritten as
\[
  \begin{split}
    1 + 2\bar N_a + \bar N_b + \bar N_a\bar N_b + \bar N_b\bar N_b + \bar N_a^2 + \bar N_a \bar N_b \bar N_a
    & = (1 + \bar N_a)(1 + \bar N_b)(1 + \bar N_a) \\
    & = (1 + \bar N_b)(1 + \bar N_a)(1 + \bar N_b) \\
    & = 1 + \bar N_a + 2\bar N_b + \bar N_a\bar N_b + \bar N_b\bar N_b + \bar N_b^2 + \bar N_b \bar N_a \bar N_b,
  \end{split}
\]
which reduces to \(\bar N_a \bar N_b \bar N_a + \bar N_a = \bar N_b \bar N_a
\bar N_b + \bar N_b\) since \(\bar N_a^2 = \bar N_b^2 = 0\).

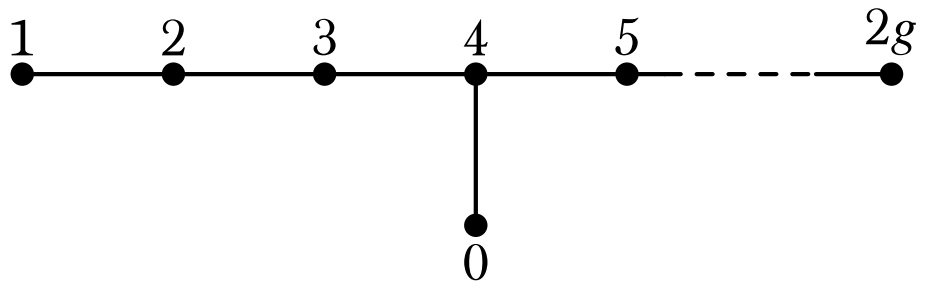
\begin{figure}
  \centering
  \begin{tikzpicture}
  \foreach \i in {1, 2, 3, 4, 5} {
    \filldraw (\i,0) circle(2pt) node[above]{$\i$};
  }
  \filldraw (6.75,0) circle(2pt) node[above]{$2g$};
  \filldraw (4,-1)   circle(2pt) node[below]{$0$};
  \draw[thick, line cap=round] (4,0)     -- (4,-1);
  \draw[thick, line cap=round] (1,0)     -- (5.25,0);
  \draw[thick, line cap=round] (6.25, 0) -- (6.75,0);
  \draw[thick, line cap=round, dashed] (5.25, 0) -- (6.25,0);
\end{tikzpicture}
  \caption{The adjacency graph of the curves from the Dehn--Lickorish--Humphries generators.}
  \label{fig:adjacency-graph}
\end{figure}

More generally, if \(a_1, \ldots, a_k \subset \Sigma_g^1\) and \(f =
T_{a_1}^{\epsilon_1} T_{a_2}^{\epsilon_2} \cdots T_{a_k}^{\epsilon_k}\) is a
word in the \(T_{a_i}\), we can use the identity
\begin{equation}\label{eq:recursive-expansion}
  \bar f
  = (1 + \epsilon_1 \cdot \bar N_{a_1})
    \Phi( T_{a_2}T_{a_3} \cdots T_{a_k} )
  = \Phi( T_{a_2}T_{a_3} \cdots T_{a_k} )
  + \epsilon_1 \bar N_{c_{i_1}} \Phi( T_{a_2}T_{a_3} \cdots T_{a_k} )
\end{equation}
to recursively expand \(\bar f\) in terms of the \(\bar N_{a_i}\). Given that
\(\Mod(\Sigma_g^1)\) is generated by the twits \(T_{c_0}, T_{c_1}, \ldots,
T_{c_{2g}}\) (Theorem~\ref{thm:humphreis-generators}), we may further restrict
our attention to the curves \(c_0, c_1, \ldots, c_{2g} \subset \Sigma_g^1\)
from Figure~\ref{fig:humphreys-gens}. We consider the adjacency graph of these
curves: the graph \(\Gamma_g\) with vertices labeled \(0, 1, \ldots, 2g\) such
that \(i\) and \(j\) form an edge if and only if the geometric intersection
number between \(c_i\) and \(c_j\) is \(|c_i \pitchfork c_j| = 1\), as in
Figure~\ref{fig:adjacency-graph}.

% NOTE: the braid relation was checked by hand
In this setting, when performing the recursive step
(\ref{eq:recursive-expansion}) we need to multiply \(\bar N_{a_1} = \bar
N_{c_{i_1}}\) on the right by the terms appearing in the expansion of
\(\Phi(T_{a_2} \cdots T_{a_k})\), which are monomials in the \(\bar
N_{c_j}\). Given one such monomial \(w = \bar N_{c_j} w''\), if \(i_1\) and
\(j\) are not joined by an edge in \(\Gamma_g\) then \(\bar N_{c_{i_1}} w\)
vanishes by (\ref{eq:n-rels}). Otherwise we may have \(\bar N_{c_{i_1}} w
\ne 0\), but this term might still be simplified: if \(w = \bar N_{c_j} \bar
N_{c_{i_1}} \bar N_{c_k} w'''\), then the braid relation implies
\[
  \begin{split}
    \bar N_{c_{i_1}} w
    & = (\bar N_{c_{i_1}} \bar N_{c_j} \bar N_{c_{i_1}}) \bar N_{c_k} w''' \\
    & = (-\bar N_{c_{i_1}} + \bar N_{c_j} + \bar N_{c_j} \bar N_{c_{i_1}} \bar N_{c_j})
        \bar N_{c_k} w''' \\
    & = -\bar N_{c_{i_1}} w'' + \cancel{\bar N_{c_j} \bar N_{c_k}} w'''
      + \bar N_{c_j} \bar N_{c_{i_1}} \cancel{\bar N_{c_j} \bar N_{c_k}}w'''.
  \end{split}
\]

Here the two last terms of the left hand side vanish because otherwise the
vertices \(i_1, j, k\) would form a cycle in the tree \(\Gamma_g\). We may also
exploit the involution of \(\mathfrak{A}_R(\Sigma_g^1)\) in our calculations:
assuming we have expressed \(\bar f\) as a linear combination of \(1\) and
monomials in the \(\bar N_{c_j}\), using (\ref{eq:n-rels}) we can compute
\(\bar f^{-1} = \bar f^\dagger\) by simply flipping the signs of coefficients
and inverting the order of the variables in each monomial appropriately. For
example,
\begin{equation}\label{eq:bounding-pair-expansion}
  \Phi(T_aT_b^{-1})^{-1}
  = (\bar T_a \bar T_b)^{-1}
  = (1 + \bar N_a - \bar N_b)^\dagger
  = 1 - \bar N_a + \bar N_b
\end{equation}
for any bounding pair \((a, b)\).

To assist in these calculations, we have developed a custom Python package to
perform symbolic computations in the algebra \(\mathfrak{A}_\QQ(\Sigma_g^1)\),
which the reader can find at
\texttt{\href{https://git.pablopie.xyz/quotient-algebra-calculator/}{git.pablopie.xyz/quotient-algebra-calculator/}}.
We stress, however, that all computations in this section can be performed by
hand with enough patience. All of the calculations in this article where
verified by hand.

% NOTE: checked the 2-chain & 4-chain relations by hand
We will use the algorithm above to compute \(\Phi(T_{d_1})\) and
\(\Phi(T_{d_2})\) as follows. Using the \(2\)-chain and \(4\)-chain relations
in \(\Mod(\Sigma_g^1)\) we can write
\begin{align*}
  \bar T_{d_1} & = (\bar T_{c_1} \bar T_{c_2})^6 &
  \bar T_{d_2} & = (\bar T_{c_1} \bar T_{c_2} \bar T_{c_3} \bar T_{c_4})^{10}.
\end{align*}
A direct calculation using (\ref{eq:recursive-expansion}) then shows
\begin{align}
  \label{eq:separating-twists-in-quotient-1}
  \bar T_{d_1}
  & = 1 + 12 (\bar N_{c_1} + \bar N_{c_1} \bar N_{c_2} \bar N_{c_1}) \\
  \label{eq:separating-twists-in-quotient-2}
  \bar T_{d_2}
  & = 1
    + 16 (\bar N_{c_1} + \bar N_{c_1} \bar N_{c_2} \bar N_{c_1})
    +  4 (\bar N_{c_3} + \bar N_{c_3} \bar N_{c_2} \bar N_{c_3})
    + 20 (\bar N_{c_3} + \bar N_{c_3} \bar N_{c_4} \bar N_{c_3}).
\end{align}

It is thus natural to consider the element \(C = \bar N_{c_i} + \bar N_{c_i}
\bar N_{c_j} \bar N_{c_i} \in \mathfrak{A}_\QQ(\Sigma_g^1)\), where \(i\) and
\(j\) form an edge in \(\Gamma_g\). We begin by showing that \(C\) does not
depend on the choice of \(i\) and \(j\).

\begin{lemma}
  Given \(i, j, k, \ell\) with \(|c_i \pitchfork c_j| = |c_k \pitchfork
  c_\ell| = 1\), \(\bar N_{c_i} + \bar N_{c_i} \bar N_{c_j} \bar N_{c_i} = \bar
  N_{c_k} + \bar N_{c_k} \bar N_{c_\ell} \bar N_{c_k}\) in
  \(\mathfrak{A}_\QQ(\Sigma_g^1)\).
\end{lemma}

\begin{proof}
  Given \(i\) and \(j\), let \(C_{ij} = \bar N_{c_i} + \bar N_{c_i} \bar
  N_{c_j} \bar N_{c_i}\). Recall from the discussion above that the braid
  relations may be re-interpreted in \(\mathfrak{A}_\QQ(\Sigma_g^1)\) as the
  relations \(C_{ij} = C_{ji}\) in \(\mathfrak{A}_\QQ(\Sigma_g^1)\). Now
  suppose \(i\), \(j\) and \(k\) for a \(3\)-chain in the graph \(\Gamma_g\).
  Let us show that \(C_{ji} = C_{jk}\). The result then follows from the fact
  \(\Gamma_g\) is connected.

  % NOTE: all checked by hand
  This is essentially a consequence of the associativity of
  \(\mathfrak{A}_\QQ(\Sigma_g^1)\). On the one hand,
  \begin{equation}\label{thm:c_ij-independant-1}
    \bar T_{c_j} (\bar T_{c_k} (\bar T_{c_j} (\bar T_{c_i} \bar N_{c_j})))
    = \bar N_{c_j} + \bar N_{c_i}\bar N_{c_j}
    + 2\bar N_{c_j}\bar N_{c_i}\bar N_{c_j}.
  \end{equation}
  On the other hand,
  \[
    \bar T_{c_j} (\bar T_{c_k} (\bar T_{c_j}\bar T_{c_i}))
    = 1 + \bar N_{c_i} + 2\bar N_{c_j} + \bar N_{c_k}
    + \bar N_{c_j}\bar N_{c_i}
    + \bar N_{c_j}\bar N_{c_k}
    + \bar N_{c_k}\bar N_{c_j}
    + \bar N_{c_j}\bar N_{c_k}\bar N_{c_j}
    + \bar N_{c_k}\bar N_{c_j}\bar N_{c_i}
  \]
  and thus
  \begin{equation}\label{thm:c_ij-independant-2}
    (\bar T_{c_j} (\bar T_{c_k} (\bar T_{c_j}\bar T_{c_i}))) \bar N_{c_j}
    = \bar N_{c_j} + \bar N_{c_i}\bar N_{c_j}
    + \bar N_{c_j}\bar N_{c_i}\bar N_{c_j}
    + \bar N_{c_j}\bar N_{c_k}\bar N_{c_j}.
  \end{equation}

  Combining (\ref{thm:c_ij-independant-1}) and (\ref{thm:c_ij-independant-2})
  we obtain
  \[
    \begin{split}
      0
      & = \bar T_{c_j} (\bar T_{c_k} (\bar T_{c_j} (\bar T_{c_i} \bar N_{c_j})))
        - (\bar T_{c_j} (\bar T_{c_k} (\bar T_{c_j}\bar T_{c_i}))) \bar N_{c_j} \\
      & = \bar N_{c_j}\bar N_{c_i} \bar N_{c_j}
        - \bar N_{c_j}\bar N_{c_k} \bar N_{c_j} \\
      & = C_{ji} - C_{jk},
    \end{split}
  \]
  as desired.
\end{proof}

We may thus denote \(C = \bar N_{c_i} + \bar N_{c_i} \bar N_{c_j} \bar
N_{c_j}\) for any \(i, j\) as above. Taking \(i\) and \(j\) far away from a
vertex \(k\), we can see \(C \bar N_{c_k} = \bar N_{c_k} C = 0\) for all \(k\).
Since \(\mathfrak{A}_\QQ(\Sigma_g^1)\) is generated by \(1\) and the \(\bar
N_{c_k}\), we obtain the following.

\begin{lemma}\label{thm:c-is-central}
  Let \(g \ge 3\). Then \(C \bar N_{c_k} = 0 = \bar N_{c_k} C\) for all \(k\).
  In particular, \(C \in \mathfrak{A}_\QQ(\Sigma_g^1)\) is central.
\end{lemma}

The fact \(\SIP_0(\Sigma_g^1) \le \ker \Phi\) now follows readily.

\begin{proposition}\label{thm:trapp-reps-kill-sip0}
  Let \(g \ge 3\). Then \(\SIP_0(\Sigma_g^1) \le \ker \Phi\).
\end{proposition}

\begin{proof}
  Let \(c_0, c_0' \subset \Sigma_g^1\) be as in
  Figure~\ref{fig:chill-curve-gens}, so that \(\SIP_0(\Sigma_g^1)\) is normally
  generated by \([T_{c_0}, T_{c_0'}]\). Let us show \(\Phi([T_{c_0}, T_{c_0'}])
  = 1\).

  % NOTE: checked these equations by hand
  First, observe \(c_0 = h(c_0')\), where \(c_0, c_1, \ldots, c_{2g}\) are the
  curves from Figure~\ref{fig:humphreys-gens} and \(h = T_{c_4} T_{c_5} T_{c_3}
  T_{c_4} T_{c_2} T_{c_3} T_{c_1} T_{c_2} \). Hence \(\bar N_{c_0'} = \bar
  h^{-1} \bar N_{c_0} \bar h = \bar h^\dagger \bar N_{c_0} \bar h\). Using
  (\ref{eq:recursive-expansion}), one computes
  \begin{align*}
    \bar h
    & = 1 + 6C
      + \bar N_{c_1} + \bar N_{c_5}
      + \bar N_{c_1}\bar N_{c_2}
      + \bar N_{c_2}\bar N_{c_1}
      + \bar N_{c_2}\bar N_{c_3}
      + \bar N_{c_3}\bar N_{c_4}
      + \bar N_{c_4}\bar N_{c_5}
      + \bar N_{c_5}\bar N_{c_4} \\
    & + \bar N_{c_3}\bar N_{c_2}\bar N_{c_1}
      + \bar N_{c_5}\bar N_{c_4}\bar N_{c_3}
      + \bar N_{c_4}\bar N_{c_3}\bar N_{c_2}\bar N_{c_1}
      + \bar N_{c_5}\bar N_{c_4}\bar N_{c_3}\bar N_{c_2} \\
    \bar h^\dagger
    & = 1 - 6C
      - \bar N_{c_1} - \bar N_{c_5}
      + \bar N_{c_2}\bar N_{c_1}
      + \bar N_{c_1}\bar N_{c_2}
      + \bar N_{c_3}\bar N_{c_2}
      + \bar N_{c_4}\bar N_{c_3}
      + \bar N_{c_5}\bar N_{c_4}
      + \bar N_{c_4}\bar N_{c_5} \\
    & - \bar N_{c_1}\bar N_{c_2}\bar N_{c_3}
      - \bar N_{c_3}\bar N_{c_4}\bar N_{c_5}
      + \bar N_{c_1}\bar N_{c_2}\bar N_{c_3}\bar N_{c_4}
      + \bar N_{c_2}\bar N_{c_3}\bar N_{c_4}\bar N_{c_5}.
  \end{align*}
  Multiplying the three terms we obtain
  \[
    \begin{split}
      \bar N_{c_0'}
      & = - 2C + \bar N_{c_0} + \bar N_{c_1} + \bar N_{c_5}
        + \bar N_{c_0}\bar N_{c_4}\bar N_{c_5}
        + \bar N_{c_5}\bar N_{c_4}\bar N_{c_0} \\
      & + \bar N_{c_0}\bar N_{c_4}\bar N_{c_3}\bar N_{c_2}\bar N_{c_1}
        + \bar N_{c_1}\bar N_{c_2}\bar N_{c_3}\bar N_{c_4}\bar N_{c_0}
        - \bar N_{c_1}\bar N_{c_2}\bar N_{c_3}\bar N_{c_4}\bar N_{c_5}
        - \bar N_{c_5}\bar N_{c_4}\bar N_{c_3}\bar N_{c_2}\bar N_{c_1}.
    \end{split}
  \]

  In particular, \(\bar N_{c_0} \bar N_{c_0'} = \bar N_{c_0'} \bar N_{c_0} =
  0\). Hence, \(\bar T_{c_0'} \bar T_{c_0} = 1 + \bar N_{c_0} + \bar N_{c_0'} =
  \bar T_{c_0} \bar T_{c_0'}\), as desired.
\end{proof}

\begin{proposition}\label{thm:trapp-rep-kills-chill}
  Let \(g \ge 3\). Then \(C = 0\) in \(\mathfrak{A}_\QQ(\Sigma_g^1)\). In
  particular, \(\Chill(\Sigma_g^1) \le \ker \Phi\).
\end{proposition}

\begin{proof}
  Let \(d_1, d_2, c_0, c_0' \subset \Sigma_g^1\) be the curves from
  Figure~\ref{fig:chill-curve-gens}. Recall from
  (\ref{eq:separating-twists-in-quotient-1}),
  (\ref{eq:separating-twists-in-quotient-2}) and
  Proposition~\ref{thm:trapp-reps-kill-sip0} that
  \begin{align*}
    \bar T_{d_1}                  & = 1 + 12 C &
    \bar T_{d_2}                  & = 1 + 40 C &
    [\bar T_{c_0}, \bar T_{c_0'}] & = 1.
  \end{align*}
  In light of Proposition~\ref{thm:chill-characterization}, the second part of
  the proposition follows from the assertion \(C = 0\). Suppose by
  contradiction \(C \ne 0\).

  Recall from Lemma~\ref{thm:c-is-central} that \(C\) is central in
  \(\mathfrak{A}_\QQ(\Sigma_g^1)\). The change of coordinates principle thus
  implies
  \begin{align*}
    \bar T_{d_1'}        & = 1 + 12 C &
    \bar T_{d_2'}        & = 1 + 40 C &
    [\bar T_a, \bar T_b] & = 1.
  \end{align*}
  for any separating \(d_1', d_2' \subset \Sigma_g^1\) of genus \(1\) and
  \(2\), respectively, and any nonseparating SIP \((a, b)\). In particular,
  \(\Phi(\Chill(\Sigma_g^1))\) lies in the cyclic subgroup \(\langle 1 + C
  \rangle \le \mathfrak{A}_\QQ(\Sigma_g^1)^\times\). Even more so, \(\Phi :
  \Chill(\Sigma_g^1) \to \langle 1 + C \rangle\) is a
  \(\Mod(\Sigma_g^1)\)-invariant homomorphism: \(\Phi(f h f^{-1}) = \Phi(h)\)
  for all \(f \in \Mod(\Sigma_g^1)\) and \(h \in \Chill(\Sigma_g^1)\).

  First, observe \((1 + C)^k = 1 + k C\) for all \(k \in \ZZ\). This follows
  from the fact \(C^2 = 0\). Hence \(1 + C \in
  \mathfrak{A}_\QQ(\Sigma_g^1)^\times\) has infinite order: given \(k \ne 0\),
  \(k C \ne 0\) and so \((1 + C)^k = 1 + k C \ne 1\). In other words, \(\langle
  1 + C \rangle \cong \ZZ\). By Lemma~\ref{thm:casson-morita-homo},
  \(\Phi\!\restriction_{\Chill(\Sigma_g^1)}\) must kill \(T_{d_1}\). But then
  \(
    1 + 12 C = \Phi(T_{d_1}) = 1
  \)
  and so \(12 C = 0\), a contradiction. Hence \(C = 0\).
\end{proof}

\begin{remark}
  In the last proof we made crucial use of Lemma~\ref{thm:casson-morita-homo}.
  In turn, Lemma~\ref{thm:casson-morita-homo} follows from the fact the square
  of a genus-\(1\) separating twist lies in \([\Chill(\Sigma_g^1),
  \Mod(\Sigma_g^1)]\) for \(g \ge 3\) \cite[Lemma~2.11]{chen-chen-25}, which is
  not so easy to see. In fact, by using the lantern relations one can show \(C
  = 0\) directly. In this paper we have opted for the conceptual approach of
  Lemma~\ref{thm:casson-morita-homo} instead, as it avoids some lengthy
  calculations.
\end{remark}

The proof of Theorem~\ref{thm:quotient-algebra-rep-kernel-real} now follows at
once.

\begin{proof}[Proof of Theorem~\ref{thm:quotient-algebra-rep-kernel-real}]
  Let \(g \ge 3\) and \(R\) be a \(\QQ\)-algebra. Denote by \(\Phi :
  \Mod(\Sigma_g^1) \to \mathfrak{A}_R(\Sigma_g^1)^\times\) the universal
  order-\(2\) unipotent representation. We must show \(\ker \Phi =
  \Chill(\Sigma_g^1)\). Since \(\mathfrak{A}_R(\Sigma_g^1) = R \otimes_\QQ
  \mathfrak{A}_\QQ(\Sigma_g^1)\), \(\Phi\) factors through the natural
  inclusion \(\mathfrak{A}_\QQ(\Sigma_g^1)^\times \hookrightarrow
  \mathfrak{A}_R(\Sigma_g^1)^\times\). It thus suffices to prove the theorem
  for \(R = \QQ\).

  Denote by \(\tilde \Psi : \Mod(\Sigma_g^1) \to \GL(\tilde H_\QQ)\) the Trapp
  representation. The inclusion \(\ker \Phi \le \Chill(\Sigma_g^1)\) is clear:
  since the Trapp representation \(\tilde \Psi\) is an order-\(2\) unipotent
  representation, it factors through \(\Phi\) and so \(\ker \Phi \le \ker
  \tilde \Psi = \Chill(\Sigma_g^1)\). On the other hand, \(\Chill(\Sigma_g^1)
  \le \ker \Phi\) by Proposition~\ref{thm:trapp-rep-kills-chill}. We are done.
\end{proof}

To establish the \(\Sigma = \Sigma_g\) case of
Theorem~\ref{thm:quotient-algebra-rep-kernel}, we need a few more calculation.

% NOTE: verified by hand
\begin{lemma}\label{thm:hyperelliptic-expansion}
  Let \(g \ge 3\) and \(h = T_{c_4} \cdots T_{c_1} T_{c_1} \cdots T_{c_4} \in
  \Mod(\Sigma_2^1) \le \Mod(\Sigma_g^1)\) be a lift of the hyperelliptic
  involution \(h \in \Mod(\Sigma_2)\). Then
  \begin{align*}
    \bar h
    & = 1 + 2\bar N_{c_1} + 2\bar N_{c_3}
      + 2\bar N_{c_1}\bar N_{c_2} + 2\bar N_{c_2}\bar N_{c_1}
      + 2\bar N_{c_3}\bar N_{c_4} + 2\bar N_{c_4}\bar N_{c_3} \\
    & + 2\bar N_{c_1}\bar N_{c_2}\bar N_{c_3}
      + 2\bar N_{c_3}\bar N_{c_2}\bar N_{c_1}
      + 2\bar N_{c_1}\bar N_{c_2}\bar N_{c_3}\bar N_{c_4}
      + 2\bar N_{c_4}\bar N_{c_3}\bar N_{c_2}\bar N_{c_1} \\
    \bar h^\dagger
    & = 1 - 2\bar N_{c_1} - 2\bar N_{c_3}
      + 2\bar N_{c_2}\bar N_{c_1} + 2\bar N_{c_1}\bar N_{c_2}
      + 2\bar N_{c_4}\bar N_{c_3} + 2\bar N_{c_3}\bar N_{c_4} \\
    & - 2\bar N_{c_3}\bar N_{c_2}\bar N_{c_1}
      - 2\bar N_{c_1}\bar N_{c_2}\bar N_{c_3}
      + 2\bar N_{c_4}\bar N_{c_3}\bar N_{c_2}\bar N_{c_1}
      + 2\bar N_{c_1}\bar N_{c_2}\bar N_{c_3}\bar N_{c_4}
  \end{align*}
  in \(\mathfrak{A}_\QQ(\Sigma_g^1)\).
\end{lemma}

\begin{proof}
  The first of these identities follows by applying
  (\ref{eq:recursive-expansion}) directly. The second follows from the first by
  applying the second part of (\ref{eq:n-rels}).
\end{proof}

\begin{figure}
  \centering
  \begin{tikzpicture}[scale=1.25]
  % the torus holes
  \foreach \x/\i in {0/1, 1.5/2, 4/g} {
    % the curve a_i
    \draw[blue, thick, line cap=round]         (\x,-.1)        arc[x radius=.1, y radius=.45, start angle=90,  end angle=-90];
    \draw[blue, thick, line cap=round, dotted] (\x,-1)         arc[x radius=.1, y radius=.45, start angle=-90, end angle=-270];
    \draw[blue]                                (\x,-.6)+(.1,0) node[right] {$a_{\i}$};
    \draw[blue, thick, line cap=round]         (\x,0)+(0,1)          arc[x radius=.1, y radius=.485, start angle=90,  end angle=-90];
    \draw[blue, thick, line cap=round, dotted] (\x,0)+(0,1)          arc[x radius=.1, y radius=.485, start angle=90,  end angle=270];
    \draw[blue]                                (\x,0)+(.1,{1-.485}) node[right] {$a_{\i}'$};
    \torushole{\x}{0}
  }
  \foreach \i in {0,1,2} { \filldraw (2.5, 0)+({\i*.25}, 0) circle(0.5pt); }
  % the outer torus
  \draw[thick] (5.25, 1) -- (-.5,1) arc (90:270:1) -- (5.25,-1);
  % the boundary of the surface
  \draw[thick, line cap=round]         (5.25,1) arc[start angle=90, end angle=-90, y radius=1, x radius=.2];
  \draw[thick, line cap=round, dotted] (5.25,1) arc[start angle=90, end angle=270, y radius=1, x radius=.2];
\end{tikzpicture}
  \caption{The curves $a_1, a_1', \ldots, a_g, a_g' \subset \Sigma_g^1$.}
  \label{fig:std-bounding-pairs}
\end{figure}
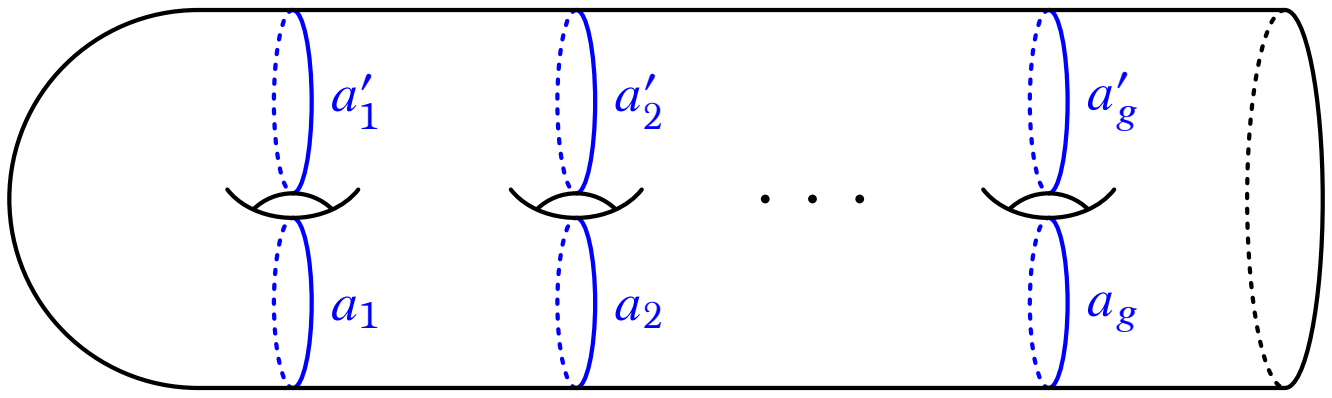

\begin{lemma}\label{thm:torelli-recursive-prod-formula}
  Let \(g \ge 3\) and \(a_1, a_1', \ldots, a_g, a_g' \subset \Sigma_g^1\) be as
  in Figure~\ref{fig:std-bounding-pairs}. In \(\mathfrak{A}_\QQ(\Sigma_g^1)\),
  \[
    \bar N_{c_{2i}} (\bar N_{a_i} - \bar N_{a_i'})
    = 2 (i - 1) \bar N_{c_{2i}} \cdots \bar N_{c_4}
      (\bar N_{c_0} - \bar N_{c_3} - \bar N_{c_3} \bar N_{c_2} \bar N_{c_1})
  \]
  for all \(i\) between \(1\) and \(g\).
\end{lemma}

\begin{proof}
  We proceed by induction in \(i\).

  For the base case \(i = 1\), simply notice \(a_1 = a_1' = c_1\) and so \(\bar
  N_{a_1} - \bar N_{a_1'} = 0\). For \(i = 2\), note \(a_2' = h(c_0) =
  h(a_2)\), where \(h = T_{c_4} \cdots T_{c_1} T_{c_1} \cdots T_{c_4}\) is a
  lift of the hyperelliptic involution \(h \in \Mod(\Sigma_2)\) to
  \(\Mod(\Sigma_2^1) \le \Mod(\Sigma_g^1)\). Applying
  Lemma~\ref{thm:hyperelliptic-expansion} we obtain
  \[
    \begin{split}
      \bar N_{a_2} - \bar N_{a_2'}
      & = \bar N_{c_0} - \bar h \bar N_{c_0} \bar h^\dagger \\
      & = - 4\bar N_{c_1} - 4\bar N_{c_3}
        - 2\bar N_{c_0}\bar N_{c_4}\bar N_{c_3}
        - 4\bar N_{c_1}\bar N_{c_2}\bar N_{c_3}
        - 4\bar N_{c_3}\bar N_{c_2}\bar N_{c_1}
        - 2\bar N_{c_3}\bar N_{c_4}\bar N_{c_0} \\
      & - 2\bar N_{c_0}\bar N_{c_4}\bar N_{c_3}\bar N_{c_2}\bar N_{c_1}
        - 2\bar N_{c_1}\bar N_{c_2}\bar N_{c_3}\bar N_{c_4}\bar N_{c_0}.
    \end{split}
  \]
  Multiplying by \(N_{c_4}\) on both sides, we arrive at the desired
  conclusion.

  % NOTE: these calculcations were checked by hand for i = 1.
  %       for i ⩾ 2, we can use the change of coordinates principle
  The inductive step follows from a somewhat lengthy calculation. Assume the
  theorem holds for \(j \le i + 1\). Let us show it also holds for \(j = i +
  2\). First, observe \(a_{i+2} = f_i(a_i)\) for
  \[
      f_i
      = (T_{c_{2i+4}} T_{c_{2i+3}} T_{c_{2i+2}} T_{a_{i+1}})
        (T_{c_{2i+1}} T_{c_{2i}}   T_{c_{2i+2}} T_{c_{2i+1}})
        (T_{c_{2i+3}} T_{c_{2i+2}} T_{c_{2i+4}} T_{c_{2i+3}})
        (T_{a_{i+1}}  T_{c_{2i+2}} T_{c_{2i+1}} T_{c_{2i}}).
  \]
  With enough patience, one can recursively expand \(\bar f_i\) using
  (\ref{eq:recursive-expansion}), arriving at
  \[
    \begin{split}
      \bar f_i
      &= 1 + 2\bar N_{a_{i+1}}
      + \bar N_{a_{i+1}}\bar N_{c_{2i+2}}
      +  \bar N_{c_{2i+2}}\bar N_{a_{i+1}}
      + 2\bar N_{c_{2i}}  \bar N_{c_{2i+1}}
      +  \bar N_{c_{2i+1}}\bar N_{c_{2i}} \\
      &
      -  \bar N_{c_{2i+2}}\bar N_{c_{2i+1}}
      -  \bar N_{c_{2i+3}}\bar N_{c_{2i+2}}
      + 2\bar N_{c_{2i+3}}\bar N_{c_{2i+4}}
      +  \bar N_{c_{2i+4}}\bar N_{c_{2i+3}} \\
      &
      + 2\bar N_{a_{i+1}} \bar N_{c_{2i+2}}\bar N_{c_{2i+1}}
      + 2\bar N_{c_{2i+3}}\bar N_{c_{2i+2}}\bar N_{a_{i+1}}
      - 2\bar N_{c_{2i+3}}\bar N_{c_{2i+2}}\bar N_{c_{2i+1}} \\
      &
      + 2\bar N_{a_{i+1}} \bar N_{c_{2i+2}}\bar N_{c_{2i+1}}\bar N_{c_{2i}}
      +  \bar N_{a_{i+1}} \bar N_{c_{2i+2}}\bar N_{c_{2i+3}}\bar N_{c_{2i+4}}
      +  \bar N_{c_{2i}}  \bar N_{c_{2i+1}}\bar N_{c_{2i+2}}\bar N_{a_{i+1}}
      +  \bar N_{c_{2i}}  \bar N_{c_{2i+1}}\bar N_{c_{2i+2}}\bar N_{c_{2i+3}} \\
      &
      +  \bar N_{c_{2i+1}}\bar N_{c_{2i+2}}\bar N_{c_{2i+3}}\bar N_{c_{2i+4}}
      -  \bar N_{c_{2i+3}}\bar N_{c_{2i+2}}\bar N_{c_{2i+1}}\bar N_{c_{2i}}
      + 2\bar N_{c_{2i+4}}\bar N_{c_{2i+3}}\bar N_{c_{2i+2}}\bar N_{a_{i+1}}
      -  \bar N_{c_{2i+4}}\bar N_{c_{2i+3}}\bar N_{c_{2i+2}}\bar N_{c_{2i+1}} \\
      \bar f_i^\dagger
      &= 1 - 2\bar N_{a_{i+1}}
      +  \bar N_{c_{2i+2}}\bar N_{a_{i+1}}
      +  \bar N_{a_{i+1}} \bar N_{c_{2i+2}}
      + 2\bar N_{c_{2i+1}}\bar N_{c_{2i}}
      +  \bar N_{c_{2i}}  \bar N_{c_{2i+1}} \\
      &
      -  \bar N_{c_{2i+1}}\bar N_{c_{2i+2}}
      -  \bar N_{c_{2i+2}}\bar N_{c_{2i+3}}
      + 2\bar N_{c_{2i+4}}\bar N_{c_{2i+3}}
      +  \bar N_{c_{2i+3}}\bar N_{c_{2i+4}} \\
      &
      - 2\bar N_{c_{2i+1}}\bar N_{c_{2i+2}}\bar N_{a_{i+1}}
      - 2\bar N_{a_{i+1}} \bar N_{c_{2i+2}}\bar N_{c_{2i+3}}
      + 2\bar N_{c_{2i+1}}\bar N_{c_{2i+2}}\bar N_{c_{2i+3}} \\
      &
      + 2\bar N_{c_{2i}}  \bar N_{c_{2i+1}}\bar N_{c_{2i+2}}\bar N_{a_{i+1}}
      +  \bar N_{c_{2i+4}}\bar N_{c_{2i+3}}\bar N_{c_{2i+2}}\bar N_{a_{i+1}}
      +  \bar N_{a_{i+1}} \bar N_{c_{2i+2}}\bar N_{c_{2i+1}}\bar N_{c_{2i}}
      +  \bar N_{c_{2i+3}}\bar N_{c_{2i+2}}\bar N_{c_{2i+1}}\bar N_{c_{2i}} \\
      &
      +  \bar N_{c_{2i+4}}\bar N_{c_{2i+3}}\bar N_{c_{2i+2}}\bar N_{c_{2i+1}}
      -  \bar N_{c_{2i}}  \bar N_{c_{2i+1}}\bar N_{c_{2i+2}}\bar N_{c_{2i+3}}
      + 2\bar N_{a_{i+1}} \bar N_{c_{2i+2}}\bar N_{c_{2i+3}}\bar N_{c_{2i+4}}
      -  \bar N_{c_{2i+1}}\bar N_{c_{2i+2}}\bar N_{c_{2i+3}}\bar N_{c_{2i+4}}.
    \end{split}
  \]
  In particular,
  \begin{equation}\label{eq:bounding-pair-calc-1}
    \begin{split}
      \bar N_{2i+4} \bar N_{a_{i+2}}
      & = \bar N_{2i+4} \bar f_i \bar N_{a_i} \bar f_i^\dagger \\
      & = \bar N_{c_{2i+4}}\bar N_{c_{2i+3}}
        - \bar N_{c_{2i+4}} \cdots \bar N_{c_{2i+1}} 
        + 2 \bar N_{c_{2i+4}} \bar N_{c_{2i+3}} \bar N_{c_{2i+2}} \bar N_{a_{i+1}}
        - \bar N_{c_{2i+4}} \cdots \bar N_{c_{2i}} \bar N_{a_i}.
    \end{split}
  \end{equation}

  Similarly, \(a_{i+2}' = f_i'(a_i')\) for
  \[
    f_i'
    = (T_{c_{2i+4}} T_{c_{2i+3}} T_{c_{2i+2}} T_{a_{i+1}'})
      (T_{c_{2i+1}} T_{c_{2i}}   T_{c_{2i+2}} T_{c_{2i+1}})
      (T_{c_{2i+3}} T_{c_{2i+2}} T_{c_{2i+4}} T_{c_{2i+3}})
      (T_{a_{i+1}'}  T_{c_{2i+2}} T_{c_{2i+1}} T_{c_{2i}}),
  \]
  and so
  \begin{equation}\label{eq:bounding-pair-calc-2}
    \bar N_{2i+4} \bar N_{a_{i+2}'}
    = \bar N_{c_{2i+4}}\bar N_{c_{2i+3}}
    - \bar N_{c_{2i+4}} \cdots \bar N_{c_{2i+1}}
    + 2 \bar N_{c_{2i+4}} \bar N_{c_{2i+3}} \bar N_{c_{2i+2}} \bar N_{a_{i+1}'}
    - \bar N_{c_{2i+4}} \cdots \bar N_{c_{2i}} \bar N_{a_i'}.
  \end{equation}
  Combining (\ref{eq:bounding-pair-calc-1}) and (\ref{eq:bounding-pair-calc-2})
  we conclude
  \[
    \begin{split}
      \bar N_{c_{2i+4}} (\bar N_{a_{i+2}} - \bar N_{a_{i+2}'})
      & = 2 \bar N_{c_{2i+4}} \bar N_{c_{2i+3}} \bar N_{c_{2i+2}}
          (\bar N_{a_{i+1}} - \bar N_{a_{i+1}'})
          - \bar N_{c_{2i+4}} \cdots \bar N_{c_{2i}}
          (\bar N_{a_i} - \bar N_{a_i'}) \\
      & = 4 i \bar N_{c_{2i+4}} \cdots \bar N_{c_4}
            (\bar N_{c_0} - \bar N_{c_3} - \bar N_{c_3}\bar N_{c_2}\bar N_{c_1}) \\
      & - 2 (i - 1) \bar N_{c_{2i+4}} \cdots \bar N_{c_4}
            (\bar N_{c_0} - \bar N_{c_3} - \bar N_{c_3}\bar N_{c_2}\bar N_{c_1}) \\
      & = 2 (i + 1) \bar N_{c_{2i+4}} \cdots \bar N_{c_4}
            (\bar N_{c_0} - \bar N_{c_3} - \bar N_{c_3}\bar N_{c_2}\bar N_{c_1}),
    \end{split}
  \]
  as desired.
\end{proof}

\begin{lemma}\label{thm:ideal-intersection-calculation}
  Let \(g \ge 3\) and \(a_1, a_1', \ldots, a_g, a_g' \subset \Sigma_g^1\) be as
  in Figure~\ref{fig:std-bounding-pairs}. In \(\mathfrak{A}_\QQ(\Sigma_g^1)\),
  \[
      \bar N_{c_4} \bar N_{c_0}
    - \bar N_{c_4} \bar N_{c_3}
    - \bar N_{c_4} \bar N_{c_3} \bar N_{c_2} \bar N_{c_1}
    = 0.
  \]
  In particular, \(N_{c_{2i}} (\bar N_{a_i} - \bar N_{a_i'}) = 0\) for all
  \(i\).
\end{lemma}

\begin{proof}
  The first statement follows from the previous lemma. Indeed, the capping
  homomorphism \(\Mod(\Sigma_g^1) \twoheadrightarrow \Mod(\Sigma_g)\) induces a
  homomorphism \(\mathfrak{A}_\QQ(\Sigma_g^1) \twoheadrightarrow
  \mathfrak{A}_\QQ(\Sigma_g)\) taking \(\bar N_{a_i}, \bar N_{a_i'} \in
  \mathfrak{A}_\QQ(\Sigma_g^1)\) to \(\bar N_{a_i}, \bar N_{a_i'} \in
  \mathfrak{A}_\QQ(\Sigma_g)\), with \(a_i\) and \(a_i'\) viewed as a curve in
  \(\Sigma_g\). Since \(a_g = a_g'\) in \(\Sigma_g\),
  \[
    0
    = \bar N_{c_{2g}} (\bar N_{a_g} - \bar N_{a_g'})
    = (2g - 2)\bar N_{c_{2g}} \cdots \bar N_{c_4}
    (\bar N_{c_0} - \bar N_{c_3} - \bar N_{c_3} \bar N_{c_2} \bar N_{c_1})
  \]
  in \(\mathfrak{A}_\QQ(\Sigma_g)\) by
  Lemma~\ref{thm:torelli-recursive-prod-formula}. Multiplying on the left by
  \(\sfrac{1}{(2g - 2)} \bar N_{c_4} \cdots \bar N_{c_{2g-1}}\) we obtain
  \(\bar N_{c_4} (\bar N_{c_0} - \bar N_{c_3} - \bar N_{c_3} \bar N_{c_2} \bar
  N_{c_1}) = 0\).
  Similarly, given \(i \le g\),
  \(
    \bar N_{c_{2i}} (\bar N_{a_i} - \bar N_{a_i'})
    = 2(i - 1) \bar N_{c_{2i}} \cdots \bar N_{c_5} \cdot 0
    = 0
  \)
  in \(\mathfrak{A}_\QQ(\Sigma_g)\) by
  Lemma~\ref{thm:torelli-recursive-prod-formula}.
\end{proof}

We are now finally ready for the proof of
Theorem~\ref{thm:quotient-algebra-rep-kernel-closed-real}.

\begin{proof}[Proof of Theorem~\ref{thm:quotient-algebra-rep-kernel-closed-real}]
  Let \(g \ge 3\) and \(R\) be a \(\QQ\)-algebra. Denote by \(\Phi :
  \Mod(\Sigma_g) \to \mathfrak{A}_R(\Sigma_g)^\times\) the universal
  order-\(2\) unipotent representation. We must show \(\ker \Phi =
  \mathcal{I}(\Sigma_g)\). As before, the theorem follows from the \(R = \QQ\)
  case. Indeed, since \(\mathfrak{A}_R(\Sigma_g) = R \otimes_\QQ
  \mathfrak{A}_\QQ(\Sigma_g)\), \(\Phi\) factors through the natural inclusion
  \(\mathfrak{A}_\QQ(\Sigma_g)^\times \hookrightarrow
  \mathfrak{A}_R(\Sigma_g)^\times\).

  Let \(a_2, a_2' \subset
  \Sigma_g\) be the curves from Figure~\ref{fig:std-bounding-pairs}, which we
  view as curves in \(\Sigma_g\) by capping the boundary of \(\Sigma_g^1\) with
  a disk.
  Denote by \(\Psi : \Mod(\Sigma_g) \to
  \Sp_{2g}(\ZZ)\) the symplectic representation. Since \(\Psi\) is an
  order-\(2\) unipotent representation, \(\Psi\) factors through \(\Phi\) and
  so \(\ker \Phi \le \ker \Psi = \mathcal{I}(\Sigma_g)\).
  For the reverse inclusion, recall from Theorem~\ref{thm:torelli-generators}
  that \(\mathcal{I}(\Sigma_g)\) is generated by all genus \(1\) bounding pair
  maps. Since all such bounding pair maps are conjugate in \(\Mod(\Sigma_g)\),
  it suffices to establish \(\bar T_{a_2} \bar T_{a_2'}^\dagger =
  \Phi(T_{a_2}T_{a_2'}^{-1}) = 1\) in \(\mathfrak{A}_\QQ(\Sigma_g)\). Recall
  from (\ref{eq:bounding-pair-expansion}) that
  \(\bar T_{a_2}\bar T_{a_2'}^\dagger = 1 + (\bar N_{a_2} - \bar N_{a_2'})\).
  We must thus show \(N_{a_2} - N_{a_2'} = 0\).

  By (\ref{eq:n-rels}), the element \(\bar N_{a_2} - \bar N_{a_2'}\)
  commutes with \(\bar N_{c_i}\) for all \(i \ne 4\). Moreover,
  \[
    \bar N_{c_4}(\bar N_{a_2} - \bar N_{a_2'})
    = 0
    = 0^\dagger
    = (\bar N_{c_4}(\bar N_{a_2} - \bar N_{a_2'}))^\dagger
    = (\bar N_{a_2} - \bar N_{a_2'})\bar N_{c_4}
  \]
  in \(\mathfrak{A}_\QQ(\Sigma_g)\) by
  Lemma~\ref{thm:ideal-intersection-calculation}. Since
  \(\mathfrak{A}_\QQ(\Sigma_g)\) is generated by \(1\) and the \(\bar
  N_{c_i}\), \(\bar N_{a_2} - \bar N_{a_2'}\) is central. Now given any
  genus-\(1\) bounding pair \((a, b)\), \(\bar N_a - \bar N_b = \bar N_{a_2} -
  \bar N_{a_2'} \) by the change of coordinates principle. This implies
  \(\Phi(\mathcal{I}(\Sigma_g)) = \langle 1 + (\bar N_{a_2} - \bar N_{a_2'})
  \rangle\) is a cyclic group. Even more, \(\Phi : \mathcal{I}(\Sigma_g) \to
  \langle 1 + (\bar N_{a_2} - \bar N_{a_2'}) \rangle\) is
  \(\Mod(\Sigma_g)\)-invariant.

  By Lemma~\ref{thm:torelli-invariant-homos},
  \(\Phi(\mathcal{I}(\Sigma_g))\) cannot be the infinite cyclic group, for
  otherwise the restriction of \(\Phi\) to \(\mathcal{I}(\Sigma_g)\) would be a
  nontrivial \(\Mod(\Sigma_g)\)-invariant homomorphism \(\mathcal{I}(\Sigma_g)
  \to \langle 1 + (\bar N_{a_2} - N_{a_2'}) \rangle \cong \ZZ\). This means we
  can find a nonzero integer \(k\) such that
  \(
    1
    = (1 + (\bar N_{a_2} - \bar N_{a_2'}))^k
    = 1 + k (\bar N_{a_2} - \bar N_{a_2'})
  \).
  In other words, \(k (\bar N_{a_2} - \bar N_{a_2'}) = 0\). But then
  \(\bar N_{a_2} - \bar N_{a_2'} = 0\). We are done.
\end{proof}

\section{The structure of the quotient algebra}
\label{sec:alg-structure}

Given a surface \(\Sigma\), let \(\mathfrak{A}(\Sigma) =
\mathfrak{A}_\CC(\Sigma)\) be the quotient algebra from
\textsection\ref{sec:order-2-unipotent-reps}. In this section we establish our
characterization of the algebras \(\mathfrak{A}(\Sigma_g^1)\) and
\(\mathfrak{A}(\Sigma_g)\)
(Theorem~\ref{thm:quotient-algebra-characterization-closed} and
Theorem~\ref{thm:quotient-algebra-characterization-boundary}). As in
\textsection\ref{sec:order-2-unipotent-reps}, we will work in the most general
setting possible: that of an arbitrary \(\QQ\)-algebra \(R\).

Denote by \(\tilde \Psi : \Mod(\Sigma_g^1) \to \GL(\tilde H_R)\) and \(\tilde
\Psi^* : \Mod(\Sigma_g^1) \to \GL(\tilde H_R^*)\) the Trapp and dual
Trapp representations with extended scalars, where \(\tilde H_R = H_1(T^1
\Sigma_g^1; R)\) is the first homology group of the unit tangent bundle and
\(\tilde H_R^* = \Hom_R(H_R, R)\) is the first cohomology group. When \(g
\ge 3\), these are both order-\(2\) unipotent representations in the sense of
Definition~\ref{thm:order-2-unipotent-def}
(Example~\ref{thm:symplectic-trapp-are-order-2-unipotent}). The induced algebra
homomorphisms \(\tilde \Psi : R[\Mod(\Sigma_g^1)] \to \End_R(\tilde H_R)\) and
\(\tilde \Psi^* : R[\Mod(\Sigma_g^1)] \to \End_R(\tilde H_R^*)\) thus
factor through the projection onto \(\mathfrak{A}_R(\Sigma_g^1)\). In an abuse
of notation, we denote these factorizations by \(\tilde \Psi\) and \(\tilde
\Psi^*\) as well.

Recall from (\ref{eq:trapp-seq}) that \(\tilde H_R\) and \(\tilde H_R^*\)
fit inside the exact sequences
\begin{align*}
  \begin{tikzcd}[ampersand replacement=\&, row sep=small]
    0          \rar \&
    R z        \rar \&
    \tilde H_R \rar \&
    H_R        \rar \&
    0
    \\
    0               \rar \&
    H_R^*        \rar \&
    \tilde H_R^* \rar \&
    R z^*           \rar \&
    0,
  \end{tikzcd}
\end{align*}
where \(H_R = H_1(\Sigma_g^1; R)\), \(H_R^* = H^1(\Sigma_g^1; R)\), \(z \in
\tilde H_R\) denotes the fiber class and \(z^*\) denotes the generator of the
first cohomology group of the fiber. These are short exact sequences of
\(\mathfrak{A}_R(\Sigma_g^1)\)-modules.

In particular, the image of \(\tilde \Psi : \mathfrak{A}_R(\Sigma_g^1) \to
\End_R(\tilde H_R)\) lies inside \(\End_R(\tilde H_R)_{R z}\), the subalgebra
of operators preserving the line spanned by the fiber class \(z \in \tilde
H_R\). The algebra \(\End_R(\tilde H_R)_{R z}\) has a natural quotient
\(\End_R(H_R)\), where the projection map takes \(A \in \End_R(\tilde H_R)_{R
z}\) to the induced operator \(\bar A : H_R \cong \tilde H_R/R z \to \tilde
H_R/R z \cong H_R\). This algebra is also endowed with a natural augmentation
\(\varepsilon : \End_R(H_R)_{R z} \to R\), where \(\varepsilon(A)\) is the
unique scalar such that \(A z = \varepsilon(A) z\).

Likewise, the image of \(\tilde \Psi : \mathfrak{A}_R(\Sigma_g^1) \to
\End_R(\tilde H_R^*)\) lies inside \(\End_R(\tilde H_R^*)_{H_R^*}\),
which projects onto \(\End_R(H_R^*)\). Here the projection takes \(B \in
\End_R(\tilde H_R^*)_{H_R^*}\) to the induced operator
\(B\!\restriction_{H_R^*} : H_R^* \to H_R^*\). This algebra is also
endowed with an augmentation \(\varepsilon : \End_R(\tilde H_R)_{H_R^*} \to
R\) which measures how \(B\) acts on \(\tilde
H_R^*/H_R^* \cong H^1(\mathbb{S}^1; R) = R z^*\). Our description of
\(\mathfrak{A}_R(\Sigma)\) is as follows.

\begin{theorem}[Theorem~\ref{thm:quotient-algebra-characterization-closed}]\label{thm:quotient-algebra-characterization-closed-real}
  Let \(g \ge 3\) and \(R\) be a \(\QQ\)-algebra. Then the map \(\iota = \Psi
  \times \varepsilon : \mathfrak{A}_R(\Sigma_g) \to \End_R(H_R) \times R\) is
  an \(R\)-algebra isomorphism.
\end{theorem}

\begin{theorem}[Theorem~\ref{thm:quotient-algebra-characterization-boundary}]\label{thm:quotient-algebra-characterization-real}
  Let \(g \ge 3\) and \(R\) be \(\QQ\)-algebra. Then the map \(\iota = \tilde
  \Psi \times \tilde \Psi^* : \mathfrak{A}_R(\Sigma_g^1) \to \End_R(\tilde
  H_R)_{R z} \times \End_R(\tilde H_R^*)_{H_R^*}\) is an \(R\)-algebra
  isomorphism onto its image. Moreover, its image is exactly the subalgebra of
  pairs \((A, B)\) such that \(B\!\restriction_{H_\QQ^*} = \PD \circ \bar
  A^\dagger \circ \PD^{-1}\) and \(\varepsilon(A) = \varepsilon(B)\), where
  \(\bar A^\dagger\) denotes the symplectic transpose of \(\bar A\) and \(\PD :
  H_R \to H_R^*\) denotes the Poincaré duality map \(\PD(x) = \langle x |\).
\end{theorem}

\begin{remark}
  We will see in (\ref{eq:psi-tilde-in-block-form}) and
  (\ref{eq:psi-tilde-*-in-block-form}) that the map \(\iota :
  \mathfrak{A}_R(\Sigma_g^1) \hookrightarrow \End_R(\tilde H_R) \times
  \End_R(\tilde H_R^*)\) preserves the augmentation \(\varepsilon(A, B) =
  \varepsilon(A) = \varepsilon(B)\) of \(\range \iota\). It also
  preserves the natural involution
  \[
    (A, B)^\dagger = (B^*, A^*)
  \]
  of \(\End_R(\tilde H_R) \times \End_R(\tilde H_R^*)\), where \(A^* \in
  \End_R(\tilde H_R^*)\) and \(B^* \in \End_R(\tilde H_R^{**})\) are
  the operators \(A^* \ell = \ell \circ A\) and \(B^* \phi = \phi \circ B\).
  Here we identify \(\tilde H_R\) and \(\tilde H_R^{**}\) using the
  evaluation isomorphism \(\operatorname{ev} : \tilde H_R \to \tilde
  H_R^{**}\), \(\operatorname{ev}_x(\ell) = \ell(x)\).

  The map \(\iota : \mathfrak{A}_R(\Sigma_g) \to \End_R(H_R)
  \times R\) preserves the augmentation \(\varepsilon(\bar A, \lambda) =
  \lambda\) and the involution \((\bar A, \lambda)^\dagger = (\bar A^\dagger,
  \lambda)\), where \(\bar A^\dagger\) denotes the symplectic transpose.
\end{remark}

We begin by estimating \(\dim \mathfrak{A}_\QQ(\Sigma_g^1)\).

\begin{lemma}\label{thm:dimension-estimation-with-boundary}
  Let \(g \ge 3\). Then \(\dim \mathfrak{A}_\QQ(\Sigma_g^1) \le 4g^2 + 4g + 1\).
\end{lemma}

\begin{proof}
  Let \(c_0, c_1, \ldots, c_{2g} \subset \Sigma_g^1\) be the curves from
  Figure~\ref{fig:humphreys-gens}. Since \(\Mod(\Sigma_g^1)\) is generated by
  the twists \(T_{c_0}, \ldots, T_{c_{2g}}\), \(\mathfrak{A}_\QQ(\Sigma_g^1)\)
  is generated (as an algebra) by \(1\) and the \(\bar N_{c_i}\). As a vector
  space, \(\mathfrak{A}_\QQ(\Sigma_g^1)\) is thus spanned by \(1\) and the
  monomials in the \(\bar N_{c_i}\).

  Now recall from the first part of Proposition~\ref{thm:trapp-rep-kills-chill}
  that if \(c_i\) and \(c_j\) intersect once then \(\bar N_{c_i}\bar
  N_{c_j}\bar N_{c_i} = - \bar N_{c_i}\). Hence
  \(\mathfrak{A}_\QQ(\Sigma_g^1)\) is spanned by \(1\) and the monomials of the
  form \(\bar N_{c_{i_1}} \cdots \bar N_{c_{i_k}}\) where \(i_1, \ldots, i_k\)
  forms an oriented path with no backtracking in the graph \(\Gamma_g\) from
  Figure~\ref{fig:adjacency-graph}. There are precisely \((2g + 1)^2 = 4g^2 +
  4g + 1\) such paths, including the paths beginning and ending at the same
  point\footnote{These represent the monomials $\bar N_{c_0}, \ldots, \bar
  N_{c_{2g}}$.}.

  This is already enough to see \(\dim \mathfrak{A}_\QQ(\Sigma_g^1) \le 1 + (2g
  + 1)^2 = 4g^2 + 4g + 2\). To arrive at the desired upper bound, we must
  establish one linear relation between the monomials in our refined generating
  set. To that end, we exploit the \(3\)-chain relation
  \begin{equation}\label{eq:3-chain}
    (\bar T_{c_1}\bar T_{c_2}\bar T_{c_3})^4 = \bar T_{c_0} \bar T_{a_2'},
  \end{equation}
  where \(a_2' \subset \Sigma_g^1\) is the curve from
  Figure~\ref{fig:std-bounding-pairs}.

  Using (\ref{eq:recursive-expansion}), it is not hard to show
  \(
    (\bar T_{c_1}\bar T_{c_2}\bar T_{c_3})^4
    = 1 + 2\bar N_{c_1} + 2\bar N_{c_3}
    + 2\bar N_{c_1}\bar N_{c_2}\bar N_{c_3}
    + 2\bar N_{c_3}\bar N_{c_2}\bar N_{c_1}
  \)
  in \(\mathfrak{A}_\QQ(\Sigma_g^1)\). As for the right-hand side of (\ref{eq:3-chain}),
  note that \(a_2' = h(c_0)\), where \(h = T_{c_4} \cdots T_{c_1} T_{c_1}
  \cdots T_{c_4}\) is a lift of the hyperelliptic involution \(h \in
  \Mod(\Sigma_2)\) to \(\Mod(\Sigma_2^1) \le \Mod(\Sigma_g^1)\). Since \(c_0\)
  and \(a_2'\) are disjoint,
  \[
    \begin{split}
      \bar T_{c_0} \bar T_{a_2'}
      & = 1 + \bar N_{c_0} + \bar N_{a_2'} \\
      & = 1 + \bar N_{c_0} + \bar h \bar N_{c_0} \bar h^\dagger \\
      & = 1 + 2\bar N_{c_0} + 4\bar N_{c_1} + 4\bar N_{c_3}
        + 2\bar N_{c_0}\bar N_{c_4}\bar N_{c_3}
        + 4\bar N_{c_1}\bar N_{c_2}\bar N_{c_3}
        + 4\bar N_{c_3}\bar N_{c_2}\bar N_{c_1}
        + 2\bar N_{c_3}\bar N_{c_4}\bar N_{c_0} \\
      & + 2\bar N_{c_0}\bar N_{c_4}\bar N_{c_3}\bar N_{c_2}\bar N_{c_1}
        + 2\bar N_{c_1}\bar N_{c_2}\bar N_{c_3}\bar N_{c_4}\bar N_{c_0}
    \end{split}
  \]
  by Lemma~\ref{thm:hyperelliptic-expansion}.

  Subtracting the left-hand side of (\ref{eq:3-chain}) from its right-hand side
  and diving the result by \(2\), we conclude
  \[
    \begin{split}
      0 &= \bar N_{c_0} + \bar N_{c_1} + \bar N_{c_3}
        + \bar N_{c_0}\bar N_{c_4}\bar N_{c_3}
        + \bar N_{c_1}\bar N_{c_2}\bar N_{c_3}
        + \bar N_{c_3}\bar N_{c_2}\bar N_{c_1}
        + \bar N_{c_3}\bar N_{c_4}\bar N_{c_0} \\
      & + \bar N_{c_0}\bar N_{c_4}\bar N_{c_3}\bar N_{c_2}\bar N_{c_1}
        + \bar N_{c_1}\bar N_{c_2}\bar N_{c_3}\bar N_{c_4}\bar N_{c_0}.
    \end{split}
  \]
  The monomial \(\bar N_{c_0}\bar N_{c_4}\bar N_{c_3}\bar N_{c_2}\bar N_{c_1}\)
  may thus be removed from our generating set, as it can be expressed as a
  linear combination of the remaining vectors. All in all, we have shown that
  \(\mathfrak{A}_\QQ(\Sigma_g^1)\) is spanned by a set of \(1 + (2g + 1)^2 - 1
  = 4g^2 + 4g + 1\) vectors.
\end{proof}

In the discussion that follows, it will be convenient to consider the linear
splitting \(H_R \to \tilde H_R\) afforded by the vector field \(X_0\) from
Lemma~\ref{thm:trapp-cocyclic-calculations}. Using the notation of
(\ref{eq:block-notation}), we can represent an element \(A \in \End_\QQ(\tilde
H_\QQ)_{\QQ z}\) in block form
\[
  A
  =
  \left(
  \begin{array}{c|c}
    \lambda & \ell    \\ \hline
          0 & \bar A
  \end{array}
  \right),
\]
where \(\lambda\) and \(\bar A\) represent the actions of \(A\) in
\(\QQ z\) and \(H_\QQ \cong \tilde H_\QQ/\QQ z\), respectively, and \(\ell :
H_\QQ \to \QQ\). Similarly, we will write
\[
  B
  =
  \left(
  \begin{array}{c|c}
    B\!\restriction_{H_\QQ^*} & \ell' \\ \hline
                               0 & \mu
  \end{array}
  \right)
\]
for \(B \in \End_\QQ(\tilde H_\QQ^*)_{H_\QQ^*}\), where \(\mu \in \QQ\)
and \(\ell' \in H_\QQ^*\).

In particular, it follows from (\ref{eq:block-notation}) that
\begin{align}
  \label{eq:psi-tilde-in-block-form}
  \tilde \Psi(a)
  & =
  \left(
  \begin{array}{c|c}
    \varepsilon(a) & * \\ \hline
                 0 & \Psi(a)
  \end{array}
  \right) \\
  \label{eq:psi-tilde-*-in-block-form}
  \tilde \Psi^*(a)
  = \tilde \Psi(a^\dagger)^*
  & =
  \left(
  \begin{array}{c|c}
    \PD \circ \Psi(a)^\dagger \circ \PD^{-1} & * \\ \hline
                                           0 & \varepsilon(a)
  \end{array}
  \right)
\end{align}
for all \(a \in \mathfrak{A}_\QQ(\Sigma_g^1)\), where \(A^* : \tilde H_\QQ^*
\to H_\QQ^*\) denotes the operator \(A^* \ell = \ell \circ A\). Here we are
using the fact \(\Psi(f^{-1}) = \Psi(f)^{-1} = \Psi(f)^\dagger\) for all \(f
\in \Mod(\Sigma_g^1)\), given that \(\Psi(f)\) preserves the
intersection pairing. The first equality of
(\ref{eq:psi-tilde-*-in-block-form}) follows from the identity \(\tilde
\Psi^*(f) = \Psi(f^{-1})^* = \Psi(f^\dagger)^*\), while the second equality
follow from \(\Psi(f^\dagger) = \Psi(f^{-1}) = \Psi(f)^\dagger\).

\begin{lemma}\label{thm:quotient-capping-kernel-dim-estimation}
  Let \(c_0, c_1, \ldots, c_4 \subset \Sigma_g^1\) be the curves from
  Figure~\ref{fig:humphreys-gens}. Take \(a_0 = \bar N_{c_4} \bar N_{c_0} -
  \bar N_{c_4} \bar N_{c_3} - \bar N_{c_4} \cdots \bar N_{c_1}\) and
  \(a_0^\dagger = \bar N_{c_0}\bar N_{c_4} - \bar N_{c_3}\bar N_{c_4} - \bar
  N_{c_1} \cdots \bar N_{c_4}\).
  Denoting by \((a_0, a_0^\dagger) \triangleleft \mathfrak{A}_\QQ(\Sigma_g^1)\)
  the two-sided ideal generated by \(a_0\) and \(a_0^\dagger\),
  \[
    \iota((a_0, a_0^\dagger))
    =
    \left\{
      \left(
      \left(
      \begin{array}{c|c}
        0 & \ell \\ \hline
        0 & 0
      \end{array}
      \right),
      \left(
      \begin{array}{c|c}
        0 & \ell' \\ \hline
        0 & 0
      \end{array}
      \right)
      \right)
      : \ell, \ell' \in H_\QQ^*
    \right\}.
  \]
\end{lemma}

\begin{proof}
  Orient \(c_0, c_1, \ldots, c_4 \in H_\ZZ\) as in
  Figure~\ref{fig:humphreys-gens}. We will use the notation from
  (\ref{eq:psi-tilde-in-block-form}) and (\ref{eq:psi-tilde-*-in-block-form}).

  Combining the transvection formula (\ref{eq:transvection-formula}) with
  Lemma~\ref{thm:trapp-cocyclic-calculations}, one can explicitly compute
  \begin{align*}
    \tilde \Psi(a_0)
    & =
    \left(
    \begin{array}{c|c}
      0 & \langle c_0 - c_1 - c_3 | \\ \hline
      0 & \langle - c_0 + c_1 + c_3 | \otimes c_4
    \end{array}
    \right) &
    \tilde \Psi(a_0^\dagger)
    & =
    \left(
    \begin{array}{c|c}
      0 & \langle c_4 | \\ \hline
      0 & \langle c_4 | \otimes (c_0 - c_1 - c_3)
    \end{array}
    \right),
  \end{align*}
  where \(\langle a | \otimes b\) denotes the operators \((\langle a | \otimes
  b) x = \langle a, x \rangle b\). But the curves \(c_0, c_1, c_3\) are not
  linearly independent in \(H_\QQ\): \(c_3 = c_0 - c_1\). Using the fact
  \(\tilde \Psi^*(a) \ell = \ell \circ \tilde \Psi(a^\dagger)\), we then
  arrive at
  \begin{align*}
    \iota(a_0)
    & =
    \left(
    \left(
    \begin{array}{c|c}
      0 & 0 \\ \hline
      0 & 0
    \end{array}
    \right),
    \left(
    \begin{array}{c|c}
      0 & \langle c_4 | \\ \hline
      0 & 0
    \end{array}
    \right)
    \right) &
    \iota(a_0^\dagger)
    & =
    \left(
    \left(
    \begin{array}{c|c}
      0 & \langle c_4 | \\ \hline
      0 & 0
    \end{array}
    \right),
    \left(
    \begin{array}{c|c}
      0 & 0 \\ \hline
      0 & 0
    \end{array}
    \right)
    \right).
  \end{align*}

  Hence
  \begin{align*}
    \iota(\bar f) \iota(a_0)
    & =
    \left(
    \left(
    \begin{array}{c|c}
      0 & 0 \\ \hline
      0 & 0
    \end{array}
    \right),
    \left(
    \begin{array}{c|c}
      0 & \langle \Psi(f) c_4 | \\ \hline
      0 & 0
    \end{array}
    \right)
    \right) &
    \iota(a_0)\iota(\bar f)
    & =
    \left(
    \left(
    \begin{array}{c|c}
      0 & 0 \\ \hline
      0 & 0
    \end{array}
    \right),
    \left(
    \begin{array}{c|c}
      0 & \langle c_4 | \\ \hline
      0 & 0
    \end{array}
    \right)
    \right)
    = \iota(a_0) \\
    \iota(\bar f^{-1})\iota(a_0^\dagger)
    & =
    \left(
    \left(
    \begin{array}{c|c}
      0 & \langle c_4 | \\ \hline
      0 & 0
    \end{array}
    \right),
    \left(
    \begin{array}{c|c}
      0 & 0 \\ \hline
      0 & 0
    \end{array}
    \right)
    \right)
    = \iota(a_0^\dagger) &
    \iota(a_0^\dagger)\iota(\bar f^{-1})
    & =
    \left(
    \left(
    \begin{array}{c|c}
      0 & \langle \Psi(f) c_4 | \\ \hline
      0 & 0
    \end{array}
    \right),
    \left(
    \begin{array}{c|c}
      0 & 0 \\ \hline
      0 & 0
    \end{array}
    \right)
    \right)
  \end{align*}
  for all \(f \in \Mod(\Sigma_g^1)\). Since \(\mathfrak{A}_\QQ(\Sigma_g^1)\) is
  spanned by the \(\bar f\), we obtain the inclusion
  \[
    \iota((a_0, a_0^\dagger))
    \le
    \left\{
      \left(
      \left(
      \begin{array}{c|c}
        0 & \ell \\ \hline
        0 & 0
      \end{array}
      \right),
      \left(
      \begin{array}{c|c}
        0 & \ell' \\ \hline
        0 & 0
      \end{array}
      \right)
      \right)
      : \ell, \ell' \in H_\QQ^*
    \right\}.
  \]
  The reverse inclusion follows from the fact \(\Psi\) is irreducible: the span
  of the \(\langle \Psi(f) c_4 |\) is a nonzero
  \(\Mod(\Sigma_g^1)\)-invariant subspace, and so it must be \(H_\QQ\) itself.
\end{proof}

We are now ready for the proof of
Theorem~\ref{thm:quotient-algebra-characterization-real}.

\begin{proof}[Proof of Theorem~\ref{thm:quotient-algebra-characterization-real}]
  Let \(g \ge 3\) and \(R\) be a \(\QQ\)-algebra. Denote by \(\Delta :
  \End_R(\tilde H_R)_{R z} \times \End_R(\tilde H_R^*)_{H_R^*} \to
  \End_R(H_R) \times R\) the map
  \(
    \Delta(A, B)
    = (\bar A^\dagger - \PD^{-1} \circ B\!\restriction_{H_R^*} \circ \PD,
      \varepsilon(A) - \varepsilon(B))
  \)
  and let \(\iota = \tilde \Psi \times \tilde \Psi^* :
  \mathfrak{A}_R(\Sigma_g^1) \to \End_R(\tilde H_R)_{R z} \times \End_R(\tilde
  H_R^*)_{H_R^*}\). We must show that \(\iota\) is an \(R\)-algebra
  isomorphism and \(\range \iota = \ker \Delta\).

  As before, the theorem follows from the \(R = \QQ\) case:
  \(\mathfrak{A}_R(\Sigma_g^1) \cong R \otimes_\QQ
  \mathfrak{A}_\QQ(\Sigma_g^1)\) and \(\End_R(\tilde H_R)_{R z} \times
  \End_R(\tilde H_R^*)_{H_R^*} \cong R \otimes_\QQ (\End_\QQ(\tilde
  H_\QQ)_{\QQ z} \times \End_\QQ(\tilde H_\QQ^*)_{H_\QQ^*})\). We may
  thus assume \(R = \QQ\). It is clear from (\ref{eq:psi-tilde-in-block-form})
  and (\ref{eq:psi-tilde-*-in-block-form}) that \(\iota(\bar f) = (\tilde
  \Psi(f), \tilde \Psi^*(f)) \in \ker \Delta\) for all \(f \in
  \Mod(\Sigma_g^1)\). Since \(\mathfrak{A}_\QQ(\Sigma_g^1)\) is spanned by the
  \(\bar f\), it follows \(\range \iota \le \ker \Delta\).

  Let us show \(\range \iota = \ker \Delta\). Recall from
  Proposition~\ref{thm:image-trapp-homos} that \(\mathfrak{A}_\QQ(\Sigma_g^1)\)
  surjects onto \(\End_\QQ(\tilde H_\QQ)_{\QQ z}\). In particular, given \(\bar
  A \in \End_\QQ(H_\QQ)\), \(\lambda \in \QQ\) and \(\ell \in H_\QQ^*\), we
  can find \(a \in \mathfrak{A}_\QQ(\Sigma_g^1)\) with
  \[
    \left(
    \left(
    \begin{array}{c|c}
      \lambda & \ell \\ \hline
      0       & \bar A
    \end{array}
    \right),
    \left(
    \begin{array}{c|c}
      \PD \circ \bar A^\dagger \circ \PD^{-1} & \ell' \\ \hline
      0                                       & \lambda
    \end{array}
    \right)
    \right)
    = \iota(a)
    \in \range \iota
  \]
  for some \(\ell' \in H_\QQ^*\). It thus suffices to show
  \[
    \left(
      \left(
      \begin{array}{c|c}
        0 & 0 \\ \hline
        0 & 0
      \end{array}
      \right),
      \left(
      \begin{array}{c|c}
        0 & \ell' \\ \hline
        0 & 0
      \end{array}
      \right)
    \right)
    \in \range \iota
  \]
  for all \(\ell' \in H_\QQ^*\). But this follows at once from
  Lemma~\ref{thm:quotient-capping-kernel-dim-estimation}.

  In particular,
  \[
    \begin{split}
      \dim \mathfrak{A}_\QQ(\Sigma_g^1)
      & \ge \dim \ker \Delta \\
      & = \dim (\End(\tilde H_\QQ)_{\QQ z} \times \End(\tilde H_\QQ^*)_{H_\QQ^*})
      - \dim (\End(H_\QQ) \times \QQ) \\
      & = 4g^2 + 4g + 1,
    \end{split}
  \]
  given that \(\Delta\) is surjective. Together with
  Lemma~\ref{thm:dimension-estimation-with-boundary}, this implies \(\dim
  \mathfrak{A}_\QQ(\Sigma_g^1) = 4g^2 + 4g + 1 = \range \iota\). The map
  \(\iota\) must thus be injective. Since \(\iota\) is clearly an algebra
  homomorphism, the theorem follows.
\end{proof}

The proof of Theorem~\ref{thm:quotient-algebra-characterization-closed-real}
now follows readily.

\begin{proof}[Proof of Theorem~\ref{thm:quotient-algebra-characterization-closed-real}]
  Let \(g \ge 3\) and \(R\) be a \(\QQ\)-algebra. Take \(\iota = \Psi \times
  \varepsilon : \mathfrak{A}_R(\Sigma_g) \to \End_R(H_R) \times R\). We must
  show \(\iota\) is an algebra isomorphism. As before, this follows from the
  \(R = \QQ\) case: \(\mathfrak{A}_R(\Sigma_g) \cong R \otimes_\QQ
  \mathfrak{A}_\QQ(\Sigma_g)\) and \(\End_R(H_R) \times R \cong R \otimes_\QQ
  (\End_\QQ(H_\QQ) \times \QQ)\). We can thus assume \(R = \QQ\).

  Identify \(\Sigma_g\) with the surface obtained from \(\Sigma_g^1\) by
  attaching a disk to its boundary. Let \(c_0, c_1, \ldots, c_{2g} \subset
  \Sigma_g\) be curves from Figure~\ref{fig:humphreys-gens}. It is clear
  \(\iota\) is an algebra homomorphism. We must thus show \(\iota\) is
  bijective. Since \(\Psi\) is absolutely irreducible, \(\Psi :
  \mathfrak{A}_\QQ(\Sigma_g) \to \End_\QQ(H_\QQ)\) is surjective
  (Theorem~\ref{thm:burnside-lemma}). In particular, given \(A \in
  \End_\QQ(H_\QQ)\), we can find \(\lambda \in \QQ\) with \((A, \lambda) \in
  \range \iota\). Moreover, \((0, 1) \in \range \iota\) by
  Lemma~\ref{thm:psi-cross-agumentation-is-surjective}. This implies \(\iota\)
  is surjective.

  To see \(\iota\) is injective, it suffices to show \(\dim
  \mathfrak{A}_\QQ(\Sigma_g) \le \dim (\End_\QQ(H_\QQ) \times \QQ) = 4g^2 +
  1\). To that end, we consider the surjective map \(\phi :
  \mathfrak{A}_\QQ(\Sigma_g^1) \twoheadrightarrow \mathfrak{A}_\QQ(\Sigma_g)\)
  induced by the capping homomorphism \(\Mod(\Sigma_g^1) \twoheadrightarrow
  \Mod(\Sigma_g)\). Let \(a_0 = \bar N_{c_4}\bar N_{c_0} - \bar N_{c_4} \bar
  N_{c_3} - \bar N_{c_4} \cdots \bar N_{c_1} \in \mathfrak{A}_\QQ(\Sigma_g^1)\)
  as above. It is clear from Lemma~\ref{thm:ideal-intersection-calculation}
  that \((a_0, a_0^\dagger) \le \ker \phi\). In light of
  Lemma~\ref{thm:quotient-capping-kernel-dim-estimation}, this implies
  \[
    \dim \mathfrak{A}_\QQ(\Sigma_g)
    \le \dim \mathfrak{A}_\QQ(\Sigma_g^1) - \dim (a_0, a_0^\dagger)
    = (4g^2 + 4g + 1) - 4g
    = 4g^2 + 1,
  \]
  as desired. We are done.
\end{proof}

\section{Representations of dimension at most $4g - 4$}
\label{sec:4g-4-reps}

Let \(\Sigma = \Sigma_g^1\) or \(\Sigma = \Sigma_g\) be a compact surface with
at most one boundary component. In this section, we extend the classification
of representations of dimension \(\le 3g - 3\) by
Kaufmann--Salter--Zhang--Zhong (Theorem~\ref{thm:3g-3-reps}) to the setting of
representations of dimension \(\le 4g - 4\).

Recall that, given \(\rho : G \to \GL_d(\CC)\) and \(\rho' : G \to
\GL_{d'}(\CC)\), their \emph{direct sum} is the representation
\begin{align*}
  \rho \oplus \rho' : G & \to     \GL_{d + d'}(\CC) \\
                      g & \mapsto
                          \left(
                          \begin{array}{c|c}
                            \rho(g) & 0        \\ \hline
                                  0 & \rho'(g)
                          \end{array}
                          \right),
\end{align*}
given in block form. Our theorem is as follows.

\begin{theorem}[Theorem~\ref{thm:4g-4-reps}]\label{thm:4g-4-reps-real}
  Let \(\Sigma\) be a compact surface of genus \(g \ge 4\) with at most one
  boundary component. Fix \(\rho : \Mod(\Sigma) \to \GL_d(\CC)\) with \(d \le
  4g - 4\). Then \(\rho\) is either trivial or conjugate to a direct sum of a
  trivial representation with \(\Psi\), \(\tilde \Psi\) or \(\tilde
  \Psi^*\). If \(\Sigma\) is closed, then the latter two cases cannot occur.
\end{theorem}

Our strategy is to apply Theorem~\ref{thm:kernel-of-*-reps} to establish the
conditions of Proposition~\ref{thm:classification-of-low-dim-biaffine}. We will
also make use of the following handy lemma from linear algebra.

\begin{lemma}[Jordan inequalities]\label{thm:jordan-ineqs}
  Let \(A \in M_d(\CC)\) and \(\lambda \in \CC\). Consider the flag
  \[
    0
    =   E_{\lambda, 0}
    \le E_{\lambda, 1}
    \le E_{\lambda, 2}
    \le \cdots
    \le E_{\lambda, d},
  \]
  where \(E_{\lambda, k} = \ker (A - \lambda)^k\). Then \(\dim E_{\lambda,
  k+1}/E_{\lambda, k} \le \dim E_{\lambda, k}/E_{\lambda, k-1}\) for all \(k =
  0, 1, \ldots, d - 1\).
\end{lemma}

\begin{proof}
  The map \(A - \lambda\) induces an injective linear map \(\overline{A -
  \lambda} : E_{\lambda, k+1}/E_{\lambda, k} \hookrightarrow E_{\lambda,
  k}/E_{\lambda, k-1}\) for all \(k\).
\end{proof}

We can now proceed to the proof of Theorem~\ref{thm:4g-4-reps-real}, which is
essentially an adjustment of the argument in
\cite[Corollary~4.3]{brevidelli-25}.

\begin{proof}[Proof of Theorem~\ref{thm:4g-4-reps-real}]
  Let \(g \ge 4\) and \(\Sigma = \Sigma_g^1\) or \(\Sigma = \Sigma_g\) be a
  compact surface of genus \(g\) with at most one boundary component. Fix some
  nontrivial \(\rho : \Mod(\Sigma) \to \GL_d(\CC)\) with \(d \le 4g - 4\). We
  must show \(\rho\) is conjugate to a direct sum of a trivial representation
  with \(\Psi\), \(\tilde \Psi\) or \(\tilde \Psi^*\). If \(\Sigma =
  \Sigma_g\) is closed, we must also show the latter two cases cannot occur.

  We claim the closed case follows from the \(\Sigma = \Sigma_g^1\) case.
  Indeed, composing \(\rho : \Mod(\Sigma_g) \to \GL_d(\CC)\) with the capping
  homomorphism \(\Mod(\Sigma_g^1) \twoheadrightarrow \Mod(\Sigma_g)\) we obtain
  a nontrivial representation \(\tilde \rho : \Mod(\Sigma_g^1) \to
  \GL_d(\CC)\). Assuming the first part of the theorem, \(\tilde \rho\) must be
  conjugate to a direct sum of a trivial representation with \(\Psi\), \(\tilde
  \Psi\) or \(\tilde \Psi^*\). But neither \(\tilde \Psi\) nor \(\tilde
  \Psi^*\) factor through the capping homomorphism. Hence \(\tilde \rho\)
  and \(\rho\) are conjugate to a direct sum of a trivial representation and
  \(\Psi\). We may thus assume \(\Sigma = \Sigma_g^1\).

  Let \(\Sigma' \subset \Sigma_g^1\) be a compact subsurface of genus \(g - 1
  \ge 3\) with one boundary component. In this case, the map \(\Mod(\Sigma')
  \to \Mod(\Sigma_g^1)\) induced by the inclusion \(\Sigma' \hookrightarrow
  \Sigma_g^1\) is an injection, so that we may regard \(\Mod(\Sigma')\) as
  subgroup of \(\Mod(\Sigma_g^1)\). Fix some nonseparating \(a \subset
  \Sigma_g^1\) disjoint from \(\Sigma'\).

  In light of Proposition~\ref{thm:classification-of-low-dim-biaffine} and
  Proposition~\ref{thm:low-dim-reps-are-unipotent}, it suffices to show
  \(\mathcal{K}(\Sigma_g^1) \le \ker \rho\). What is more, since
  \(\mathcal{K}(\Sigma_g^1)\) is normally generated by separating twists
  supported in \(\Sigma'\) (Theorem~\ref{thm:johnson-generators}), it suffices
  to show \(\mathcal{K}(\Sigma') \le \ker \rho\). To that end, denote \(L_a =
  \rho(T_a)\) and \(E_k^a = \ker (L_a - 1)^k\). These spaces fit inside a
  \(\Mod(\Sigma')\)-invariant flag
  \[
    0 \le E_1^a \le E_2^a \le \cdots \le E_d^a = \CC^d,
  \]
  where \(E_1^a\) is the \(1\)-eigenspace of \(L_a\) and \(E_d^a\) is its
  generalized \(1\)-eigenspace.

  First, if \(\dim E_1^a > 2g - 2\) then \(\dim \CC^d/E_1^a < 2g - 2\) and so
  the natural map \(\Mod(\Sigma') \to \GL(\CC^d/E_1^a)\) is trivial by
  Theorem~\ref{thm:korkmaz-main-thms}. Hence \(\rho\) is an order-\(2\)
  unipotent representation
  (Example~\ref{thm:low-dim-reps-are-order-2-unipotent-example}).
  Theorem~\ref{thm:kernel-of-*-reps} now says \(\mathcal{K}(\Sigma_g^1) \le
  \Chill(\Sigma_g^1) \le \ker \rho\), as desired.

  If \(\dim E_1^a < 2g - 2\) then \(\dim E_{k+1}^a/E_k^a < 2g - 2\) for all
  \(k\) by the Jordan inequalities (Lemma~\ref{thm:jordan-ineqs}).
  Theorem~\ref{thm:korkmaz-main-thms} then says the representations
  \(\Mod(\Sigma') \to \GL(E_{k+1}^a/E_k^a)\) are all trivial. Hence
  \(\rho\!\restriction_{\Mod(\Sigma')}\) is trivial by the flag triviality
  criteria (Lemma~\ref{thm:korkmaz-triviality-criteria}). In particular,
  \(\mathcal{K}(\Sigma') \le \ker \rho\).

  We may thus assume \(\dim E_1^a = 2g - 2\). In this case, let \(\Sigma_a
  \supset \Sigma'\) be the complement of a small open neighborhood of \(a\) in
  \(\Sigma_g^1\). Consider the representations \(\rho_1 : \Mod(\Sigma_a) \to
  \GL(E_1^a)\) and \(\bar \rho_1 : \Mod(\Sigma_a) \to \GL(\CC^d/E_1^a)\) induced by
  the actions of \(\Mod(\Sigma')\) on \(E_1^a\) and \(\CC^d/E_1^a\),
  respectively (cf. \textsection\ref{sec:low-dim-reps}). By
  Theorem~\ref{thm:korkmaz-main-thms}, \(\rho_1\) and \(\bar \rho_1\) are both
  either trivial or conjugate to the symplectic representation \(\Psi :
  \Mod(\Sigma_a) \to \Sp_{2g - 2}(\ZZ)\). We consider three separate cases.

  \noindent\textbf{Case 1.} Assume \(\rho_1\) is trivial. In this case,
  \(L_c\!\restriction_{E_1^a} = \rho_1(T_c) = 1\) and thus \(E_1^a \le E_1^c\)
  for all nonseparating \(c \subset \Sigma'\). Since \(L_a\) and \(L_c\) are
  conjugate, this implies \(E_1^a = E_1^c\). By the same token, \(E_1^b = E_1^c
  = E_1^a\) for any nonseparating \(b \subset \Sigma_g^1\) intersecting \(a\)
  once. Now Lemma~\ref{thm:eigenspace-pair-is-invariant} implies \(E_1^a =
  E_1^b\) is \(\Mod(\Sigma)\)-invariant.

  We abuse the notation and denote by \(\rho_1 : \Mod(\Sigma_g^1) \to
  \GL(E_1^a)\) and \(\bar \rho_1: \Mod(\Sigma_g^1) \to \GL(\CC^d/E_a^1)\) the
  actions of \(\Mod(\Sigma)\) on \(E_1^a\) and \(\CC^d/E_a^1\), respectively.
  In that case, \(\rho_1\) and \(\bar \rho_1\) are both trivial by
  Theorem~\ref{thm:korkmaz-main-thms}. The flag triviality criterion
  (Lemma~\ref{thm:korkmaz-triviality-criteria}) applied to the flag \(0 \le
  E_1^a \le \CC^d\) thus implies \(\rho\) is
  trivial, a contradiction. Hence \(\rho_1\) cannot be trivial.

  \noindent\textbf{Case 2.} Assume \(\bar \rho_1\) is trivial. Then \(\rho\) is an
  order-\(2\) unipotent representation
  (Example~\ref{thm:trivial-quotient-is-order-2-unipotent}). Hence
  \(\mathcal{K}(\Sigma_g^1) \le \Chill(\Sigma_g^1) \le \) by
  Theorem~\ref{thm:kernel-of-*-reps}, as desired.

  \noindent\textbf{Case 3.} Assume both \(\rho_1\) and \(\bar \rho_1\) are
  conjugate to \(\Psi : \Mod(\Sigma_a) \to \Sp_{2g - 2}(\ZZ)\), so that \(\ker
  \rho_1 = \ker \bar \rho_1 = \mathcal{I}(\Sigma')\). In a basis adapted to
  the flag \(0 \le E_1^a \le \CC^d\), we may thus write
  \begin{equation}\label{eq:symplectic-extension-block-form}
    \rho(f) =
    \left(
    \begin{array}{c|c}
      \rho_1(f) & c(f)     \\ \hline
              0 & \bar \rho_1(f)
    \end{array}
    \right)
  \end{equation}
  for all \(f \in \Mod(\Sigma_a)\), where \(c(f) : \CC^d/E_1^a \to E_1^a\) is
  some operator.

  The fact \(\rho(fh) = \rho(f)\rho(h)\) implies
  \[
    c(fh) = \rho_1(f) c(h) + c(f) \bar \rho_1(h)
  \]
  for all \(f, h \in \Mod(\Sigma')\). In particular, the map
  \(c : \mathcal{I}(\Sigma') \to
  \Hom_\CC(\CC^d/E_1^a, E_1^a)\) is a group homomorphism, where
  \(\Hom_\CC(\CC^d/E_1^a, E_1^a) \cong \CC^{(2g - 2)^2}\) is viewed as an
  additive group. Since its target is \(\QQ\)-vector space,
  \(c\!\restriction_{\mathcal{I}(\Sigma')}\) factors through the projection
  \(\tau : \mathcal{I}(\Sigma') \to H_1(\mathcal{I}(\Sigma'); \QQ)\):
  \[
    \begin{tikzcd}
      \mathcal{I}(\Sigma') \dar[swap]{\tau} \rar{c} &
      \Hom_\CC(\CC^d/E_1^a, E_1^a) \\
      H_1(\mathcal{I}(\Sigma'); \QQ). \urar &
    \end{tikzcd}
  \]

  Hence \(\mathcal{K}(\Sigma') = \ker \tau \le \ker c\). Now
  \(\mathcal{K}(\Sigma') \le \ker \rho\) by
  (\ref{eq:symplectic-extension-block-form}), given that \(\mathcal{K}(\Sigma')
  \le \mathcal{I}(\Sigma') \le \ker \rho_1 = \ker \bar \rho_1\).
\end{proof}

\section{A quadratic lower bound for faithful representations}
\label{sec:quadratic-bound}

Let \(\Sigma = \Sigma_g^1\) be a compact surface with a single boundary
component. In this section we establish our lower bound of \(g (g - 1)\) for
the dimension of a faithful representation of \(\Mod(\Sigma_g^1)\).

Denote by \(\Chill(\Sigma_g^1)^{(\ell)} = [\Chill(\Sigma_g^1)^{(\ell-1)},
\Chill(\Sigma_g^1)^{(\ell-1)}]\) the \(\ell\)-th derived subgroup of
\(\Chill(\Sigma_g^1) = \Chill(\Sigma_g^1)^{(1)}\). We note,
\(\Chill(\Sigma_g^1)^{(\ell)}\) is nontrivial for all \(\ell \ge 1\). Indeed,
\(\Chill(\Sigma_g^1)\) contains free groups.

\begin{theorem}[Theorem~\ref{thm:lower-bound}]\label{thm:lower-bound-real}
  Let \(g \ge 3\) and \(\rho : \Mod(\Sigma_g^1) \to \GL_d(\CC)\) with \(d \le
  g(g - 1)\). Then \(\rho\) is unipotent. Moreover, \(\Chill(\Sigma')^{(\ell)}
  \le \ker \rho\) for \(\ell \gg 1\), where \(\Sigma' \subset \Sigma_g^1\) is
  some (and hence any) genus-\(3\) subsurface with a single boundary component.
\end{theorem}

We \emph{will not} prove every representation of dimension \(\le g (g - 1)\) is
unipotent or order \(2\). Instead, our proof closely follows the strategy
employed in Korkmaz' lower bound of \(3g - 3\) \cite[Theorem~3]{korkmaz-23}: we
proceed by induction on \(g\). However, we will use
Theorem~\ref{thm:kernel-of-*-reps} to handle some cases where our induction
hypothesis does not apply. Another new ingredient is the following simple
lemma.

\begin{lemma}\label{thm:bound-on-diagonalizable-reps}
  Let \(\Sigma\) be a compact surface of genus \(g \ge 3\) and
  \(\rho : \Mod(\Sigma) \to \GL_d(\CC)\) be nontrivial.
  Suppose that \(\rho(T_a)\) is diagonalizable for some (and hence all)
  nonseparating \(a \subset \Sigma\). Then \(d \ge 7 \cdot 2^{g-3}\).
\end{lemma}

\begin{proof}
  Let \(\Sigma\) and \(\rho\) be as above. We proceed by induction on \(g\).
  Fix \(a \subset \Sigma\) nonseparating and take \(L_a = \rho(T_a)\).

  The base case \(g = 3\) follows from Theorem~\ref{thm:korkmaz-main-thms}.
  Indeed, if \(d < 7 \cdot 2^{g-3} = 7\) then \(\rho\) is conjugate to the
  symplectic representation \(\Psi : \Mod(\Sigma) \to \Sp_6(\ZZ)\), for
  \(\rho\) is nontrivial. In this case, \(L_a\) is not diagonalizable and the
  hypothesis of the theorem does not apply --- i.e. there is nothing to prove.

  Now take \(g \ge 4\) and suppose the lower bound holds for \(g - 1\).
  Let \(\Sigma_a \subset \Sigma\) be the complement of a small (open)
  neighborhood of \(a\). This is a genus \(g - 1\) surface with two additional
  boundary components, each corresponding to a copy of \(a\). Let \(E_\lambda^a
  = \ker (L_a - \lambda)\).

  The inclusion \(\Sigma_a \hookrightarrow \Sigma\) induces a homomorphism
  \(\phi : \Mod(\Sigma_a) \to \Mod(\Sigma)\). This map is not injective, but we
  may nevertheless consider the representation \(\rho \circ \phi\) of
  \(\Mod(\Sigma_a)\). It follows that each \(E_\lambda^a\) is a
  \(\Mod(\Sigma_a)\)-invariant subspace. Since \(L_a\) is diagonalizable,
  \(\CC^d = \bigoplus_{\lambda \in \CC} E_\lambda^a\) and so \(\rho \circ
  \phi\) is the direct sum of the corresponding representations \(\rho_\lambda
  : \Mod(\Sigma_a) \to \GL(E_\lambda^a)\).

  If we can find distinct \(\lambda, \mu\) such that \(\rho_\lambda\) and
  \(\rho_\mu\) are both nontrivial, then by induction hypothesis
  \[
    d \ge \dim E_\lambda^a + \dim E_\mu^a
    \ge 7 \cdot 2^{g-4} + 7 \cdot 2^{g-4} = 7 \cdot 2^{g-3}.
  \]
  Moreover, if \(\lambda \ne 1\) then \(\rho_\lambda\) is a nontrivial. Indeed,
  \(\Mod(\Sigma_a)\) contains two copies \(T_{d_1}, T_{d_2} \in
  \Mod(\Sigma_a)\) of \(T_a \in \Mod(\Sigma)\), each corresponding to one of
  the additional boundary components \(d_1, d_2 \subset \partial \Sigma_a\) of
  \(\Sigma_a\). Hence \(\rho_\lambda(T_{d_i}) = L_a\!\restriction_{E_\lambda^a}
  = \lambda \ne 1\).

  The only cases left to consider are thus the cases where \(L_a\) has a single
  eigenvalue \(\lambda\) or \(L_a\) has two eigenvalues \(\lambda \ne 1\) and
  \(1\), but \(\rho_1\) is trivial. Let us show that these cases cannot occur.
  In the first case, the action of \(\Mod(\Sigma)\) factors through the
  Abelianization \(\Mod(\Sigma)^{\operatorname{ab}} = 0\), for all twists about
  nonseparating simple closed curves act on \(\CC^d\) as scalar multiplication
  by \(\lambda\). Hence \(\rho\) is a trivial, a contradiction.

  In the second case, we can find a basis for \(\CC^d\) with respect to which
  \[
    \rho(\phi(f)) =
    \left(
    \begin{array}{c|c}
      \rho_\lambda(f) & 0 \\ \hline
                    0 & 1
    \end{array}
    \right) \; \forall f \in \Mod(\Sigma_a),
  \]
  where the top-left and bottom-right blocks corresponds to \(E_\lambda^a\) and
  \(E_1^a\), respectively. Now given \(b \subset \Sigma_a\) nonseparating in
  \(\Sigma_a\), denote by \(J_b\) the Jordan form of \(\rho_\lambda(T_b) =
  L_b\!\restriction_{E_\lambda^a}\). It is clear that
  \[
    \left(
    \begin{array}{c|c}
      J_b & 0 \\ \hline
        0 & 1
    \end{array}
    \right)
  \]
  is the Jordan form of \(L_b \sim L_a\). By uniqueness of the Jordan form of
  \(L_a\), \(J_b = \lambda\) and thus \(\rho_\lambda(T_b) = \lambda\).

  Since \(\Mod(\Sigma_a)\) is generated by the twists about nonseparating
  curves (Theorem~\ref{thm:lickorish-generators}), \(\Mod(\Sigma_a)\) acts on
  \(\CC^d\) by powers of the matrix
  \[
    \left(
    \begin{array}{c|c}
      \lambda & 0 \\ \hline
            0 & 1
    \end{array}
    \right).
  \]
  It follows that the action of \(\Mod(\Sigma_a)\) on \(\CC^d\) factors through
  the Abelianization \(\Mod(\Sigma_a)^{\operatorname{ab}} = 0\). Hence \(\rho
  \circ \phi\) is trivial. In particular, given \(b \subset \Sigma_a\)
  nonseparating, we can see \(L_a \sim \rho(\phi(T_b)) = 1\) has a single
  eigenvalue \(1\), which contradicts the assumption \(L_a\) has an eigenvalue
  \(\lambda \ne 1\). We are done.
\end{proof}

\begin{corollary}\label{thm:bound-on-unitary-reps}
  Denote by \(\operatorname{U}(d)\) the group unitary \(d \times d\) matrices.
  Let \(\Sigma\) be a compact surface of genus \(g \ge 3\) and \(\rho :
  \Mod(\Sigma) \to \operatorname{U}(d)\) be nontrivial. Then \(d \ge 7 \cdot
  2^{g-3}\).
\end{corollary}

\begin{corollary}\label{thm:bound-on-lie-group}
  Let \(g \ge 3\) and \(\Sigma\) be a compact surface of genus \(g \ge 3\). Let
  \(\rho : \Mod(\Sigma) \to G\), where \(G\) is a compact connected Lie group
  of dimension \(d < 7 \cdot 2^{g-3}\). Then \(\rho\) is trivial.
\end{corollary}

\begin{proof}
  Denote by \(\operatorname{Ad} : G \to \GL(\mathfrak{g}) \cong \GL_d(\RR)\)
  the so-called \emph{adjoint representation} of \(G\), where \(\mathfrak{g}\)
  denotes the Lie algebra of \(G\). This corresponds to the action of \(G\) on
  \(\mathfrak{g}\) induced by the conjugation action of \(G\) on \(G\). Its
  kernel is exactly the center \(Z(G)\) of \(G\).

  Since \(G\) is compact, given \(\rho' : G \to \GL_n(\RR)\) continuous we
  can always endow \(\RR^n\) with a \(G\)-invariant inner product
  \cite[Theorem~II.1.7]{brocker-dieck}. In particular, \(\operatorname{Ad}\) is
  conjugate to a representation \(G \to \operatorname{O}(d) \le
  \operatorname{U}(d)\). Corollary~\ref{thm:bound-on-unitary-reps} then says
  \(\operatorname{Ad} \circ \rho\) is trivial. In other words,
  \(\rho(\Mod(\Sigma)) \le \ker \operatorname{Ad} = Z(G)\) and so the image of
  \(\rho\) is Abelian. Since \(\Mod(\Sigma)\) is perfect for \(g \ge 3\), this
  implies \(\rho\) is trivial.
\end{proof}

We note that the bound on Corollary~\ref{thm:bound-on-unitary-reps} is sharp
for \(g = 3\): Frames--Rudvalis \cite{frame-rudvalis-73} constructed a
nontrivial \(7\)-dimensional representation of \(\Sp_6(\ZZ/2)\) and, as in the
proof of Corollary~\ref{thm:bound-on-lie-group}, the resulting representation
\(\Mod(\Sigma_3) \twoheadrightarrow \Sp_6(\ZZ/2) \to \GL_7(\CC)\) is conjugate
to a unitary representation.

On the other hand, to the author's knowledge, the smallest \emph{known} unitary
representations for \(g \ge 4\) are the irreducible components of the so-called
\emph{Weil representation} \(\Mod(\Sigma_g) \twoheadrightarrow \Sp_{2g}(\ZZ/n)
\to \operatorname{U}(n^g)\) at \(n = 3\) --- see
\cite[\textsection4.2]{andreev-24} for a construction. Prasad \cite{prasad-09}
showed this representation has two irreducible components, the smallest of
which has dimension \(\sfrac{(3^g - 1)}{2}\) .

It is tempting to attempt to replicate this construction with \(n = 2\), but
these representations are only defined for odd \(n\). In fact, Landazuri--Seitz
\cite{landazuri-74} showed that, for \(g \ge 4\), \(\Sp_{2g}(\ZZ/2)\) has no
nontrivial representations of dimension smaller than \(2^{g-2}(2^{g-1} - 1)
\approx 4^g\). This leads us to the following natural question.

\begin{question}
  For \(g \ge 4\), are there nontrivial unitary representations
  \(\Mod(\Sigma_g) \to \operatorname{U}(d)\) with \(d < \sfrac{(3^g - 1)}{2}\)?
\end{question}

We will now go back to the proof of Theorem~\ref{thm:lower-bound-real}.

\begin{proof}[Proof of Theorem~\ref{thm:lower-bound-real}]
  Let \(g \ge 3\) and \(\rho : \Mod(\Sigma_g^1) \to \GL_d(\CC)\) with \(d \le
  g(g - 1)\). We must show that \(\rho\) is unipotent and
  \(\Chill(\Sigma')^{(\ell)} \le \ker \rho\) for \(\ell \gg 1\), where
  \(\Sigma' \subset \Sigma_g^1\) is some (any) genus-\(3\) subsurface with a
  single boundary component. We proceed by induction on \(g\).

  The base case \(g = 3\) follows from Theorem~\ref{thm:korkmaz-main-thms}: if
  \(d \le g(g-1) = 6 = 2g\) then \(\rho\) is either trivial or conjugate to the
  symplectic representation. In both cases, \(\Chill(\Sigma')^{(\ell)} \le
  \mathcal{I}(\Sigma_g^1) \le \ker \rho\) already for \(\ell = 1\). Let \(g \ge
  4\) and suppose now the theorem holds for \(g - 1\). Fix a nonseparating
  simple closed curve \(a \subset \Sigma_g^1\) and an embedding
  \(\Sigma_{g-1}^1 \hookrightarrow \Sigma_a \subset \Sigma_g^1\), where
  \(\Sigma_a\) is the complement of a small annular (open) neighborhood of
  \(a\). We will identify \(\Sigma_{g-1}^1\) with its image in \(\Sigma_a\) and
  \(\Mod(\Sigma_{g-1}^1)\) with its images under the corresponding maps
  \(\Mod(\Sigma_{g-1}^1) \to \Mod(\Sigma_a) \to \Mod(\Sigma_g^1)\). Also fix
  \(\Sigma' \subset \Sigma_{g-1}^1\) with genus \(3\) and one boundary
  component.

  Given \(\lambda \in \CC\), we consider the partial flags
  \[
    0
    \le E_{\lambda, 1}^a
    \le E_{\lambda, 2}^a
    \le \cdots
    \le E_{\lambda, d}^a,
  \]
  where \(E_{\lambda, k} = \ker (L_a - \lambda)^k\). Here \(E_\lambda^a =
  E_{\lambda, 1}^a\) and \(E_{\lambda, d}^a\) denote the \(\lambda\)-eigenspace
  and the generalized \(\lambda\)-eigenspace of \(L_a\), respectively. Since
  \(a\) and \(\Sigma_{g-1}^1\) are disjoint, each \(E_{\lambda, k}^a\) is
  \(\Mod(\Sigma_a)\)-invariant and we obtain representations \(\rho_{\lambda,
  k} : \Mod(\Sigma_a) \to \GL(E_{\lambda, k}/E_{\lambda, k-1})\). In a basis
  for \(E_{\lambda, d}\) adapted to this flag,
  \begin{equation}\label{eq:flag-matrix-decomposition}
    \rho(f)\!\restriction_{E_{\lambda, d}}
    =
    \begin{pmatrix}
      \rho_{\lambda, k}(f) & *                    & \cdots & *      \\
      0                    & \rho_{\lambda, 2}(f) & \cdots & *      \\
      \vdots               & \vdots               & \ddots & \vdots \\
      0                    & 0                    & \cdots & \rho_{\lambda, d}(f)
    \end{pmatrix}
  \end{equation}
  for all \(f \in \Mod(\Sigma_a)\).

  We now consider two cases.

  \noindent\textbf{Case 1.}
  If \(\dim E_\lambda^a \le (g - 1)(g - 2)\) for all \(\lambda\), then the
  Jordan inequalities (Lemma~\ref{thm:jordan-ineqs}) imply \(\dim E_{\lambda,
  k}^a/E_{\lambda, k-1}^a \le (g - 1)(g - 2)\) for all \(\lambda\) and \(k\).
  Now given \(\lambda\) and \(b \subset \Sigma_a\) nonseparating, the induction
  hypothesis implies \(\rho_{\lambda, k}(T_b)\) is unipotent for each \(k\).
  Given (\ref{eq:flag-matrix-decomposition}), we conclude
  \(L_b\!\restriction_{E_{\lambda, d}}\) is unipotent for each \(\lambda\) and
  so \(L_a \sim L_b\) is unipotent.

  What is more, from the induction hypothesis we also obtain \(\ell' \gg 1\)
  such that \(\Chill(\Sigma')^{(\ell')} \le \ker \rho_{1, k}\) for all \(k\).
  In particular, for all \(f \in \Chill(\Sigma')^{(\ell')}\), \(\rho(f)\) is
  upper triangular with respect to the basis from
  (\ref{eq:flag-matrix-decomposition}) taking \(\lambda = 1\). Since the group
  of upper triangular matrices is solvable, taking \(\ell \gg \ell'\) we
  conclude \(\Chill(\Sigma')^{(\ell)} \le \ker \rho\).

  \noindent\textbf{Case 2.}
  If \(\dim E_\lambda^a > (g - 1)(g - 2)\) for some \(\lambda\), then \(\dim
  \CC^d/E_\lambda^a < g(g-1) - (g - 1)(g - 2) = 2g - 2\). Since \(g - 1 \ge
  3\), it follows from Theorem~\ref{thm:korkmaz-main-thms} that the action of
  \(\Mod(\Sigma_a)\) on \(\CC^d/E_\lambda^a\) is trivial. Since \(T_a\) lies
  inside the image of \(\Mod(\Sigma_a) \to \Mod(\Sigma_g^1)\), this implies
  \(1\) is also an eigenvalue of \(L_a\). We begin by showing \(\lambda = 1\).

  Suppose by contradiction \(\lambda \ne 1\). Then, given \(\mu \ne \lambda\),
  \(L_a\!\restriction_{E_{\mu, d}} = 1\) by Theorem~\ref{thm:korkmaz-main-thms}
  again, for \(\dim E_{\mu, d} < 2g - 2\). This implies the only other
  eigenvalues of \(L_a\) are \(\lambda\) and \(1\), with \(E_{1, d}^a =
  E_1^a\). What is more, \(\dim E_{\lambda, d}^a/E_\lambda^a < 2g - 2\) and so
  \(\Mod(\Sigma_a) \to \GL(E_{\lambda, d}^a/E_\lambda^a)\) is trivial. In
  particular, the induced operator \(\bar L_a : E_{\lambda, d}^a/E_\lambda^a
  \to E_{\lambda, d}^a/E_\lambda^a\) coincides with the identity. Since the
  only eigenvalue of \(L_a\!\restriction_{E_{\lambda, d}^a}\) is \(\lambda \ne
  1\), this implies \(E_{\lambda, d}^a/E_\lambda^a = 0\), which is to say
  \(E_{\lambda, d}^a = E_\lambda^a\).

  We can then see
  \[
    L_a =
    \left(
    \begin{array}{c|c}
      \lambda & 0 \\ \hline
            0 & 1
    \end{array}
    \right)
  \]
  is a diagonal operator with respect to a basis adapted to the flag \(0 \le
  E_\lambda \le \CC^d\). Lemma~\ref{thm:bound-on-diagonalizable-reps} now
  implies \(d \ge 7 \cdot 2^{g - 3} > g (g - 1)\), a contradiction for \(g \ge
  4\). Hence \(1\) is the only eigenvalue of \(L_a\) and \(\dim E_1^a > (g -
  1)(g - 2)\).

  As before, \(\dim \CC^d/E_1^a < 2g - 2\) and so the action of
  \(\Mod(\Sigma_a)\) on \(\CC^d/E_1^a\) is trivial. In particular, \(\rho\) is
  an order-\(2\) unipotent representation
  (Example~\ref{thm:low-dim-reps-are-order-2-unipotent-example}). In this case,
  Theorem~\ref{thm:kernel-of-*-reps} says
  \(\Chill(\Sigma')^{(\ell)} \le \Chill(\Sigma_g^1) \le \ker \rho\) already for
  \(\ell = 1\). We are done.
\end{proof}

\newpage
\printbibliography

\end{document}